\documentclass[11pt]{article}
\usepackage[a4paper,margin=0.75in]{geometry}
\usepackage{amsmath,amssymb,amsthm,mathtools}
\usepackage{bm}
\usepackage{graphicx}
\usepackage{xcolor}
\usepackage{hyperref}
\usepackage{orcidlink}
\definecolor{hotpink}{RGB}{255,0,127}
\newcommand{\fergy}[1]{\textcolor{black}{#1}}
\newcommand{\corr}[1]{\textcolor{black}{#1}}

\usepackage{tikz}
\usetikzlibrary{arrows.meta}

\newtheorem{theorem}{Theorem}[section]
\newtheorem{lemma}[theorem]{Lemma}
\newtheorem{proposition}[theorem]{Proposition}
\newtheorem{corollary}[theorem]{Corollary}
\theoremstyle{remark}
\newtheorem{remark}[theorem]{Remark}

\hypersetup{
    colorlinks=true,
    linkcolor=blue,
    citecolor=cyan,
    urlcolor=blue
}
\allowdisplaybreaks

\newcommand{\RRd}{{\mathbb R}^d}
\newcommand{\tstar}{t_{\ast}}
\newcommand{\Pone}{P_{1}}
\newcommand{\Ptwo}{P_{2}}

\newcommand{\vect}[1]{\boldsymbol{\mathbf{#1}}}
\newcommand{\Rd}{\mathbb{R}^d}
\newcommand{\II}{\vect{I}}
\newcommand{\nn}{\vect{n}}
\newcommand{\ff}{\vect{f}}
\newcommand{\uu}{\vect{u}}
\newcommand{\vv}{\vect{v}}
\newcommand{\ww}{\vect{w}}
\newcommand{\zz}{\vect{z}}
\newcommand{\xx}{\vect{x}}
\newcommand{\yy}{\vect{y}}
\newcommand{\phiphi}{\vect{\varphi}}
\newcommand{\tvv}{\tilde{\vect{v}}}
\newcommand{\Lprod}[2]{\left({#1},{#2}\right)}
\newcommand{\Hprod}[2]{\left({#1},{#2}\right)_1}
\newcommand{\Vh}{V_h}
\newcommand{\Qh}{Q_h}
\newcommand{\uuh}{\vect{u}_h}
\newcommand{\vvh}{\vect{v}_h}
\newcommand{\tuh}{\tilde{\vect{u}}_h}
\newcommand{\tvh}{\tilde{\vect{v}}_h}
\newcommand{\dotuh}{\dot{\vect{u}}_h}
\newcommand{\dotvh}{\dot{\vect{v}}_h}
\newcommand{\dottvh}{\dot{\tilde{\vect{v}}}_h}
\newcommand{\dotph}{\dot{p}_h}
\newcommand{\ph}{p_h}
\newcommand{\qh}{q_h}
\newcommand{\tph}{\tilde{p}_h}
\newcommand{\tpsi}{\tilde{\psi}}
\newcommand{\tphi}{\tilde{\phi}}
\newcommand{\hk}{h_{K}}
\newcommand{\ak}{a_{K}}
\newcommand{\Th}{\mathcal{T}_h}
\newcommand{\Tht}{\mathcal{T}_h(t)}
\newcommand{\Kt}{K(t)}
\newcommand{\Ko}{K(0)}
\newcommand{\FK}{F_{K(t)}}
\newcommand{\invFK}{F_{K(t)}^{-1}}
\newcommand{\dotFK}{\dot{F}_{K(t)}}
\newcommand{\Jac}{\mathbb{J}}
\newcommand{\tnabla}{\tilde{\nabla}}
\newcommand{\intO}[1]{\int_{\Omega}{#1}\,d\xx}

\newcommand{\dotX}{\dot{X}}
\newcommand{\dotXh}{\dot{X}_h}
\newcommand{\dotp}{\dot{p}}
\newcommand{\dotuu}{\dot{\vect{u}}}
\newcommand{\edotu}{\dot{\vect{e}}_{u}}
\newcommand{\edotp}{\dot{e}_{p}}
\newcommand{\mdot}[1]{\overset{\boldsymbol{\cdot}}{#1}}
\newcommand{\barsigma}{\overline{\sigma}}

\title{Mesh sensitivity and convergence of the finite element material derivative for the Stokes problem}
\author{Julius Fergy Tiongson Rabago\thanks{Faculty of Mathematics and Physics, Kanazawa University, Kanazawa, Japan
  (\texttt{rabagojft@se.kanazawa-u.ac.jp}).}\, \orcidlink{0000-0003-0971-6307}
  \and Hirofumi Notsu\thanks{Faculty of Mathematics and Physics, Kanazawa University, Kanazawa, Japan
  (\texttt{notsu@se.kanazawa-u.ac.jp}).}\, \orcidlink{0000-0001-8649-2488}
}

\begin{document}

\maketitle

\begin{abstract}

We study the sensitivity of finite element solutions of the Stokes problem to mesh perturbations.
Following the analysis of linear elliptic equations by He and Huang (2021), we represent mesh perturbations by smooth vector fields that describe the motion of mesh vertices.
We derive the finite element equations satisfied by the material derivatives of the discrete velocity and pressure, and establish bounds for these derivatives in terms of the deformation field and its gradient. 
These bounds hold in any dimension, for arbitrary-order finite element methods on unstructured simplicial meshes, without requiring shape regularity. 
The dependence on the mesh enters only through the maximum element aspect ratio (the ratio of the element diameter to its minimum height) and the discrete inf-sup constant. 
We also establish bounds for the derivatives when the deformation fields are nonsmooth but have bounded velocities at the mesh vertices.
For the continuous Stokes solution, differentiability of the resolvent yields bounded material derivatives of the velocity and pressure and characterizes them in terms of the deformation field.
For shape-regular meshes and sufficiently regular Stokes solutions, the discrete material derivatives converge to their continuous counterparts at first order in the mesh size in the energy norm. This rate is limited by the gradient approximation error of the piecewise-linear mesh velocity.
On convex domains, a duality argument yields second-order convergence of the discrete velocity derivative in the square-integrable norm. 
This result requires only a second-order pointwise approximation bound for the mesh velocity.
Numerical experiments using Taylor–Hood elements and both smooth and nonsmooth deformation fields confirm the predicted rates.
\bigskip


\end{abstract}

\tableofcontents

\section{Introduction}
\label{sec:Introduction}

We study how the finite element (FE) solution of the Stokes problem depends on the mesh.
The Stokes problem is the model mixed (saddle-point) problem of incompressible fluid mechanics.
Its FE approximation is well understood: for inf-sup-stable velocity--pressure pairs and sufficiently regular solutions, quasi-optimal \textit{a priori} error estimates are available; see, e.g., \cite[Chaps.~5 and~12]{BrennerScott2008}, \cite[Chap.~3]{Ciarlet2002}, \cite[Chaps.~32 and~53--54]{ErnGuermond2021b}, \cite[pp.~112--367]{GiraultRaviart1986}, and \cite{BoffiBrezziFortin2013}.
A unified analysis of mixed finite element methods for the Stokes problem is developed in \cite{Stenberg1984}, while \cite{HuberEtAl2015} discusses solution techniques for the discrete system.
The regularity required by these estimates is known for the relevant classes of domains: convex polygons \cite{KelloggOsborn1976}, two- or three-dimensional domains with corners \cite{Dauge1989}, and \fergy{sufficiently smooth (e.g., $C^{1,1}$) domains} in arbitrary dimension \cite{AmroucheGirault1991}.
These estimates apply to mesh families satisfying the required assumptions.
They describe error decay under refinement (see Proposition~\ref{prop:estimate_for_Stokes_solution}) and control the error on each mesh in such a family.
However, they do not compare FE solutions on different meshes or establish continuous dependence on the mesh.

This distinction is relevant in computations involving mesh refinement or adaptation.
In moving mesh and $r$-adaptive methods, the mesh is governed by equations of its own and is relocated together with the computed solution \cite{HuangRenRussell1994,HuangRussell1999,CaoHuangRussell1999,CaoHuangRussell2003,BuddHuangRussell2009,HuangRussell2011,HuangKamenski2015}; the reliability of such methods rests on the generated meshes remaining nonsingular \cite{HuangRussell1997,HuangKamenski2018}, and discrete solution properties, such as nonnegativity preservation for Nagumo-type nonlinear equations, can depend on the mesh on which the approximation is taken \cite{LiHuang2017}.
Mesh movement is also inherent in computations involving domain changes: in shape optimization and free boundary problems governed by the Stokes equation, the state equation is solved repeatedly on successively deformed domains and their associated meshes \cite{HaslingerMakinen2003,BouchonPeichlSayehTouzani2017,RabagoNotsu2024,RabagoAfraitesNotsu2025}.
In these settings, the discrete Stokes solution is evaluated on changing meshes, and the computation presupposes that the solution responds stably to these changes, and differentiably whenever its derivatives are required.
This is precisely the question that the error estimates do not address.

Continuous dependence of the FE solution on the mesh is commonly expected and has been observed numerically, at least for linear elliptic problems (see, e.g., \cite[Sects.~1 and~5]{HeHuang2021}).
Its theoretical study, however, appears to be limited.
According to \cite[Sect.~1]{HeHuang2021}, the only earlier bound for the change of the FE solution resulting from a mesh deformation was obtained in \cite{HeHuang2016}, for one-dimensional elliptic problems and linear finite elements, in the context of an \textit{a posteriori} error analysis on equidistributing meshes.
In \cite[Thm.~4.2]{HeHuang2021}, the change of the FE solution is bounded in terms of the mesh deformation and its gradient, in any dimension, for arbitrary unstructured simplicial meshes, general linear elliptic equations, and general FE approximations, without a shape regularity assumption; nonsmooth mesh velocities are treated in \cite[Rem.~4.1]{HeHuang2021}.
Related, but different, questions have been studied in other contexts.
The analysis of moving mesh methods mainly concerns the generated meshes, as noted above, and time-dependent problems on moving meshes: the time derivative of FE functions on continuously deforming meshes is characterized in \cite{Lynch1982,JimackWathen1991}, the moving finite element method computes the nodal positions together with the solution \cite{MillerMiller1981}, and stability and error estimates are available for FE methods with time-dependent spaces \cite{Dupont1982} \fergy{(see also \cite{Putri2024})}, for arbitrary Lagrangian--Eulerian formulations on moving domains \cite{FormaggiaNobile1999,Gastaldi2001}, and for evolving surface FE methods, whose analysis relies on the transport property of the basis functions along the motion of the nodes \cite{DziukElliott2013}.
In shape optimization, derivatives of discretized state problems with respect to design variables that determine the mesh nodes are a standard tool for computing gradients \cite{HaslingerMakinen2003}.
These works, however, do not aim at bounds of the type \cite[Thm.~4.2]{HeHuang2021} for the change of the FE solution of a stationary problem on a fixed mesh under a perturbation of its vertices.
To the best of our knowledge, no such bound is available for saddle-point problems such as the Stokes equations.
\fergy{The present work addresses this gap for the Stokes equations and, as a separate contribution, establishes convergence of the proposed finite element method.}

Following the approach of \cite{HeHuang2021}, we represent mesh perturbations by smooth vector fields that move the mesh vertices and prove an analogous result for the Stokes problem with homogeneous Dirichlet boundary conditions on a polytopal domain $\Omega\subset\Rd$, for arbitrary unstructured simplicial meshes and arbitrary-order \fergy{inf-sup stable} FE spaces (Proposition~\ref{prop:main_estimate}).
The main difference from the elliptic case is the saddle-point structure, which we handle using the discrete inf-sup condition.
The resulting bound holds on each fixed mesh, for arbitrary-order methods and in any dimension, without a uniform shape regularity assumption.
Its dependence on the mesh enters only through the \fergy{maximum element aspect ratio $\max_K\hk/\ak$ (diameter over minimum height; see Section~\ref{sec:FE_formulation})} and the discrete inf-sup constant.
We also derive bounds for material derivatives associated with nonsmooth deformation fields with bounded nodal velocities.

Although the aforementioned bound establishes the stability of the material derivative $(\dotuh,\dotph)$ of the FE solution on each fixed mesh, it does not identify the quantity to which it converges as the mesh size $h\to0$.
To identify this limit, we introduce a mesh-independent object: the material derivative $(\dotuu,\dotp)$ of the continuous Stokes state, obtained by differentiating at $t=0$ the Stokes problems pulled back under $T_t\coloneqq\mathrm{id}+t\dotX$ (with $\dotX$ the deformation field), which is called a \textit{perturbation of the identity} in the context of shape optimization (see \cite[p.~46]{SokolowskiZolesio1992}).
Since $T_t$ maps $\Omega$ onto itself, the physical state does not change.
For a Stokes state $(\uu,p)\in H^2(\Omega)^d\times H^1(\Omega)$, the derivative of its pullback is its transport $\big((\nabla\uu)\dotX,\dotX\cdot\nabla p\big)$, up to a constant in the pressure.
We derive, bound, and identify this derivative in Section~\ref{sec:continuous_material_derivative}.
Material derivatives of states with respect to domain deformations are standard sensitivity variables in shape analysis \cite{SokolowskiZolesio1992,DelfourZolesio2011}; the transport formula makes the limit of the discrete construction explicit for the Stokes system.
The discrete construction in Sections~\ref{sec:Mesh_deformation_and_transformation_of_integrals}--\ref{sec:mesh_sensitivity_analysis} mirrors the continuous one, using an elementwise map in place of $T_t$.

For shape-regular mesh families \fergy{and sufficiently regular Stokes solutions}, we show in Section~\ref{sec:Convergence_rate} that $(\dotuh,\dotph)$ converges to $(\dotuu,\dotp)$ at first order in $h$ in the energy norm and that, on convex domains, $\dotuh$ converges to $\dotuu$ at second order in $L^2(\Omega)^d$.
\fergy{In our estimate, the first-order rate stems from} the gradient approximation error of the piecewise-linear mesh velocity\fergy{; the experiments show that it is attained}.
The second-order result follows from a duality argument that uses only the pointwise second-order approximation error of the mesh velocity and the regularity of the Stokes solution on convex polygons \cite{KelloggOsborn1976} \fergy{and polyhedra \cite{Dauge1989}}.
Numerical experiments with Taylor--Hood elements and smooth and nonsmooth deformation fields confirm the predicted rates (Section~\ref{sec:Numerical_experiments}).

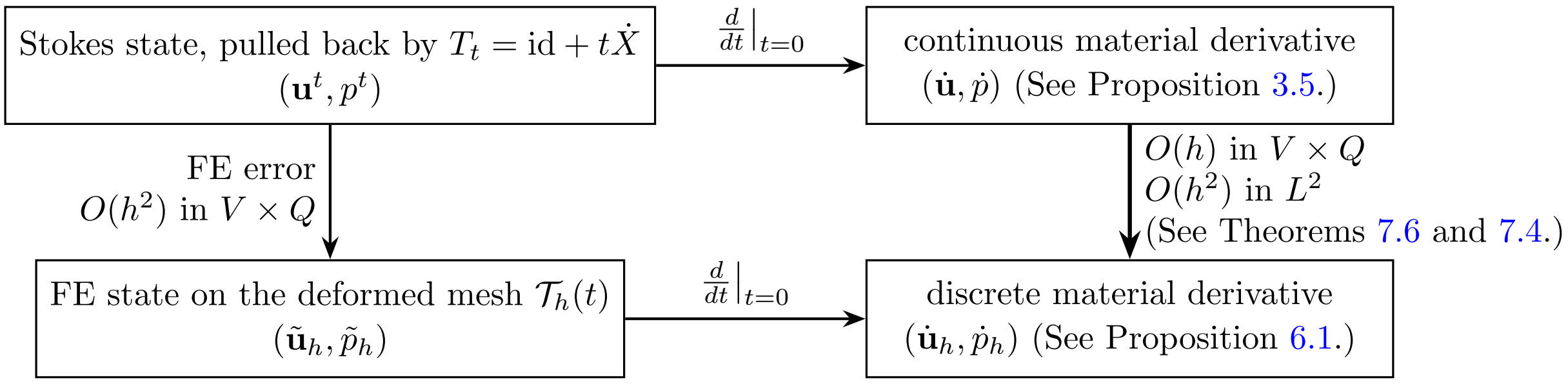
\begin{figure}[htp!]
\centering
\begin{tikzpicture}[
    >=Stealth,
    font=\small,
    box/.style={
        draw=black,
        line width=0.6pt,
        align=center,
        minimum width=5.4cm,
        minimum height=1.2cm,
        inner sep=4pt
    }
]

    \node[box] (A) at (0,2.6)
    {Stokes state, pulled back by $T_t=\mathrm{id}+t\dotX$\\[1pt]
    $(\uu^t,p^t)$};

    \node[box] (B) at (8.2,2.6)
    {continuous material derivative\\[1pt]
    $(\dotuu,\dotp)$ \text{(See Proposition~\ref{prop:continuous_material_derivative}.)}};

    \node[box] (C) at (0,0)
    {FE state on the deformed mesh $\Tht$\\[1pt]
    $(\tuh,\tph)$};

    \node[box] (D) at (8.2,0)
    {discrete material derivative\\[1pt]
    $(\dotuh,\dotph)$ \text{(See Proposition~\ref{prop:discrete_material_derivative}.)}}; 

    \draw[->,thick,black]
    (A) -- node[above]{$\frac{d}{dt}\big|_{t=0}$} (B);

    \draw[->,thick,black]
    (C) -- node[above]{$\frac{d}{dt}\big|_{t=0}$} (D);

    \draw[->,thick,black]
    (A) -- node[left,align=right]{FE error\\ $O(h^2)$ in $V\times Q$} (C);

    \draw[->,very thick,black]
    (B) -- node[right,align=left,text=black]{
        $O(h)$ in $V\times Q$\\
        $O(h^2)$ in $L^2$\\
        \text{(See Theorems~\ref{thm:L2_convergence_material_derivative} and \ref{thm:convergence_material_derivative}.)}
    } (D);

\end{tikzpicture}
\caption{Schematic diagram of the main results.}
\label{fig:flow}
\end{figure}
The paper is organized as follows.
Section~\ref{sec:The_Stokes_Problem} recalls the Stokes problem.
Section~\ref{sec:continuous_material_derivative} develops the continuous theory.
Section~\ref{sec:FE_formulation} recalls the FE formulation, and Section~\ref{sec:Mesh_deformation_and_transformation_of_integrals} develops the elementwise counterpart of the transformations of Section~\ref{sec:continuous_material_derivative}.
Section~\ref{sec:mesh_sensitivity_analysis} derives the discrete material derivative and its stability bound.
Section~\ref{sec:Convergence_rate} compares the discrete and continuous material derivatives and establishes the convergence rates.
\fergy{(A schematic diagram of the main results is shown in Figure~\ref{fig:flow}.)}
Section~\ref{sec:Numerical_experiments} presents numerical experiments with smooth and nonsmooth deformation fields, and Section~\ref{sec:conclusion} concludes and outlines directions for future work.

\section{The Stokes problem}
\label{sec:The_Stokes_Problem}

Let $\Omega\subset\Rd$, $d\geqslant2$, be a bounded connected open set with Lipschitz boundary $\Gamma\coloneqq\partial\Omega$.
The Stokes problem consists in finding a velocity $\uu$ and a pressure $p$ such that
\begin{equation}\label{eq:Stokes_problem}
-\nu\Delta\uu+\nabla p = \ff \text{ in }\Omega,\qquad\quad
\nabla\cdot\uu = 0 \text{ in }\Omega,\qquad\quad
\uu = \vect{0} \text{ on }\Gamma,
\end{equation}
where the viscosity $\nu>0$ is constant and $\ff\in H^1(\Omega)^d$.

Throughout, vectors are understood as column vectors.
For a vector field $\ww=(w_1,\dots,w_d)^{\top}$, \corr{we define its gradient $\nabla\ww$ as its Jacobian matrix (total derivative), that is, $(\nabla\ww)_{ij}=\partial w_i/\partial x_j$.}
For $d\times d$ matrices $A$ and $B$, we denote their Frobenius inner product (double contraction) by $A:B\coloneqq\sum_{i,j=1}^d A_{ij}B_{ij}$, $|A|_F$ is the Frobenius norm, and $\|A\|_2$ is the spectral norm; for a vector field $\theta$ we set $\|\theta\|_{L^\infty(\Omega)}\coloneqq\operatorname{ess\,sup}_{\Omega}|\theta|$ and $\|\nabla\theta\|_{L^\infty(\Omega)}\coloneqq\operatorname{ess\,sup}_{\Omega}\|\nabla\theta\|_2$.

Let $V\coloneqq H_0^1(\Omega)^d$ and $Q\coloneqq L_0^2(\Omega)\coloneqq\{q\in L^2(\Omega)\mid\intO{q}=0\}$, with the norms
\[
\|\vv\|_{{V}}\coloneqq\|\nabla\vv\|_{L^2(\Omega)},\qquad \|q\|_{{Q}}\coloneqq\|q\|_{L^2(\Omega)}.
\]
Let $C_P$ be the Poincar\'e constant, $\|\vv\|_{L^2(\Omega)}\leqslant C_P\|\vv\|_{{V}}$ for $\vv\in V$ \cite[Lem.~3.27]{ErnGuermond2021a}.
With $\Lprod{\cdot}{\cdot}$ the $L^2(\Omega)$ inner product, define
%
%
\begin{equation}\label{eq:product_and_forms}
\Hprod{\uu}{\vv}\coloneqq\intO{\nabla\uu:\nabla\vv},\qquad
a(\uu,\vv)\coloneqq\nu\Hprod{\uu}{\vv},\qquad
b(\vv,q)\coloneqq-\Lprod{q}{\nabla\cdot\vv},\qquad
\ell(\vv)\coloneqq\Lprod{\ff}{\vv}.
\end{equation}
%
%
The weak form of \eqref{eq:Stokes_problem} is: find $(\uu,p)\in V\times Q$ such that
\begin{equation}\label{eq:weak_form}
\left\{
\begin{aligned}
a(\uu,\vv)+b(\vv,p) &= \ell(\vv) &&\forall\vv\in V,\\
b(\uu,q) &= 0 &&\forall q\in Q.
\end{aligned}
\right.
\end{equation}
Problem \eqref{eq:weak_form} has a unique solution by the Babu\v{s}ka--Brezzi theorem \cite[Thm.~49.13 and Rem.~49.14]{ErnGuermond2021b} (see also \cite[Thm.~53.11]{ErnGuermond2021b}), because of the following properties:
\begin{enumerate}
\item[(i)] $a$ is coercive: 
\begin{equation}\label{eq:coercivity_BBtheorem}
	\corr{a(\vv,\vv)=\nu\|\vv\|_{{V}}^2\ \text{ for all $\vv\in V$};}
\end{equation}
\item[(ii)] $b$ satisfies the inf--sup condition: there is $\beta>0$ such that
\begin{equation}\label{eq:infsup_BBtheorem}
	\corr{\inf_{q\in Q,\,q\neq0}\ \sup_{\vv\in V,\,\vv\neq\vect{0}}\frac{b(\vv,q)}{\|\vv\|_{{V}}\|q\|_{{Q}}}\geqslant\beta.}
\end{equation}
\end{enumerate}
Property (ii) holds because $\Omega$ is a bounded connected open set with Lipschitz boundary \cite[Lem.~53.9]{ErnGuermond2021b}.
Testing \eqref{eq:weak_form} with $(\vv,q)=(\uu,p)$ gives $\nu\|\uu\|_{{V}}\leqslant C_P\|\ff\|_{L^2(\Omega)^d}$, and then (ii) gives $\beta\|p\|_{{Q}}\leqslant2C_P\|\ff\|_{L^2(\Omega)^d}$.
Hence there is $c_e\geqslant1$ such that
\begin{equation}\label{eq:estimate_for_the_solution}
\|\uu\|_{{V}}+\|p\|_{{Q}}\leqslant c_e\|\ff\|_{L^2(\Omega)^d},\qquad\quad
\nu\|\uu\|_{{V}}+\|p\|_{{Q}}\leqslant c_e\|\ff\|_{L^2(\Omega)^d};
\end{equation}
for instance, $c_e=\max\{1,C_P(\max\{1,\nu^{-1}\}+2/\beta)\}$.

\section{The material derivative in the continuous setting}
\label{sec:continuous_material_derivative}
We construct the whole-domain analogue of the elementwise approach. This involves a family of transformations $T_t$ of $\Omega$, the Stokes problems pulled back by $T_t$, and the material derivatives of their solutions.

\subsection{Domain transformations}
\label{subsec:continuous_material_derivative_problem}

Let $\dotX$ satisfy
\begin{itemize}
\item[(A1)] $\dotX\in W^{2,\infty}(\Omega)^d$ and
$\dotX=\vect 0$ on $\Gamma$,
\end{itemize}
and set
\begin{equation}\label{eq:POI}
	T_t\coloneqq\mathrm{id}+t\dotX.
\end{equation}
By Lemma~\ref{lem:bi-Lipschitz} in \corr{Appendix~\ref{app:proofs}}, for
$|t|L<1$, where
$L\coloneqq\|\nabla\dotX\|_{L^\infty(\Omega)}$,
the zero extension of $\dotX$ is globally Lipschitz on
$\RRd$, and $T_t$ is a bi-Lipschitz bijection of
$\RRd$ satisfying
$T_t(\Omega)=\Omega$ and fixing $\Gamma$ pointwise.
At the discrete level, this corresponds to holding the
boundary vertices fixed, see \eqref{eq:mesh_perturbation}.
Consequently, the Stokes problem posed on
$T_t(\Omega)=\Omega$ coincides with \eqref{eq:weak_form},
and thus has the same solution $(\uu,p)$ for every such $t$.
What depends on $t$ is the representation $\uu\circ T_t$ of the state in the coordinates $\xx=T_t^{-1}(\yy)$, just as the FE solution on a deformed mesh is represented on the undeformed mesh in Section~\ref{sec:mesh_sensitivity_analysis}.

We define
\[
I_t\coloneqq\det\nabla T_t,\qquad
M_t\coloneqq(\nabla T_t)^{-\top},\qquad
A_t\coloneqq I_tM_t^\top M_t,\qquad
C_t\coloneqq I_tM_t=I_t(\nabla T_t)^{-\top}.
\]
The quantities $I_t$, $M_t$, $A_t$ are those used in shape sensitivity analysis with the perturbation of the identity $T_t$, see, for example, \cite[Sect.~2.1]{BacaniRabago2015}; the matrix $C_t$, which transports the divergence, is needed for the pressure.
Properties (P2)--(P4) below for $I_t$ and $A_t$ are stated in \cite[Lem.~1]{BacaniRabago2015} for two-dimensional domains and $\dotX\in C^{1,1}$; see also \cite[Lem.~2.31]{SokolowskiZolesio1992} for $\dot I(0)$.
Property (P5) is the analogue, for $T_t=\mathrm{id}+t\dotX$, of \cite[Prop.~2.72(i)]{SokolowskiZolesio1992} with $m=1$, $p=2$ (see also \cite[Prop.~2.32]{SokolowskiZolesio1992}).
We include short proofs in Appendix~\ref{app:proofs}.

\begin{lemma}\label{lem:Tt_properties_appx}
\corr{Under (A1), there} is $\tstar>0$ such that, for $|t|<\tstar$:
\begin{enumerate}
\item[\textnormal{(P1)}] $\displaystyle\int_{\Omega}\varphi\,d\yy=\int_\Omega(\varphi\circ T_t)\,I_t\,d\xx$ for $\varphi\in L^1(\Omega)$;
\item[\textnormal{(P2)}] $I_0=1$ and $M_0=A_0=C_0=\II$;
\item[\textnormal{(P3)}] $t\mapsto I_t$, $t\mapsto A_t$, $t\mapsto C_t$ are $C^1$ with values in $C(\overline{\Omega})$, and, with a dot denoting the derivative with respect to $t$,
\[
\dot I(0)=\nabla\cdot\dotX,\qquad
\dot A(0)=(\nabla\cdot\dotX)\II-\nabla\dotX-(\nabla\dotX)^\top,\qquad
\dot C(0)=(\nabla\cdot\dotX)\II-(\nabla\dotX)^\top;
\]
\item[\textnormal{(P4)}] there is $\gamma>0$ such that $A_t\xi\cdot\xi\geqslant\gamma|\xi|^2$ for all $\xi\in\Rd$, $\xx\in\overline{\Omega}$, $|t|<\tstar$;
\item[\textnormal{(P5)}] for $\varphi\in H^1(\Omega)$, the map $t\mapsto\varphi\circ T_t\in L^2(\Omega)$ is differentiable at $t=0$ with derivative $\nabla\varphi\cdot\dotX$; in particular, $\frac{d}{dt}(\ff\circ T_t)\big|_{t=0}=(\nabla\ff)\dotX$.
\end{enumerate}
Properties (P1) and (P5) also hold if $\dotX$ is replaced by a continuous vector field that vanishes on $\Gamma$ and is affine on each element of a simplicial triangulation of $\Omega$, such as the field $\dotXh$ of Section~\ref{sec:Mesh_deformation_and_transformation_of_integrals}.
\end{lemma}

\subsection{The pulled-back Stokes problem}
\label{appx:cont_pullback}

We derive the formulation of the Stokes problem on the reference domain by pulling back the problem under the deformation map \eqref{eq:POI}.
\begin{lemma}\label{lem:appx_cont_pullback}
Let $|t|<\tstar$, $\ww,\vv\in H^1(\Omega)^d$, and $q\in L^2(\Omega)$, and write
\[
	\ww^t\coloneqq\ww\circ T_t, \qquad\quad
	\vv^t\coloneqq\vv\circ T_t, \qquad\quad
	q^t\coloneqq q\circ T_t.
\]
Then
\begin{equation}\label{eq:pulled_back_forms}
\left\{
\begin{aligned}
a_t(\ww^t,\vv^t) &\coloneqq \intO{\nu(\nabla\ww^t)A_t:\nabla\vv^t}
= \int_{\Omega}\nu\nabla\ww:\nabla\vv\,d\yy\\
c_t(\vv^t,q^t) &\coloneqq \intO{q^t\,C_t:\nabla\vv^t}
= \int_{\Omega}q\,\nabla\cdot\vv\,d\yy.
\end{aligned}
\right.
\end{equation}
\end{lemma}
%
%
\begin{proof}
The chain rule $\nabla\vv^t=[(\nabla\vv)\circ T_t]\,\nabla T_t$ \cite[Prop.~9.5, p.~270]{Brezis2011} (see also \cite[Cor.~2.25, p.~22]{ErnGuermond2021a}) gives $(\nabla\vv)\circ T_t=(\nabla\vv^t)M_t^\top$.
Since $(XM^\top):(YM^\top)=X:(YM^\top M)$ and $M_t^\top M_t$ is symmetric,
\[
[(\nabla\ww)\circ T_t]:[(\nabla\vv)\circ T_t]=\nabla\ww^t:((\nabla\vv^t)M_t^\top M_t)=((\nabla\ww^t)M_t^\top M_t):\nabla\vv^t,
\]
and (P1) gives the first identity.

For the second identity, $\operatorname{tr}(XM^\top)=M:X$ yields $(\nabla\cdot\vv)\circ T_t=\operatorname{tr}((\nabla\vv^t)M_t^\top)=M_t:\nabla\vv^t$, and (P1) gives
$\int_{\Omega}q\,\nabla\cdot\vv\,d\yy=\intO{q^t\,(M_t:\nabla\vv^t)\,I_t}=\intO{q^t\,C_t:\nabla\vv^t}$.
\end{proof}
%
%

For $\vv\in V$, $c_t(\vv,1)=\int_{\Omega}\nabla\cdot(\vv\circ T_t^{-1})\,d\yy=0$, so the pulled-back equations are insensitive to additive constants in the pressure.

Let $\uu^t\coloneqq\uu\circ T_t\in V$, and let $p^t\in Q$ be the zero-mean representative of $p\circ T_t$.
Since $\vv\mapsto\vv\circ T_t$ maps $V$ onto $V$, Lemma~\ref{lem:appx_cont_pullback}, (P1), and $\nabla\cdot\uu=0$ show that $(\uu^t,p^t)$ solves
\begin{equation}\label{eq:appx_cont_pulledback_state}
a_t(\uu^t,\vv)-c_t(\vv,p^t)=L_t(\vv)\ \ \forall\vv\in V,\qquad
c_t(\uu^t,q)=0\ \ \forall q\in Q,
\end{equation}
where
\[
	L_t(\vv)\coloneqq\intO{(\ff\circ T_t)\cdot\vv\,I_t};
\]
by Lemma~\ref{lem:appx_cont_uniform_stability} below, it is the unique solution.
Since $a_0=a$, $c_0(\vv,q)=\Lprod{q}{\nabla\cdot\vv}=-b(\vv,q)$, and $L_0=\ell$, problem \eqref{eq:appx_cont_pulledback_state} at $t=0$ is \eqref{eq:weak_form}.

\subsection{The material derivative of the Stokes state}
\label{subsec:continuous_material_derivative_statement}

For a vector field $\theta\in W^{1,\infty}(\Omega)^d$, let $N_\theta\coloneqq\nabla\theta+(\nabla\theta)^\top$ and, for $\vv,\ww\in V$ and $q,r\in Q$,
%
%
\begin{equation}\label{eq:functionals}
\left\{
\begin{aligned}
\mathcal B_\theta(\vv;\ww,r)&\coloneqq\intO{\nu\nabla\ww:(\nabla\vv)N_\theta}-\intO{r\,(\nabla\theta)^\top:\nabla\vv}-\intO{\big(\nu\nabla\ww:\nabla\vv-r\,\nabla\cdot\vv\big)\nabla\cdot\theta},\\
\mathcal L_\theta(\vv;\ww,r)&\coloneqq\mathcal B_\theta(\vv;\ww,r)-\intO{\theta\cdot(\nabla\vv)^\top\ff},\\
\widehat{\mathcal L}_\theta(q;\ww)&\coloneqq-\intO{q\,\nabla\cdot\ww\,\nabla\cdot\theta}+\intO{q\,(\nabla\theta)^\top:\nabla\ww}.
\end{aligned}
\right.
\end{equation}
All three are linear in $\theta$, and $\mathcal B_\theta$, $\widehat{\mathcal L}_\theta$ are linear in the state variables.

\begin{lemma}\label{lem:functional_bounds}
Let
\begin{equation}\label{eq:theta_vartheta_kappa_d}
	\theta\in W^{1,\infty}(\Omega)^d, \qquad
	\vartheta\coloneqq\max\{\|\nabla\theta\|_{L^\infty(\Omega)},\|\nabla\cdot\theta\|_{L^\infty(\Omega)}\}, \qquad
	\text{and}
	\qquad \kappa_d\coloneqq\max\{3,2\sqrt d\}.
\end{equation}
Then
\begin{equation}\label{eq:vartheta_bound}
	\vartheta\leqslant d\|\nabla\theta\|_{L^\infty(\Omega)},
\end{equation}
and for all $\vv,\ww\in V$ and $q,r\in Q$,
\begin{align}
|\mathcal B_\theta(\vv;\ww,r)|&\leqslant\kappa_d\,\vartheta\,\big(\nu\|\ww\|_{{V}}+\|r\|_{{Q}}\big)\|\vv\|_{{V}},\label{eq:B_bound}\\
\Big|\intO{\theta\cdot(\nabla\vv)^\top\ff}\Big|&\leqslant\|\theta\|_{L^\infty(\Omega)}\|\ff\|_{L^2(\Omega)^d}\|\vv\|_{{V}},\label{eq:f_bound}\\
|\widehat{\mathcal L}_\theta(q;\ww)|&\leqslant\kappa_d\,\vartheta\,\|\ww\|_{{V}}\|q\|_{{Q}}.\label{eq:Lhat_bound}
\end{align}
\end{lemma}

\begin{proof}
We have $|\nabla\cdot\theta|=|\operatorname{tr}\nabla\theta|\leqslant d\|\nabla\theta\|_2$, hence $\vartheta\leqslant d\|\nabla\theta\|_{L^\infty}$.
Pointwise, $|X:YN|\leqslant\|N\|_2|X|_F|Y|_F$, $|A:B|\leqslant|A|_F|B|_F\leqslant\sqrt d\|A\|_2|B|_F$, $|\nabla\cdot\vv|\leqslant\sqrt d|\nabla\vv|_F$, and $\|N_\theta\|_2\leqslant2\|\nabla\theta\|_2$.
Applying these to the three terms of $\mathcal B_\theta$ and using the Cauchy--Schwarz inequality,
\begin{align*}
|\mathcal B_\theta(\vv;\ww,r)|
&\leqslant\big[(2\|\nabla\theta\|_{L^\infty}
+\|\nabla\cdot\theta\|_{L^\infty})\nu\|\ww\|_{{V}}
+\sqrt d\,(\|\nabla\theta\|_{L^\infty}
+\|\nabla\cdot\theta\|_{L^\infty})\|r\|_{{Q}}\big]\|\vv\|_{{V}}\\
&\leqslant\big[3\vartheta\nu\|\ww\|_{{V}}
+2\sqrt d\,\vartheta\|r\|_{{Q}}\big]\|\vv\|_{{V}}\\
&\leqslant\max\{3,2\sqrt d\}\,
\vartheta\big(\nu\|\ww\|_{{V}}+\|r\|_{{Q}}\big)\|\vv\|_{{V}}\\
&=\kappa_d\,\vartheta\,
\big(\nu\|\ww\|_{{V}}+\|r\|_{{Q}}\big)\|\vv\|_{{V}}.
\end{align*}
which gives \eqref{eq:B_bound}.
Estimate \eqref{eq:f_bound} is immediate, and \eqref{eq:Lhat_bound} follows in the same way from
\[
	|\widehat{\mathcal L}_\theta(q;\ww)|\leqslant\sqrt d\,(\|\nabla\cdot\theta\|_{L^\infty}+\|\nabla\theta\|_{L^\infty})\|\ww\|_{{V}}\|q\|_{{Q}}.
\]
\end{proof}

\begin{lemma}\label{lem:f_identity}
For \[
	\theta\in W^{1,\infty}(\Omega)^d,
	\qquad \ff\in H^1(\Omega)^d,
	\qquad \text{and} \qquad
	\vv\in V,
\]
we have
\[
\intO{\Big[(\nabla\ff)\theta\cdot\vv+(\ff\cdot\vv)\,\nabla\cdot\theta\Big]}=-\intO{\theta\cdot(\nabla\vv)^\top\ff}.
\]
\end{lemma}

\begin{proof}
The function $g\coloneqq\ff\cdot\vv$ belongs to $W_0^{1,1}(\Omega)$, so $g\theta\in W^{1,1}(\Omega)^d$ has zero trace and $\int_\Omega\nabla\cdot(g\theta)\,d\xx=0$, that is, $\int_\Omega g\,\nabla\cdot\theta\,d\xx=-\int_\Omega\theta\cdot\nabla g\,d\xx$.
Since $\nabla g=(\nabla\ff)^\top\vv+(\nabla\vv)^\top\ff$, we have $\theta\cdot\nabla g=(\nabla\ff)\theta\cdot\vv+\theta\cdot(\nabla\vv)^\top\ff$, and the claim follows.
\end{proof}

The following proposition establishes the main result of this section.
\begin{proposition}\label{prop:continuous_material_derivative}
Consider the notation introduced in \eqref{eq:functionals} and assume (A1).
\corr{Then, the} map $t\mapsto(\uu^t,p^t)\in V\times Q$ is differentiable at $t=0$, and its derivative $(\dotuu,\dotp)$ is the unique pair in $V\times Q$ such that
\begin{equation}\label{eq:continuous_material_derivative}
\left\{
\begin{aligned}
a(\dotuu,\vv) \, \corr{ +\, b(\vv, \dotp)}&=\mathcal L_{\dotX}(\vv;\uu,p) &&\forall\vv\in V,\\
\corr{- \, b(q,\dotuu)}&=\widehat{\mathcal L}_{\dotX}(q;\uu) &&\forall q\in Q.
\end{aligned}
\right.
\end{equation}
\end{proposition}

In the terminology of shape sensitivity analysis, $(\dotuu,\dotp)$ is the material derivative of the state \cite[Def.~2.71]{SokolowskiZolesio1992}.
We prove Proposition~\ref{prop:continuous_material_derivative} (see further below) by differentiating the solution operator of \eqref{eq:appx_cont_pulledback_state}.
This uses the stability of the pulled-back problems in the mixed (Babu\v{s}ka--Brezzi) framework, uniformly in $t$ (Lemma~\ref{lem:appx_cont_uniform_stability}), and the differentiability of the inverse of an operator in the operator norm (Lemma~\ref{lem:appx_cont_resolvent_diff}).

\begin{lemma}\label{lem:appx_cont_uniform_stability}
Consider the notation introduced in \eqref{eq:product_and_forms} and \eqref{eq:pulled_back_forms}.
\corr{Then, there} exist $t_1\in(0,\tstar]$ and $\beta_2>0$ such that, for all $|t|<t_1$,
\[
a_t(\vv,\vv)\geqslant\nu\gamma\|\vv\|_{{V}}^2\quad\forall\vv\in V,
\qquad\qquad
\inf_{q\in Q,\,q\neq0}\ \sup_{\vv\in V,\,\vv\neq\vect0}\frac{c_t(\vv,q)}{\|\vv\|_{{V}}\|q\|_{{Q}}}\geqslant\beta_2.
\]
Consequently, there is $C_{\flat}>0$ independent of $t$ such that, for $|t|<t_1$,
\begin{equation}\label{eq:appx_cont_stability_estimate}
\|\ww\|_{{V}}+\|q\|_{{Q}}\leqslant C_{\flat}\big(\|F\|_{V'}+\|G\|_{Q'}\big)
\end{equation}
whenever $(\ww,q)\in V\times Q$, $F\in V'$, and $G\in Q'$ satisfy 
\begin{equation}\label{eq:at_ct}
\left\{
\begin{aligned}
a_t(\ww,\vv)-c_t(\vv,q)&=F(\vv) &&\forall\vv\in V,\\
c_t(\ww,\varphi)&=G(\varphi) &&\forall\varphi\in Q.
\end{aligned}
\right.
\end{equation}

\end{lemma}

\begin{proof}
Coercivity follows from (P4).
For the inf--sup condition, $c_0=-b$ (see~\eqref{eq:product_and_forms}), and replacing $\vv$ by $-\vv$ shows that $c_0$ satisfies (ii) with the same constant $\beta$ \corr{in Section~\ref{sec:The_Stokes_Problem}}.
Moreover,
\[
	|c_t(\vv,q)-c_0(\vv,q)|
	=\left|\intO{q\,(C_t-\II):\nabla\vv} \right|
	\leqslant\max_{\overline{\Omega}}|C_t-\II|_F\,\|q\|_{{Q}}\|\vv\|_{{V}}.
\]
By (P2)--(P3), there is $t_1 > 0$ such that $\max_{\overline{\Omega}}|C_t-\II|_F\leqslant\beta/2$ for $|t|<t_1$, hence
$\sup_{\vv}c_t(\vv,q)/\|\vv\|_{{V}}\geqslant(\beta-\beta/2)\|q\|_{{Q}}$, so $\beta_2=\beta/2$.
Finally, $A_t$ and $C_t$ are bounded in $L^\infty$ uniformly in $t$, hence so are the continuity constants of $a_t$ and $c_t$, and \eqref{eq:appx_cont_stability_estimate} follows from the Babu\v{s}ka--Brezzi theorem \cite[Thm.~49.13, p.~358]{ErnGuermond2021b}, applied with the bilinear form $-c_t$ in place of $b$: the constants in its \textit{a priori} estimates \cite[Eq.~(49.38) p.~358]{ErnGuermond2021b} depend only on the inf--sup constants of $a_t$ and $-c_t$, which are bounded below by $\nu\gamma$ and $\beta_2$, and on the continuity constant of $a_t$.
\end{proof}

Following the notations in \cite[Rem.~4.2.2, p.~224]{BoffiBrezziFortin2013}, define the bounded linear operator $\mathcal A_t\colon V\times Q\to V'\times Q'$ by
\begin{equation}\label{eq:appx_cont_At_def}
\mathcal A_t(\ww,q)
\coloneqq\big(a_t(\ww,\cdot)-c_t(\cdot,q),\ c_t(\ww,\cdot)\big)\
\corr{
= \begin{pmatrix}
	\displaystyle \intO{\nu(\nabla\ww)A_t:\nabla (\cdot) } - \displaystyle \intO{q \,C_t:\nabla (\cdot)} \\[1em]
	\displaystyle \intO{(\cdot) \,C_t:\nabla\ww}
\end{pmatrix}^{\top}.
}
\end{equation}
By Lemma~\ref{lem:appx_cont_uniform_stability}, $\mathcal A_t$ is invertible for $|t|<t_1$, $\sup_{|t|<t_1}\|\mathcal A_t^{-1}\|\leqslant C_{\flat}$, and $(\uu^t,p^t)=\mathcal A_t^{-1}(L_t,0)$ (cf.~\cite[Thm.~4.2.2, p.~225]{BoffiBrezziFortin2013}).

\begin{lemma}\label{lem:appx_cont_resolvent_diff}
The maps $t\mapsto\mathcal A_t$ and $t\mapsto\mathcal A_t^{-1}$ are $C^1$ on $(-t_1,t_1)$ with values in the corresponding spaces of bounded operators, and
\begin{equation}\label{eq:appx_cont_At_dot}
\dot{\mathcal A}(0)(\ww,q)[\vv,\varphi]=\Big(\intO{\nu(\nabla\ww)\dot A(0):\nabla\vv}-\intO{q\,\dot C(0):\nabla\vv},\ \intO{\varphi\,\dot C(0):\nabla\ww}\Big),
\end{equation}
\begin{equation}\label{eq:appx_cont_resolvent_identity}
\frac{d}{dt}\mathcal A_t^{-1}\Big|_{t=0}=-\mathcal A_0^{-1}\,\dot{\mathcal A}(0)\,\mathcal A_0^{-1}.
\end{equation}
\end{lemma}


\begin{proof}
\corr{By (P3), $A_t$ and $C_t$ are $C^1$ in $t$ with values in $C(\overline{\Omega})$. 
Moreover, the first term of \eqref{eq:appx_cont_At_def} depends linearly on $(A_t,C_t)$, whereas the second term depends linearly only on $C_t$.
In addition,} the estimates defining $\mathcal A_t$ show that the dependence of $\mathcal A_t$ on $(A_t,C_t)$ is continuous in the corresponding operator norms.
Consequently, the difference quotients of $\mathcal A_t$ converge in the operator norm, and $t\mapsto\mathcal A_t$ is $C^1$ on $(-t_1,t_1)$.
Differentiating each term of \eqref{eq:appx_cont_At_def} with respect to $t$ amounts to replacing $A_t$ and $C_t$ by their respective derivatives.
In particular, evaluating at $t=0$ gives
\[
\dot{\mathcal A}(0)(\ww,q)[\vv,\varphi]
=\Big(\intO{\nu(\nabla\ww)\dot A(0):\nabla\vv}-\intO{q\,\dot C(0):\nabla\vv},\ \intO{\varphi\,\dot C(0):\nabla\ww}\Big),
\]
which proves \eqref{eq:appx_cont_At_dot}.

We next show the continuity of $t\mapsto\mathcal A_t^{-1}$ and then establish the differentiability of $\mathcal A_t^{-1}$.

For any $s,t\in(-t_1,t_1)$, the identity\footnote{$\mathcal A_s^{-1}\mathcal A_s
=\mathcal A_t^{-1}\mathcal A_t
=\mathrm{id}$ where $\mathrm{id}$ denotes the identity operator.}
$
\mathcal A_s^{-1}-\mathcal A_t^{-1}
=-\mathcal A_s^{-1}(\mathcal A_s-\mathcal A_t)\mathcal A_t^{-1}
$
and the uniform bound $\|\mathcal A_s^{-1}\|\leqslant C_{\flat}$ yield
\[
\|\mathcal A_s^{-1}-\mathcal A_t^{-1}\|
\leqslant\|\mathcal A_s^{-1}\|\,\|\mathcal A_s-\mathcal A_t\|\,\|\mathcal A_t^{-1}\|
\leqslant C_{\flat}\|\mathcal A_s-\mathcal A_t\|\,\|\mathcal A_t^{-1}\|.
\]
Since $t\mapsto\mathcal A_t$ is continuous in the operator norm, the right-hand side tends to zero as $s\to t$.
Hence $t\mapsto\mathcal A_t^{-1}$ is continuous in the operator norm.

Now, fix $t\in(-t_1,t_1)$ and let $\tau\neq0$ be sufficiently small such that $t+\tau\in(-t_1,t_1)$.
Applying the resolvent identity with $s=t+\tau$, we obtain
\[
\begin{aligned}
\frac{\mathcal A_{t+\tau}^{-1}-\mathcal A_t^{-1}}{\tau}
&=-\mathcal A_{t+\tau}^{-1}
\frac{\mathcal A_{t+\tau}-\mathcal A_t}{\tau}
\mathcal A_t^{-1}.
\end{aligned}
\]
By the continuity of $t\mapsto\mathcal A_t^{-1}$ and the differentiability of $t\mapsto\mathcal A_t$, we have, in the operator norm,
\[
\mathcal A_{t+\tau}^{-1}\to\mathcal A_t^{-1},
\qquad
\frac{\mathcal A_{t+\tau}-\mathcal A_t}{\tau}\to\dot{\mathcal A}(t),
\qquad
\text{as }\tau\to0.
\]
Therefore, passing to the limit in the preceding identity gives (cf.~\cite{Ciarlet1988})
\[
\frac{d}{dt}\mathcal A_t^{-1} \Big|_{t=0}
=-\mathcal A_t^{-1}\,\dot{\mathcal A}(t)\,\mathcal A_t^{-1} \Big|_{t=0}
=-\mathcal A_0^{-1}\,\dot{\mathcal A}(0)\,\mathcal A_0^{-1},
\]
which proves \eqref{eq:appx_cont_resolvent_identity}.

Finally, since $t\mapsto\mathcal A_t^{-1}$ and $t\mapsto\dot{\mathcal A}(t)$ are continuous in the corresponding operator norms, the expression $-\mathcal A_t^{-1}\,\dot{\mathcal A}(t)\,\mathcal A_t^{-1}$ is continuous in $t$.
Thus $t\mapsto\mathcal A_t^{-1}$ is $C^1$ on $(-t_1,t_1)$, as claimed.
\end{proof}

We now prove Proposition~\ref{prop:continuous_material_derivative}.
\begin{proof}[Proof of Proposition~\ref{prop:continuous_material_derivative}]
We differentiate $(\uu^t,p^t)=\mathcal A_t^{-1}(L_t,0)$ at $t=0$ and identify the derivative.
By (P3), (P5), and the product rule, $t\mapsto L_t\in V'$ is differentiable at $t=0$ with
\[
\dot L(0)[\vv]=\intO{\big[(\nabla\ff)\dotX\big]\cdot\vv}+\intO{(\ff\cdot\vv)\,\nabla\cdot\dotX}=-\intO{\dotX\cdot(\nabla\vv)^\top\ff},
\]
by Lemma~\ref{lem:f_identity} with $\theta=\dotX$.
Hence Lemma~\ref{lem:appx_cont_resolvent_diff} shows that $t\mapsto(\uu^t,p^t)$ is differentiable at $t=0$ in $V\times Q$, with
\[
(\dotuu,\dotp)=\mathcal A_0^{-1}\big[(\dot L(0),0)-\dot{\mathcal A}(0)(\uu,p)\big].
\]
Thus $\mathcal A_0(\dotuu,\dotp)=(\dot L(0),0)-\dot{\mathcal A}(0)(\uu,p)$, that is, by \eqref{eq:appx_cont_At_dot} and $c_0(\vv,q)=\Lprod{q}{\nabla\cdot\vv}$, for all $\vv\in V$ and $q\in Q$,
\begin{align*}
a(\dotuu,\vv)-\Lprod{\dotp}{\nabla\cdot\vv}&=\dot L(0)[\vv]-\intO{\nu(\nabla\uu)\dot A(0):\nabla\vv}+\intO{p\,\dot C(0):\nabla\vv},\\
\Lprod{q}{\nabla\cdot\dotuu}&=-\intO{q\,\dot C(0):\nabla\uu}.
\end{align*}
By (P3), $\dot A(0)=(\nabla\cdot\dotX)\II-N_{\dotX}$ and $\dot C(0)=(\nabla\cdot\dotX)\II-(\nabla\dotX)^\top$.
Since $N_{\dotX}$ is symmetric, $(\nabla\uu)\dot A(0):\nabla\vv=(\nabla\cdot\dotX)\nabla\uu:\nabla\vv-\nabla\uu:(\nabla\vv)N_{\dotX}$, and $\dot C(0):\nabla\vv=(\nabla\cdot\dotX)\nabla\cdot\vv-(\nabla\dotX)^\top:\nabla\vv$.
Inserting these identities and the expression for $\dot L(0)$ gives \eqref{eq:continuous_material_derivative}.
Uniqueness follows from (i)--(ii) \corr{(i.e., equations~\eqref{eq:coercivity_BBtheorem}--\eqref{eq:infsup_BBtheorem})} and the Babu\v{s}ka--Brezzi theorem \cite[Thm.~49.13, p.~358]{ErnGuermond2021b}.
\end{proof}

The next lemma identifies $(\dotuu,\dotp)$ and is used with a merely Lipschitz $\theta$ in Section~\ref{sec:Convergence_rate}.

\begin{lemma}\label{lem:closed_form}
Consider the notation introduced in \eqref{eq:product_and_forms} and \eqref{eq:functionals}.
Let $(\uu,p)$ solve \eqref{eq:weak_form} with $\uu\in H^2(\Omega)^d$ and $p\in H^1(\Omega)$, and let $\theta\in W^{1,\infty}(\Omega)^d$ with $\theta=\vect0$ on $\Gamma$.
Then $\ww_\theta\coloneqq(\nabla\uu)\theta$ belongs to $V$, and for all $\vv\in V$ and $q\in Q$,
\begin{equation}\label{eq:closed_form_identity}
a(\ww_\theta,\vv)\, \corr{+\, b(\vv, \theta\cdot\nabla p)}=\mathcal L_\theta(\vv;\uu,p),
\qquad
\corr{-\, b(\ww_\theta, q)} =\widehat{\mathcal L}_\theta(q;\uu).
\end{equation}
In particular, under (A1),
\begin{equation}\label{eq:dot_u_dot_p}
\dotuu=(\nabla\uu)\dotX
\qquad\text{and}\qquad
\dotp=\dotX\cdot\nabla p-|\Omega|^{-1}\intO{\dotX\cdot\nabla p}.
\end{equation}
\end{lemma}

\begin{proof}
We verify \eqref{eq:closed_form_identity} in components, with summation over repeated indices and $\partial_i\coloneqq\partial/\partial x_i$; the last claim then follows from the uniqueness in Proposition~\ref{prop:continuous_material_derivative}, since $\Lprod{c}{\nabla\cdot\vv}=0$ for every constant $c$ and $\vv\in V$.

The components $w_j=\theta_k\partial_ku_j$ of $\ww_\theta$ belong to $H^1(\Omega)$, with $\partial_iw_j=\partial_i\theta_k\,\partial_ku_j+\theta_k\,\partial_i\partial_ku_j$, and vanish on $\Gamma$ with $\theta$; hence $\ww_\theta\in V$.

Since $\nabla\cdot\uu=0$, we have $\nabla\cdot\ww_\theta=\partial_j\theta_k\,\partial_ku_j=(\nabla\theta)^\top:\nabla\uu$ and $\widehat{\mathcal L}_\theta(q;\uu)=\Lprod{q}{(\nabla\theta)^\top:\nabla\uu}$, which gives the second identity.
For the first, both sides are continuous on $V$, so it suffices to take $\vv\in C_c^\infty(\Omega)^d$.
Testing \eqref{eq:weak_form} with $\vv\in C_c^\infty(\Omega)^d$ and integrating by parts shows that $-\nu\Delta\uu+\nabla p-\ff\in L^2(\Omega)^d$ vanishes as a distribution, so \eqref{eq:Stokes_problem} holds a.e.\ in $\Omega$ (cf.\ \cite[Prop.~53.7, p.~408]{ErnGuermond2021b}).
Hence the last term of $\mathcal L_\theta$ (see \eqref{eq:functionals}) equals $\intO{\theta_k\,\partial_kv_j\,(\nu\,\partial_i\partial_iu_j-\partial_jp)}$, so that
\begin{align*}
\mathcal L_\theta(\vv;\uu,p)
&=\nu\intO{\big[\partial_iu_j\,(\partial_i\theta_k+\partial_k\theta_i)\,\partial_kv_j-\partial_k\theta_k\,\partial_iu_j\,\partial_iv_j+\theta_k\,\partial_kv_j\,\partial_i\partial_iu_j\big]}\\
&\qquad+\intO{\big[-p\,\partial_j\theta_k\,\partial_kv_j+p\,\partial_k\theta_k\,\partial_jv_j-\theta_k\,\partial_kv_j\,\partial_jp\big]}.
\end{align*}
Integrating by parts in $\partial_i$ and then in $\partial_k$ in the first identity below, and in $\partial_j$ in the second,
\begin{align*}
\nu\intO{\theta_k\,\partial_kv_j\,\partial_i\partial_iu_j}&=\nu\intO{\big[-\partial_iu_j\,\partial_i\theta_k\,\partial_kv_j+\big(\partial_k\theta_k\,\partial_iu_j+\theta_k\,\partial_k\partial_iu_j\big)\partial_iv_j\big]},\\
-\intO{\theta_k\,\partial_kv_j\,\partial_jp}&=\intO{p\,\big(\partial_j\theta_k\,\partial_kv_j+\theta_k\,\partial_k\partial_jv_j\big)}.
\end{align*}
Inserting the first identity and exchanging $i$ and $k$ in the remaining term $\partial_iu_j\,\partial_k\theta_i\,\partial_kv_j$, the first line of $\mathcal L_\theta(\vv;\uu,p)$ becomes
\[
\nu\intO{\big(\partial_i\theta_k\,\partial_ku_j+\theta_k\,\partial_i\partial_ku_j\big)\partial_iv_j}=a(\ww_\theta,\vv).
\]
Inserting the second, the second line becomes $\intO{p\,\partial_k(\theta_k\,\nabla\cdot\vv)}=-\Lprod{\theta\cdot\nabla p}{\nabla\cdot\vv}$.
\end{proof}

Without additional regularity, the formula for $\dotuu$ still holds: differentiability of $t\mapsto\uu^t=\uu\circ T_t$ in $V$ implies differentiability in $L^2(\Omega)^d$ with the same derivative, which is $(\nabla\uu)\dotX$ by (P5).
In the terminology of \cite[Def.~2.85, p.~111]{SokolowskiZolesio1992}, the shape derivative $\dotuu-(\nabla\uu)\dotX$ of the velocity therefore vanishes, as expected since $T_t(\Omega)=\Omega$; compare \cite[Prop.~2.72, p.~99]{SokolowskiZolesio1992}, which gives the material derivative of a fixed function restricted to a varying domain.

We close this section with the following corollary of Proposition~\ref{prop:continuous_material_derivative} on the continuous dependence of the solution $(\dotuu,\dotp)$ of \eqref{eq:continuous_material_derivative} on the deformation field $\dotX$.
\begin{corollary}\label{cor:continuous_dependence}
\corr{Under (A1), there} is $C>0$, depending only on $\Omega$, $\nu$, and $d$, such that
\begin{equation}\label{eq:continuous_dependence_estimate}
\|\dotuu\|_{{V}}+\|\dotp\|_{{Q}}\leqslant C\,\|\ff\|_{L^2(\Omega)^d}\Big(\|\dotX\|_{L^\infty(\Omega)}+\|\nabla\dotX\|_{L^\infty(\Omega)}\Big).
\end{equation}
\end{corollary}

\begin{proof}
By Proposition~\ref{prop:continuous_material_derivative}, $(\dotuu,\dotp)$ solves \eqref{eq:at_ct} at $t=0$ with $F=\mathcal L_{\dotX}(\cdot;\uu,p)$ and $G=\widehat{\mathcal L}_{\dotX}(\cdot;\uu)$.
Using equations \eqref{eq:theta_vartheta_kappa_d}--\eqref{eq:Lhat_bound} in Lemma~\ref{lem:functional_bounds} and \eqref{eq:estimate_for_the_solution}, we get the following estimates
\begin{align*}
\|F\|_{V'}&\leqslant\kappa_d\,d\,\|\nabla\dotX\|_{L^\infty}\big(\nu\|\uu\|_{{V}}+\|p\|_{{Q}}\big)+\|\dotX\|_{L^\infty}\|\ff\|_{L^2}\leqslant\big(\kappa_d\,d\,c_e\|\nabla\dotX\|_{L^\infty}+\|\dotX\|_{L^\infty}\big)\|\ff\|_{L^2},\\
\|G\|_{Q'}&\leqslant\kappa_d\,d\,\|\nabla\dotX\|_{L^\infty}\|\uu\|_{{V}}\leqslant\kappa_d\,d\,c_e\|\nabla\dotX\|_{L^\infty}\|\ff\|_{L^2}.
\end{align*}
At $t=0$, the constant in \eqref{eq:appx_cont_stability_estimate} can be chosen depending only on $\nu$, $\beta$, and $d$, since $a_0=a$ and $c_0=-b$ (cf.~\cite[Eq.~(49.38)]{ErnGuermond2021b}); denoting it by $C_{\mathrm B}$, we obtain \eqref{eq:continuous_dependence_estimate} with $C=C_{\mathrm B}\max\{1,2\kappa_d\,d\,c_e\}$.
\end{proof}

Estimate \eqref{eq:continuous_dependence_estimate} is the continuous counterpart of Proposition~\ref{prop:main_estimate}.

\section{Finite element formulation}
\label{sec:FE_formulation}

From now on, $\Omega$ is a polytope, so that it admits simplicial triangulations \cite[Chap.~5, p.~50]{ErnGuermond2021a}.
Let $\Th$ be a simplicial triangulation of $\Omega$ with generic element $K$ and vertices $\xx_0^K,\dots,\xx_d^K$.
Let $\hk$ be the diameter of $K$, and $\ak$ its minimum height, where the $i$th height is the distance from $\xx_i^K$ to the hyperplane containing the opposite facet; set $h\coloneqq\max_{K}\hk$.
A family of meshes is \emph{shape-regular} if $\max_{K\in\mathcal{T}_h}\hk/\ak\leqslant\barsigma$ for some $\barsigma$ independent of $h$; see \cite[Sect.~3.3, Eq.~(3.72), p.~159]{HuangRussell2011} (cf.~\cite[Sect.~4.4, Eq.~(4.4.16), p.~108]{BrennerScott2008}).
This is equivalent to the usual definitions in terms of the radius $r_K$ of the ball inscribed in $K$.
Indeed, for each $i$, $K$ and hence its inscribed ball lie between the hyperplane of the facet $F_i$ opposite $\xx_i^K$ and the parallel hyperplane through $\xx_i^K$, which are at distance $a_i$ (the $i$th height); hence $2r_K\leqslant\ak$.
Decomposing $K$ into the $d+1$ simplices with apex at the center of the inscribed ball and bases $F_i$, and using $|F_i|=d|K|/a_i$ \cite[Sect.~14.1]{ErnGuermond2021a}, we get $r_K\sum_{i=0}^da_i^{-1}=1$, so $r_K\geqslant\ak/(d+1)$.
Hence $\hk/\ak\leqslant\hk/(2r_K)\leqslant\frac{d+1}2\,\hk/\ak$, and shape regularity as defined above is equivalent to shape regularity in the sense of \cite[Def.~11.2, p.~124]{ErnGuermond2021a} and to non-degeneracy in the sense of \cite[Def.~4.4.13]{BrennerScott2008}, which both bound $\hk/(2r_K)$.
We use this when we invoke results from these references.
We do not assume shape regularity in Sections~\ref{sec:FE_formulation}--\ref{sec:mesh_sensitivity_analysis}; we require only that every element is non-degenerate, that is, $\ak>0$.

For integers $k,l\geqslant1$, let $P_m(K)$ be the polynomials of degree at most $m$ on $K$, and define
\[
\Vh\coloneqq\{\vv_h\in C(\overline{\Omega})^d\cap V\mid\vv_h|_K\in P_k(K)^d\ \forall K\in\Th\},\qquad
\Qh\coloneqq\{\qh\in C(\overline{\Omega})\cap Q\mid\qh|_K\in P_l(K)\ \forall K\in\Th\}.
\]
The discrete Stokes problem is: find $(\uuh,\ph)\in\Vh\times\Qh$ such that
%
%
\begin{equation}\label{eq:discrete_weak_form}
\left\{
\begin{aligned}
a(\uuh,\vvh)\, \corr{+\, b(\vvh, \ph)}&=\ell(\vvh) &&\forall\vvh\in\Vh,\\
\corr{-\, b(\uuh, \qh)}&=0 &&\forall\qh\in\Qh.
\end{aligned}
\right.
\end{equation}
%
%
We assume that the pair $(\Vh,\Qh)$ satisfies the discrete inf--sup condition
\begin{equation}\label{eq:discrete_infsup}
\inf_{\qh\in\Qh,\,\qh\neq0}\ \sup_{\vvh\in\Vh,\,\vvh\neq\vect0}\frac{b(\vvh,\qh)}{\|\vvh\|_{{V}}\|\qh\|_{{Q}}}\geqslant\beta^\star>0.
\end{equation}
This holds, for instance, for the Taylor--Hood pair $(k,l)=(2,1)$ used in Sections~\ref{sec:Convergence_rate}--\ref{sec:Numerical_experiments}, with $\beta^\star$ independent of $h$, if $d\in\{2,3\}$ and the meshes belong to a shape-regular family in which every element has at most one facet on $\Gamma$ \cite[Lemmas~54.8 and~54.9, pp.~427, 429]{ErnGuermond2021b}; for $d=2$, see also \cite[Thm.~12.6.6]{BrennerScott2008} and the macroelement criterion \cite[Thm.~3.1]{Stenberg1984}.
Coercivity holds on $\Vh\subset V$ with the same constant $\nu$ as in (i) \corr{(i.e., equation~\eqref{eq:coercivity_BBtheorem})}.
Thus \eqref{eq:discrete_weak_form} is uniquely solvable \cite[Prop.~50.1]{ErnGuermond2021b}, and the argument preceding \eqref{eq:estimate_for_the_solution}, with $\beta^\star$ in place of $\beta$, shows that $(\uuh,\ph)$ satisfies \eqref{eq:estimate_for_the_solution}; enlarging $c_e$ if necessary, we use the same constant $c_e$ for the continuous and discrete problems.

The following estimate is standard: it follows from the quasi-optimality of the discrete solution \cite[Cor.~50.5, p.~366]{ErnGuermond2021b} (see \cite[Thm.~53.17]{ErnGuermond2021b} for the Stokes problem) and the approximation properties of the Taylor--Hood spaces (see \eqref{eq:approximation_property} below with $m=2$); for $d=2$, see also \cite[Thm.~12.6.7]{BrennerScott2008} with $s=1$.
It describes the decay of the error under refinement but not the dependence of $(\uuh,\ph)$ on the mesh.

\begin{proposition}\label{prop:estimate_for_Stokes_solution}
Let $(\uu,p)\in V\times Q$ solve \eqref{eq:weak_form} with $\uu\in H^2(\Omega)^d$ and $p\in H^1(\Omega)$, and let $(\uuh,\ph)$ be the Taylor--Hood solution of \eqref{eq:discrete_weak_form} on a mesh from a shape-regular family for which $\beta^\star$ is independent of $h$.
Then there is $C>0$ independent of $h$ such that
\[
\|\uu-\uuh\|_{{V}}+\|p-\ph\|_{{Q}}\leqslant Ch\big(\|\uu\|_{H^2(\Omega)^d}+\|p\|_{H^{1}(\Omega)}\big).
\]
\end{proposition}

The next lemma is used for both the stability estimate (Section~\ref{sec:mesh_sensitivity_analysis}) and the error estimates (Section~\ref{sec:Convergence_rate}).
For $R_1=R_2=0$ it reduces to a quasi-optimal error estimate as in \cite[Cor.~50.5]{ErnGuermond2021b}; the residuals $R_1$, $R_2$ enter as consistency errors, as in Strang's first lemma \cite[Lem.~27.12, p.~50]{ErnGuermond2021b}.
We give a short proof with explicit constants.
Let
\[
	\|R_1\|_{\Vh'}\coloneqq\sup_{\vvh\in\Vh\setminus\{\vect0\}} \frac{|R_1(\vvh)|}{\|\vvh\|_{{V}}}
	\qquad\text{and}\qquad
	\|R_2\|_{\Qh'}\coloneqq\sup_{\qh\in\Qh\setminus\{0\}} \frac{|R_2(\qh)|}{\|\qh\|_{{Q}}}.
\]

\begin{lemma}\label{lem:abstract_strang}
Let $(\ww,r)\in V\times Q$ and $(\ww_h,r_h)\in\Vh\times\Qh$, and let $R_1$, $R_2$ be linear functionals on $\Vh$, $\Qh$ such that
\begin{equation}\label{eq:abstract_error_relation}
a(\ww-\ww_h,\vvh)+b(\vvh,r-r_h)=R_1(\vvh),\qquad
-b(\ww-\ww_h,\qh)=R_2(\qh)\qquad\forall(\vvh,\qh)\in\Vh\times\Qh.
\end{equation}
Then, for every $(\vvh,\qh)\in\Vh\times\Qh$,
\begin{equation}\label{eq:abstract_strang_estimate}
\|\ww-\ww_h\|_{{V}}+\|r-r_h\|_{{Q}}\leqslant C_{\mathrm S}\Big(\|\ww-\vvh\|_{{V}}+\|r-\qh\|_{{Q}}+\|R_1\|_{\Vh'}+\|R_2\|_{\Qh'}\Big),
\end{equation}
where $C_{\mathrm S}$ depends only on $\nu$, $\beta^\star$, and $d$.
\end{lemma}

\begin{proof}
The proof is standard, and we follow the approach presented in \cite[Part XI, Chap.~50.1]{ErnGuermond2021b}.

Let
\[
\begin{aligned}
\eta_w &\coloneqq \ww-\vvh,
&\qquad \eta_r &\coloneqq r-\qh,\\
\phi_w &\coloneqq \vvh-\ww_h\in\Vh,
&\qquad \phi_r &\coloneqq \qh-r_h\in\Qh,
\end{aligned}
\]
so that
\[
\ww-\ww_h = \eta_w+\phi_w,
\qquad \quad
r-r_h = \eta_r+\phi_r.
\]
We bound $\phi_w$ and $\phi_r$ in terms of $\rho_1\coloneqq\|R_1\|_{\Vh'}$, $\rho_2\coloneqq\|R_2\|_{\Qh'}$, and the approximation errors $\eta_w,\eta_r$, and conclude by the triangle inequality.
By \eqref{eq:abstract_error_relation}, for all $(\vvh', \qh') \in \Vh \times \Qh$,
\begin{align}
a(\phi_w,\vvh')+b(\vvh',\phi_r)&=R_1(\vvh')-a(\eta_w,\vvh')-b(\vvh',\eta_r),\label{eq:phi_eq_1}\\
-b(\phi_w,\qh')&=R_2(\qh')+b(\eta_w,\qh').\label{eq:phi_eq_2}
\end{align}
In light of \eqref{eq:product_and_forms}, we have for $\ww,\vv\in V$ and $q\in Q$,
\[
	|a(\ww,\vv)|\leqslant\nu\|\ww\|_{{V}}\|\vv\|_{{V}}
	\qquad\text{and}\qquad
	|b(\vv,q)|\leqslant\sqrt d\,\|q\|_{{Q}}\|\vv\|_{{V}}.
\]
Let $K_0\coloneqq\max\{1,\nu,\sqrt d\}$ and ${\Psi}\coloneqq\rho_1+\rho_2+\|\eta_w\|_{{V}}+\|\eta_r\|_{{Q}}$, and set $S\coloneqq K_0{\Psi}$.
Choosing $\vvh'=\phi_w$ in \eqref{eq:phi_eq_1} and $\qh'=\phi_r$ in \eqref{eq:phi_eq_2} and adding, the terms $b(\phi_w,\phi_r)$ cancel, and
\begin{align*}
\nu\|\phi_w\|_{{V}}^2=a(\phi_w,\phi_w)
&\leqslant\big(\rho_1+\nu\|\eta_w\|_{{V}}+\sqrt d\|\eta_r\|_{{Q}}\big)\|\phi_w\|_{{V}}+\big(\rho_2+\sqrt d\|\eta_w\|_{{V}}\big)\|\phi_r\|_{{Q}}\\
&\leqslant S\big(\|\phi_w\|_{{V}}+\|\phi_r\|_{{Q}}\big).
\end{align*}
Meanwhile, by \eqref{eq:discrete_infsup} and \eqref{eq:phi_eq_1}, we have
\begin{align*}
\beta^\star\|\phi_r\|_{{Q}}
	&\leqslant\sup_{\vvh'\in\Vh\setminus\{\vect0\}}\frac{b(\vvh',\phi_r)}{\|\vvh'\|_{{V}}}\\
	&\leqslant\nu\|\phi_w\|_{{V}}+\rho_1+\nu\|\eta_w\|_{{V}}+\sqrt d\|\eta_r\|_{{Q}}\\
	&\leqslant K_0\|\phi_w\|_{{V}}+S.
\end{align*}
Inserting the second estimate into the first gives
\[
\nu\|\phi_w\|_{{V}}^2\leqslant S\Big(1+\frac{K_0}{\beta^\star}\Big)\|\phi_w\|_{{V}}+\frac{S^2}{\beta^\star}.
\]
By Young's inequality,
\[
	S \left(1+ \frac{K_0}{\beta^\star} \right)\|\phi_w\|_{{V}}
	\leqslant\frac\nu2\|\phi_w\|_{{V}}^2+\frac1{2\nu}S^2\left(1+ \frac{K_0}{\beta^\star} \right)^2,
\]
hence
\[
\|\phi_w\|_{{V}}\leqslant C_1S
\]
with
$C_1\coloneqq\big[\nu^{-2}(1+K_0/\beta^\star)^2+2/(\nu\beta^\star)\big]^{1/2}$, and then
\[
	\|\phi_r\|_{{Q}}\leqslant \frac{1}{\beta^\star}(K_0C_1+1)S.
\]
Since $S=K_0{\Psi}$, we arrive at
\[
\|\ww-\ww_h\|_{{V}}+\|r-r_h\|_{{Q}}\leqslant\|\eta_w\|_{{V}}+\|\eta_r\|_{{Q}}+\|\phi_w\|_{{V}}+\|\phi_r\|_{{Q}}\leqslant\Big[1+K_0C_1+\frac{K_0(K_0C_1+1)}{\beta^\star}\Big]{\Psi}.
\]
Hence \eqref{eq:abstract_strang_estimate} holds with
\begin{equation}\label{eq:constant_C_S}
	C_{\mathrm S}\coloneqq1+K_0C_1+K_0(K_0C_1+1)/\beta^\star.
\end{equation}
\end{proof}

We now collect tools related to a single element $K$ with vertices $\xx_0,\dots,\xx_d$ (the superscript $K$ is suppressed).
The \emph{edge matrix} of $K$ (see, for example, \cite[Eq.~(3.2)]{HuangKamenski2018} and \cite[Sect.~2]{HeHuang2021}) is
\[
	E_K\coloneqq[\xx_1-\xx_0,\dots,\xx_d-\xx_0],
\]
which is nonsingular since $K$ is non-degenerate; it depends on the vertex ordering, but $|K|=|\det E_K|/d!$ does not.
The barycentric coordinates $\lambda_0,\dots,\lambda_d$ of $K$ are the affine functions with $\lambda_i(\xx_j)=\delta_{ij}$ \cite[Sect.~7.2]{ErnGuermond2021a}; they satisfy (see \cite[Eq.~(7.3), p.~76]{ErnGuermond2021a})
\[
	\sum_{i=0}^d\lambda_i=1
	\qquad\text{and}\qquad
	\sum_{i=0}^d\lambda_i\xx_i=\xx.
\]
Hence
\[
	\xx-\xx_0=\sum_{i=1}^d\lambda_i(\xx)(\xx_i-\xx_0)=E_K(\lambda_1,\dots,\lambda_d)^\top,
\]
so $(\lambda_1,\dots,\lambda_d)^\top=E_K^{-1}(\xx-\xx_0)$, and
\begin{equation}\label{eq:edge_inverse_transpose}
E_K^{-\top}=[\nabla\lambda_1,\dots,\nabla\lambda_d],
\quad\qquad\sum_{i=0}^d\nabla\lambda_i=\vect0;
\end{equation}
see also \cite[Eq.~(6)]{HeHuang2021}.
The next lemma is \cite[Eq.~(7)]{HeHuang2021}; it also follows from the formula $\nabla\lambda_i=-|F_i|\,\nn_i/(d|K|)$, where $\nn_i$ is the outward unit normal on $F_i$ \cite[Exercise~7.3(i)]{ErnGuermond2021a}, and $|K|=|F_i|a_i/d$.

We conclude this section with the following lemma, which will be useful in obtaining bounds on the edge matrix summarized in Lemma~\ref{lem:estimates_for_edge_matrices}.
\begin{lemma}\label{lem:heightofK}
Let $K$ be a non-degenerate $d$-simplex.
The $i$th height of $K$ is $1/|\nabla\lambda_i|$, $i=0,\dots,d$.
In particular, $\ak=\min_{0\leqslant i\leqslant d}1/|\nabla\lambda_i|$.
\end{lemma}

\begin{proof}
Let $\xx_i^\perp$ be the orthogonal projection of $\xx_i$ onto the hyperplane containing the facet opposite $\xx_i$, so that the $i$th height is $a_i=|\xx_i-\xx_i^\perp|$.
The affine function $\lambda_i$ vanishes on this hyperplane, so $\nabla\lambda_i$ is normal to it and parallel to $\xx_i-\xx_i^\perp$.
Since $\lambda_i(\xx_i)=1$ and $\lambda_i(\xx_i^\perp)=0$, we get $1=\nabla\lambda_i\cdot(\xx_i-\xx_i^\perp)=|\nabla\lambda_i|\,a_i$.
\end{proof}

\section{Mesh deformation and transformations of integrals}
\label{sec:Mesh_deformation_and_transformation_of_integrals}

To examine how mesh quantities and functions change under a mesh deformation, we follow \cite[Sects.~3--4]{HeHuang2021}, where the following approach, standard in shape sensitivity analysis \cite[Sects.~2.8 and~2.25]{SokolowskiZolesio1992}, is applied to linear elliptic equations: we perturb the mesh, write the FE formulation on the perturbed mesh, and differentiate it with respect to the perturbation parameter.
Lemma~\ref{lem:identities} corresponds to \cite[Lemmas~3.1 and~3.2]{HeHuang2021}, Lemma~\ref{lem:estimates_for_edge_matrices} to \cite[Lemmas~3.3 and~3.4 and Rems.~3.1 and~3.2]{HeHuang2021}, and Lemma~\ref{lem:material_derivative_fe_approximation} to \cite[Lemmas~3.5--3.7]{HeHuang2021}; we include short proofs for completeness.

Let $\dotX\in W^{1,\infty}(\Omega)^d$ with $\dotX=\vect0$ on $\Gamma$.
We deform $\Th$ keeping its connectivity:
\begin{equation}\label{eq:mesh_perturbation}
\xx_i(t)=\xx_i(0)+t\,\dot{\xx}_i,\qquad|t|<\delta,\qquad\dot{\xx}_i\coloneqq\dotX(\xx_i(0)),
\end{equation}
where $\delta>0$ is small enough that all elements remain non-degenerate and positively oriented.
The nodal velocities are constant in time, and boundary vertices are fixed since $\dotX=\vect0$ on $\Gamma$.
The linearization of any smooth mesh deformation \fergy{that keeps the boundary vertices fixed} has the form \eqref{eq:mesh_perturbation}\fergy{, with $\dotX$ the piecewise-linear interpolant of the initial nodal velocities}.
We denote the deformed mesh by $\Tht$.

\begin{figure}[htp!]
\centering
\resizebox{0.3\linewidth}{!}{\includegraphics{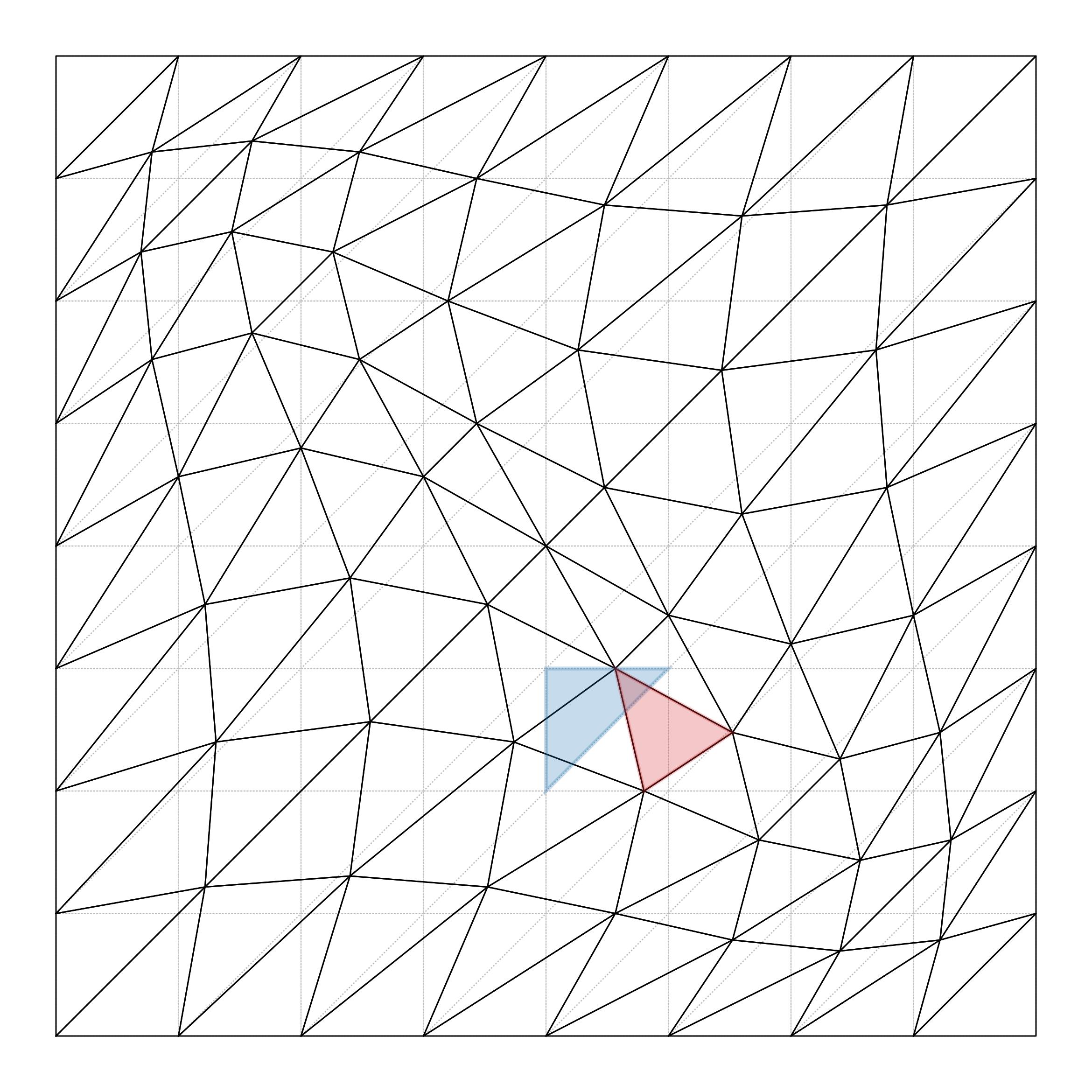}}
\resizebox{0.5\linewidth}{!}{\includegraphics{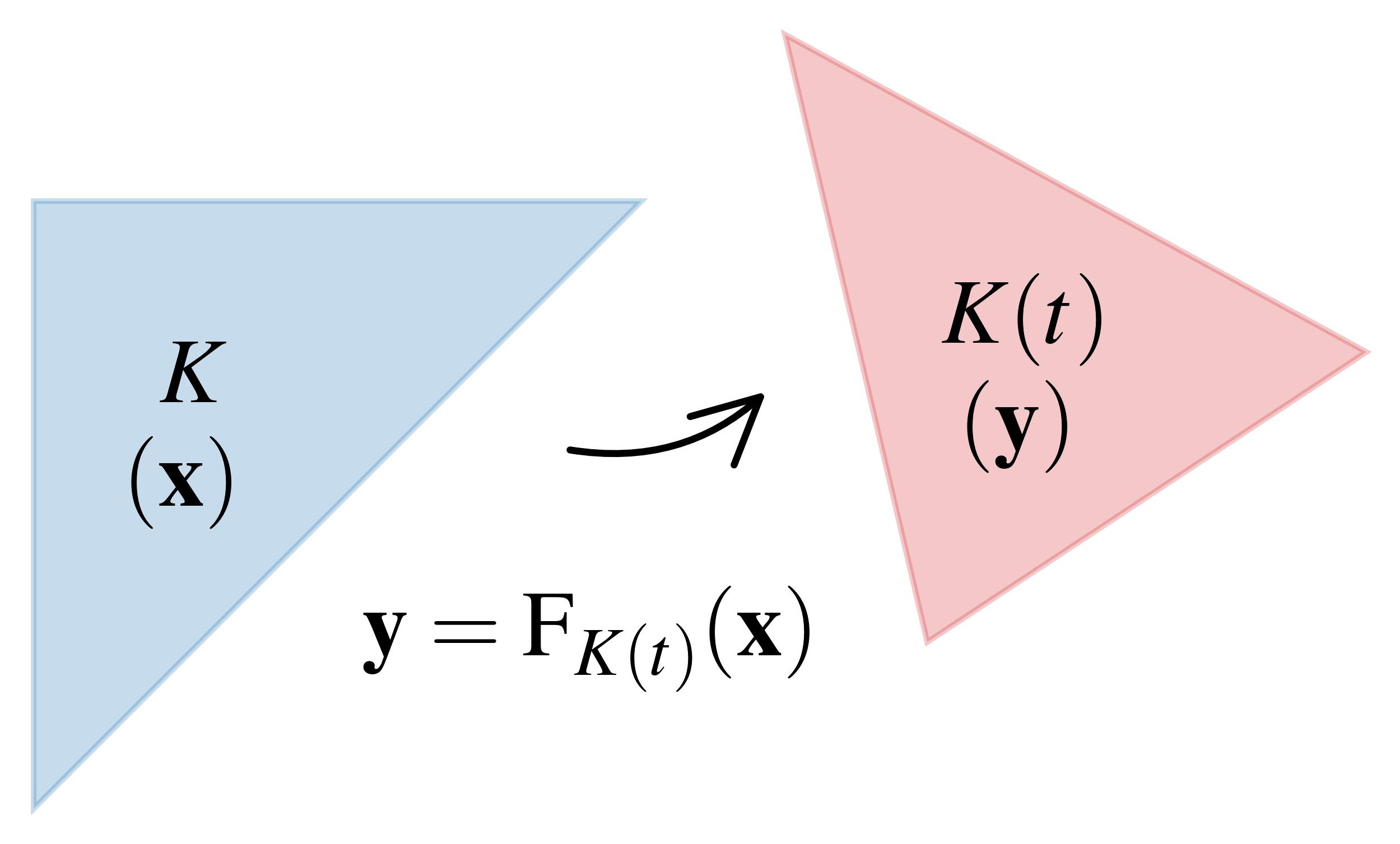}}
\caption{Reference triangle (blue) and deformed triangle (red) (left), and the affine map $\FK:\Ko\to\Kt$ (right).}
\label{fig:illustration}
\end{figure}

For $K\in\Th$, let
\[
	\FK:\Ko=K\to\Kt
\]
be the affine map taking $\xx_i^K(0)$ to $\xx_i^K(t)$, see Figure~\ref{fig:illustration}; it is the elementwise counterpart of $T_t$ in Section~\ref{sec:continuous_material_derivative}.
We use coordinates $\xx$ on $\Ko$ and $\yy$ on $\Kt$, and mark quantities and operators in $\yy$ with a tilde, e.g., $\tnabla\coloneqq\nabla_{\yy}$.
\corr{The dot in $\dot{\xx}$} denotes the derivative with respect to $t$ at fixed $\xx$ (the material derivative).

Let $\Jac\corr{(t)}\coloneqq\nabla\FK$ and $J\corr{(t)}\coloneqq\det\Jac\corr{(t)}$.
Since $\FK(\xx_i(0))=\xx_i(t)$, we have $E_{\Kt}=\Jac\corr{(t)} E_{\Ko}$, so (cf.\ \cite[Eq.~(3.2)]{HuangKamenski2018} and \cite[Eq.~(12)]{HeHuang2021})
\begin{equation}\label{eq:Jacobian_by_E}
\Jac=E_{\Kt}E_{\Ko}^{-1},\qquad J>0,\qquad\FK(\xx)=\sum_{i=0}^d\xx_i(t)\lambda_i(\xx).
\end{equation}
Let $\dot E_K\coloneqq[\dot{\xx}_1-\dot{\xx}_0,\dots,\dot{\xx}_d-\dot{\xx}_0]$, which does not depend on $t$, and let
\[
\dotXh\coloneqq\sum_{i}\dot{\xx}_i\lambda_i
\]
be the continuous piecewise-linear interpolant of $\dotX$ on $\Th$ (the sum runs over the vertices of each element).
In moving mesh methods, $\dotXh$ is the mesh velocity, and the identity $\dotFK=\dotXh|_K$ of Lemma~\ref{lem:identities}(a) below corresponds to \cite[Eq.~(3.96)]{HuangRussell2011}, where the elementwise affine maps are defined on a reference element.
In what follows, $E_K\coloneqq E_{\Ko}$.

\begin{lemma}\label{lem:identities}
For every $K\in\Th$:
\begin{enumerate}
\item[\textnormal{(a)}] $\dotFK=\dotXh|_{K\corr{(t)}}$, and
\begin{equation}\label{eq:geom_op_is_gradient_of_interpolant}
\dot E_{K\corr{(t)}}E_K^{-1}=\nabla\dotXh|_{K\corr{(t)}},\qquad 
E_K^{-\top}\dot E_{K\corr{(t)}}^\top=(\nabla\dotXh|_{K\corr{(t)}})^\top,\qquad
\nabla\cdot\dotXh|_{K\corr{(t)}}=\operatorname{tr}\big(\dot E_{K\corr{(t)}}E_K^{-1}\big).
\end{equation}
\item[\textnormal{(b)}] $\Jac\corr{(t)}=\II+t\,\dot E_{K\corr{(t)}}E_K^{-1}$. In particular, at $t=0$,
\begin{equation}\label{eq:identity2}
\Jac=\II,\qquad J=1,\qquad\dot\Jac=\dot E_KE_K^{-1},\qquad\dot{(\Jac^{-1})}=-\dot E_KE_K^{-1},\qquad\dot J=\nabla\cdot\dotXh|_K.
\end{equation}
\end{enumerate}
\end{lemma}
\begin{proof}
(a) Differentiating \eqref{eq:Jacobian_by_E}$_3$ gives $\dotFK=\sum_i\dot{\xx}_i\lambda_i=\dotXh|_K$.
By \eqref{eq:edge_inverse_transpose},
\[
\nabla\dotXh=\sum_{i=0}^d\dot{\xx}_i(\nabla\lambda_i)^\top
=\sum_{i=1}^d(\dot{\xx}_i-\dot{\xx}_0)(\nabla\lambda_i)^\top
=\dot E_K[\nabla\lambda_1,\dots,\nabla\lambda_d]^\top
=\dot E_KE_K^{-1},
\]
which gives \eqref{eq:geom_op_is_gradient_of_interpolant}.

(b) Since $E_{\Kt}=E_K+t\dot E_K$, \eqref{eq:Jacobian_by_E} gives $\Jac\corr{(t)}=\II+t\dot E_{K\corr{(t)}}E_K^{-1}$.
Differentiating $\Jac^{-1}$ and applying Jacobi's formula $\dot J=J\operatorname{tr}(\Jac^{-1}\dot\Jac)$ \cite[Sect.~1.2]{Ciarlet1988} at $t=0$ gives \eqref{eq:identity2}, with (a) for the last identity.
\end{proof}
\begin{lemma}\label{lem:estimates_for_edge_matrices}
Let $\Lambda\coloneqq\max_i|\dot{\xx}_i|$.
For every $K\in\Th$:
\begin{enumerate}
\item[\textnormal{(a)}] $\|\dotXh\|_{L^\infty(\Omega)}\leqslant\Lambda$ and $\|E_K^{-1}\|_2\leqslant\sqrt d/\ak$;
\item[\textnormal{(b)}] $\|\dot E_K\|_2\leqslant2\sqrt d\,\Lambda$,
\qquad $\|\dot E_KE_K^{-1}\|_2\leqslant2d\Lambda/\ak$,
\qquad $\|\nabla\cdot\dotXh\|_{L^\infty(K)}\leqslant(d+1)\Lambda/\ak$;
\item[\textnormal{(c)}] $\|\dot E_K\|_2\leqslant\sqrt d\,\hk\|\nabla\dotX\|_{L^\infty}$,
\qquad $\|\dot E_KE_K^{-1}\|_2\leqslant d\dfrac{\hk}{\ak}\|\nabla\dotX\|_{L^\infty}$,
\qquad $\|\nabla\cdot\dotXh\|_{L^\infty(K)}\leqslant d\dfrac{\hk}{\ak}\|\nabla\dotX\|_{L^\infty}$.
\end{enumerate}
Estimates (a)--(b) hold for arbitrary nodal velocities with $|\dot{\xx}_i|\leqslant\Lambda$; (c) uses $\dot{\xx}_i=\dotX(\xx_i(0))$, in which case also $\Lambda\leqslant\|\dotX\|_{L^\infty(\Omega)}$.
\end{lemma}
\begin{proof}
By Lemma~\ref{lem:heightofK}, $|\nabla\lambda_i|\leqslant1/\ak$ for all $i$.
Since $\|M\|_2\leqslant|M|_F$, \eqref{eq:edge_inverse_transpose} gives $\|E_K^{-1}\|_2^2\leqslant\sum_{i=1}^d|\nabla\lambda_i|^2\leqslant d/\ak^2$.
Also $\|\dotXh\|_{L^\infty}\leqslant\Lambda$ since $\dotXh$ is a convex combination of nodal velocities on each element, which proves (a).

For (b), $|\dot{\xx}_i-\dot{\xx}_0|\leqslant2\Lambda$ gives $\|\dot E_K\|_2^2\leqslant\sum_{i=1}^d|\dot{\xx}_i-\dot{\xx}_0|^2\leqslant4d\Lambda^2$, and $\|\dot E_KE_K^{-1}\|_2\leqslant\|\dot E_K\|_2\|E_K^{-1}\|_2$.
Moreover, $\nabla\cdot\dotXh=\sum_{i=0}^d\dot{\xx}_i\cdot\nabla\lambda_i$ implies $|\nabla\cdot\dotXh|\leqslant(d+1)\Lambda/\ak$.

For (c), $\dotX$ is Lipschitz on $K$ with constant $\|\nabla\dotX\|_{L^\infty}$, so $|\dot{\xx}_i-\dot{\xx}_0|\leqslant\|\nabla\dotX\|_{L^\infty}\hk$; this gives the first two bounds as in (b), and the third follows from $\nabla\cdot\dotXh=\sum_{i=1}^d(\dot{\xx}_i-\dot{\xx}_0)\cdot\nabla\lambda_i$.
\end{proof}

We now compute the material derivatives of functions transported by $\FK$.
The transport of a function $\psi$ on $K$ to $\Kt$ is $\tilde\psi(\cdot,t)$ defined by \corr{(cf.~\cite[Eq.~(31)]{HeHuang2016})}
\begin{equation}\label{eq:relation_of_bases}
\corr{\tilde\psi(\yy,t)\coloneqq\psi(\invFK(\yy)),} \qquad
\tilde\psi(\FK(\xx),t)\coloneqq\psi(\xx);
\end{equation}
this is how FE basis functions on $\Kt$ are defined (on moving meshes, they are defined in the same way through affine maps from a reference element, see \cite[Eqs.~(3.93)--(3.94), p.~167]{HuangRussell2011}).

\corr{The following lemma is useful in our mesh sensitivity analysis. It states that, for piecewise linear finite element basis functions, the material derivative along the mesh velocity vanishes, whereas their spatial gradients are generally nonzero.}
\begin{lemma}[{\cite[Lem.~3.5, Eqs.~(33)--(34)]{HeHuang2016}}]\label{lem:material_derivatives_of_basis_functions}
\corr{Assume that basis functions $\tilde\psi$ on $K(t)$ and $\psi$ on $K(0)$ are related through \eqref{eq:relation_of_bases}.
Then,
\[
	\mdot{\tilde\psi}|_{t=0} =0,\qquad
	\mdot{(\nabla \tilde{\psi})}|_{t=0} = -E_{K(0)}^{-\top} \dot{E}_{K(0)}^{-\top} \nabla \psi.
\]}
\end{lemma}

By the chain rule, for scalar $\psi$ and vector-valued $\vv$,
\begin{equation}\label{eq:gradient_of_bases}
\left\{
\begin{aligned}
\tnabla\tilde\psi(\FK(\xx),t)&=\Jac^{-\top}\nabla\psi(\xx),\\
\tnabla\tvv(\FK(\xx),t)&=\nabla\vv(\xx)\,\Jac^{-1},\\
\tnabla\cdot\tvv(\FK(\xx),t)&=\Jac^{-\top}:\nabla\vv(\xx).
\end{aligned}
\right.
\end{equation}
Let $\{\psi_i\}_{i=1}^{N_V}$ be a basis of the scalar space whose vector-valued copy is $\Vh$, and $\{\phi_i\}_{i=1}^{N_Q}$ a basis of $\Qh$; let $\{\tpsi_i\}$, $\{\tphi_i\}$ be their transports, let $\Vh(t)$ be the vector-valued copy of the span of $\{\tpsi_i\}$, and let $\Qh(t)$ be the span of $\{\tphi_i\}$.
Since the transport preserves continuity and the boundary vertices are fixed, $\Vh(t)$ is the FE velocity space on $\Tht$.
Since the transport is an isomorphism that preserves constants, $\Qh(t)$ is a complement of the constants in the space of continuous piecewise-$P_l$ functions on $\Tht$; its elements need not have zero mean.

\begin{lemma}\label{lem:material_derivative_fe_approximation}
Let $\vv_h=\sum_i\vect v_i\psi_i\in\Vh$ and $q_h=\sum_iq_i\phi_i\in\Qh$, let the coefficients $\vect v_i(t)$, $q_i(t)$ be differentiable at $t=0$, and let $\tvh\coloneqq\sum_i\vect v_i(t)\tpsi_i$, $\tilde q_h\coloneqq\sum_iq_i(t)\tphi_i$, $\dotvh\coloneqq\sum_i\dot{\vect v}_i(0)\psi_i$, $\dot q_h\coloneqq\sum_i\dot q_i(0)\phi_i$.
Then, on each $K\in\Th$ at $t=0$,
%
%
\begin{equation}\label{eq:key_derivatives}
\left\{
\begin{aligned}
\dottvh&=\dotvh,\qquad
\dot{\tilde q}_h=\dot q_h,\\
\mdot{(\tnabla\tvh)}&=-(\nabla\vv_h)\nabla\dotXh+\nabla\dotvh,\\
\mdot{(\tnabla\cdot\tvh)}&=-(\nabla\dotXh)^\top:\nabla\vv_h+\nabla\cdot\dotvh.
\end{aligned}
\right.
\end{equation}
In particular, for fixed test functions ($\dot{\vect v}_i=\vect0$, $\dot q_i=0$), $\dottvh=\vect0$, $\dot{\tilde q}_h=0$, $\mdot{(\tnabla\tvh)}=-(\nabla\vv_h)\nabla\dotXh$, and $\mdot{(\tnabla\cdot\tvh)}=-(\nabla\dotXh)^\top:\nabla\vv_h$.
Moreover, for $\ff\in H^1(\Omega)^d$, the map $t\mapsto\ff\circ\FK\in L^2(K)^d$ is differentiable at $t=0$ with derivative $(\nabla\ff)\dotXh|_K$.
\end{lemma}
%
%
\begin{proof}
By \eqref{eq:relation_of_bases},
\[
\tvh(\FK(\xx),t)=\sum_i\vect v_i(t)\psi_i(\xx),
\]
which gives the first two identities.
By \eqref{eq:gradient_of_bases},
\[
\tnabla\tvh(\FK(\xx),t)=\sum_i\vect v_i(t)\,(\nabla\psi_i)^\top\Jac^{-1}.
\]
Differentiating at $t=0$ and using
\[
\dot{(\Jac^{-1})}=-\dot E_KE_K^{-1}=-\nabla\dotXh,
\]
which follows from \eqref{eq:identity2} and \eqref{eq:geom_op_is_gradient_of_interpolant}, gives the third identity; the fourth follows by taking the trace, with $\operatorname{tr}(XM)=M^\top:X$.
For the last claim, $\FK$ is the restriction to $K$ of $\mathrm{id}+t\dotXh$, and $\dotXh$ is continuous, vanishes on $\Gamma$, and is affine on each element, so (P5) of Lemma~\ref{lem:Tt_properties_appx} applies with $\dotXh$ in place of $\dotX$.
\end{proof}
%
%
We close this section with a geometric interpretation of the additional terms in \eqref{eq:key_derivatives}.
Although the transformation $\FK$ fixes the boundary, it may deform the
interior elements. In particular, neighbouring points within an element may move with different velocities, resulting in
local stretching or shearing, as described by $\nabla\dot X_h$.
Consequently, even when the finite element coefficients are held fixed, the spatial gradient changes because it is measured
with respect to the deformed element geometry.
The additional terms in the material derivatives of the gradient and divergence
account for precisely this geometric effect.

The aforementioned distinction is relevant when estimating errors in material derivatives: one must account not only for the evolution of the finite element coefficients but also for changes in the spatial derivatives induced by the deformation of the mesh.
\section{Mesh sensitivity analysis for the finite element solution}
\label{sec:mesh_sensitivity_analysis}
Having established the material derivative formulas for FE functions and their spatial derivatives, we now investigate the sensitivity of the finite element solution with respect to perturbations of the mesh.

Write $\uuh=\sum_i\vect u_i\psi_i$ and $\ph=\sum_ip_i\phi_i$ for the solution of \eqref{eq:discrete_weak_form}.
On $\Tht$, the perturbed solution $\tuh=\sum_i\vect u_i(t)\tpsi_i\in\Vh(t)$, $\tph=\sum_ip_i(t)\tphi_i\in\Qh(t)$ is defined by \eqref{eq:discrete_weak_form} on $\Tht$ with $\Vh\times\Qh$ replaced by $\Vh(t)\times\Qh(t)$.
Since $\int_\Omega\tnabla\cdot\tvv\,d\yy=0$ for $\tvv\in\Vh(t)$, adding a constant to the pressure does not change the momentum equation (revisit Subsection~\ref{appx:cont_pullback}), and the continuity equation holds for constant test functions.
Since $\Qh(t)$ is a complement of the constants, $\tuh$ is therefore the FE velocity on $\Tht$, and $\tph$ is the FE pressure on $\Tht$ up to the additive constant fixed by $\sum_ip_i(t)\phi_i\in\Qh$, as for $p^t$ in Section~\ref{appx:cont_pullback}.
The coefficients solve a linear system whose matrix is a rational function of $t$ (since $E_{\Kt}$ is affine in $t$) and is invertible at $t=0$, hence for small $|t|$, and whose right-hand side is differentiable at $t=0$ by Lemma~\ref{lem:material_derivative_fe_approximation}; hence the coefficients are differentiable at $t=0$.

The Eulerian shape derivative of the continuous Stokes system has been derived in the literature; see, for example, \cite[Eq.~(3.2)]{BergouniouxPrivat2013}.
However, we have not found an explicit reference addressing the corresponding material derivative in the finite-element setting considered here. 
We therefore provide a derivation of the discrete problem satisfied by the material derivative, together with an \textit{a priori} bound for its solution.

We define the material derivatives
\[
\dotuh\coloneqq\sum_i\dot{\vect u}_i(0)\psi_i\in\Vh,\qquad\dotph\coloneqq\sum_i\dot p_i(0)\phi_i\in\Qh,
\]
which measure the change of the FE solution under the perturbation \eqref{eq:mesh_perturbation}.
\corr{Note that this definition is consistent with differentiating the finite element expansions
$\tuh=\sum_i\vect u_i(t)\tpsi_i$ and $\tph=\sum_i p_i(t)\tphi_i$
with respect to $t$ and applying Lemma~\ref{lem:material_derivatives_of_basis_functions}
to account for the material derivatives of the basis functions.}

Below we derive the FE problem satisfied by $(\dotuh,\dotph)$ and bound its solution.
%
%
\begin{proposition}\label{prop:discrete_material_derivative}
The pair $(\dotuh,\dotph)$ is the unique solution in $\Vh\times\Qh$ of
\begin{equation}\label{eq:discrete_material_derivative}
\left\{
\begin{aligned}
a(\dotuh,\vv) \, \corr{+ \, b(\vv, \dotph)}&=\mathcal L_{\dotXh}(\vv;\uuh,\ph) &&\forall\vv\in\Vh,\\
\corr{- \, b(\dotuh, q)}&=\widehat{\mathcal L}_{\dotXh}(q;\uuh) &&\forall q\in\Qh,
\end{aligned}
\right.
\end{equation}
where $\mathcal L_\theta$ and $\widehat{\mathcal L}_\theta$ are defined in \eqref{eq:functionals}.
\end{proposition}
\begin{proof}
We differentiate the discrete problem on $\Tht$, written on the undeformed mesh, at $t=0$.
Fix $\vv\in\Vh$ and $q\in\Qh$, and let $\tvv$, $\tilde q$ be their transports to $\Tht$; by \eqref{eq:relation_of_bases}, $\dot{\tvv}=\vect0$ and $\dot{\tilde q}=0$.
After the change of variables $\yy=\FK(\xx)$ on each element, the discrete problem on $\Tht$ reads
\begin{align*}
\sum_{K\in\Th}\int_K\big(\nu\tnabla\tuh:\tnabla\tvv-\tph\,\tnabla\cdot\tvv-\ff\circ\FK\cdot\tvv\big)J\,d\xx&=0,\\
\sum_{K\in\Th}\int_K\tilde q\,\tnabla\cdot\tuh\,J\,d\xx&=0,
\end{align*}
where all functions are composed with $\FK$.
We differentiate with respect to $t$ at fixed $\xx$ and set $t=0$ \corr{and apply Lemma~\ref{lem:material_derivatives_of_basis_functions}}.
There, $J=1$ and $\dot J=\nabla\cdot\dotXh$ by Lemma~\ref{lem:identities}, and the material derivatives are given by Lemma~\ref{lem:material_derivative_fe_approximation}.
This yields
\begin{align*}
&\intO{\nu\nabla\dotuh:\nabla\vv-\dotph\,\nabla\cdot\vv}
-\intO{\nu\big[(\nabla\uuh)\nabla\dotXh:\nabla\vv+\nabla\uuh:(\nabla\vv)\nabla\dotXh\big]}
+\intO{\ph\,(\nabla\dotXh)^\top:\nabla\vv}\\
&\qquad\qquad\qquad\qquad\qquad\ +\intO{\big(\nu\nabla\uuh:\nabla\vv-\ph\,\nabla\cdot\vv\big)\nabla\cdot\dotXh}
=\intO{(\nabla\ff)\dotXh\cdot\vv+(\ff\cdot\vv)\,\nabla\cdot\dotXh},\\
&\intO{q\,\nabla\cdot\dotuh}-\intO{q\,(\nabla\dotXh)^\top:\nabla\uuh}+\intO{q\,\nabla\cdot\uuh\,\nabla\cdot\dotXh}=0.
\end{align*}
Since $(\nabla\uuh)\nabla\dotXh:\nabla\vv=\nabla\uuh:(\nabla\vv)(\nabla\dotXh)^\top$, the bracket equals $\nabla\uuh:(\nabla\vv)N_{\dotXh}$.
By Lemma~\ref{lem:f_identity} with $\theta=\dotXh\in W^{1,\infty}(\Omega)^d$, the right-hand side of the first equation equals $-\intO{\dotXh\cdot(\nabla\vv)^\top\ff}$.
Rearranging gives \eqref{eq:discrete_material_derivative}.
Uniqueness follows from coercivity (i) and the discrete inf--sup condition \eqref{eq:discrete_infsup} \cite[Prop.~50.1, p.~364]{ErnGuermond2021b}.
\end{proof}
Proposition~\ref{prop:discrete_material_derivative} is the Stokes counterpart of \cite[Thm.~4.1]{HeHuang2021}.
System \eqref{eq:discrete_material_derivative} is the discrete analogue of \eqref{eq:continuous_material_derivative}, with $(\dotX,\uu,p,V,Q)$ replaced by $(\dotXh,\uuh,\ph,\Vh,\Qh)$.
By \eqref{eq:geom_op_is_gradient_of_interpolant}, its mesh-dependent coefficients are given on each element by the edge matrices, e.g., $N_{\dotXh}|_K=\dot E_KE_K^{-1}+E_K^{-\top}\dot E_K^\top$.
Meanwhile, Proposition~\ref{prop:main_estimate} below is the counterpart of \cite[Thm.~4.2]{HeHuang2021} for the Stokes problem, and Proposition~\ref{prop:nonsmooth} that of \cite[Rem.~4.1]{HeHuang2021}.
\begin{proposition}\label{prop:main_estimate}
Let $\Th$ be a simplicial mesh with $\min_K\ak>0$, and let $\dotX\in W^{1,\infty}(\Omega)^d$ with $\dotX=\vect0$ on $\Gamma$.
Then
\begin{equation}\label{eq:main_estimate}
\|\dotuh\|_{{V}}+\|\dotph\|_{{Q}}\leqslant C\,\|\ff\|_{L^2(\Omega)^{d}}\left[d\,\kappa_d\Big(\max_{K}\frac{\hk}{\ak}\Big)\|\nabla\dotX\|_{L^{\infty}(\Omega)}+\|\dotX\|_{L^{\infty}(\Omega)}\right],
\end{equation}
where $\kappa_d=\max\{3,2\sqrt d\}$ (see~\eqref{eq:theta_vartheta_kappa_d}) and $C\coloneqq2c_eC_{\mathrm S}$ ($C_{\mathrm S}$ is given by \eqref{eq:constant_C_S}) depends only on $\Omega$, $\nu$, $d$, and $\beta^\star$.
\end{proposition}
\begin{proof}
By Proposition~\ref{prop:discrete_material_derivative}, \eqref{eq:abstract_error_relation} holds with $(\ww,r)=(\vect0,0)$, $(\ww_h,r_h)=(\dotuh,\dotph)$, $R_1=-F$, and $R_2=-G$, where $F\coloneqq\mathcal L_{\dotXh}(\cdot;\uuh,\ph)$ and $G\coloneqq\widehat{\mathcal L}_{\dotXh}(\cdot;\uuh)$.
Lemma~\ref{lem:abstract_strang} with $(\vvh,\qh)=(\vect0,0)$ gives
\[
\|\dotuh\|_{{V}}+\|\dotph\|_{{Q}}\leqslant C_{\mathrm S}\big(\|F\|_{\Vh'}+\|G\|_{\Qh'}\big).
\]
Let $\vartheta\coloneqq\max\{\|\nabla\dotXh\|_{L^\infty},\|\nabla\cdot\dotXh\|_{L^\infty}\}$ (see~\eqref{eq:theta_vartheta_kappa_d}).
By Lemma~\ref{lem:estimates_for_edge_matrices}(c) and \eqref{eq:geom_op_is_gradient_of_interpolant}, $\vartheta\leqslant d\max_K(\hk/\ak)\|\nabla\dotX\|_{L^\infty}$.
Lemma~\ref{lem:functional_bounds} (equations~\eqref{eq:B_bound}--\eqref{eq:Lhat_bound}), \eqref{eq:estimate_for_the_solution} for $(\uuh,\ph)$, $c_e\geqslant1$, and $\|\dotXh\|_{L^\infty}\leqslant\|\dotX\|_{L^\infty}$ give
\begin{align*}
\|F\|_{\Vh'}&\leqslant\kappa_d\,\vartheta\,\big(\nu\|\uuh\|_{{V}}+\|\ph\|_{{Q}}\big)+\|\dotXh\|_{L^\infty}\|\ff\|_{L^2}\leqslant c_e\big(\kappa_d\,\vartheta+\|\dotX\|_{L^\infty}\big)\|\ff\|_{L^2},\\
\|G\|_{\Qh'}&\leqslant\kappa_d\,\vartheta\,\|\uuh\|_{{V}}\leqslant c_e\,\kappa_d\,\vartheta\,\|\ff\|_{L^2}.
\end{align*}
Hence $\|F\|_{\Vh'}+\|G\|_{\Qh'}\leqslant2c_e\big(\kappa_d\vartheta+\|\dotX\|_{L^\infty}\big)\|\ff\|_{L^2}$, which gives \eqref{eq:main_estimate}.
\end{proof}
\begin{remark}
The bound involves the mesh only through the aspect ratio $\max_K\hk/\ak$ and the constants $\beta^\star$, $c_e$; no shape regularity is assumed, so the mesh may be nonuniform or anisotropic.
Estimate \eqref{eq:main_estimate} is a stability estimate, not a convergence estimate: for fixed $\ff$ and $\dotX$ and a shape-regular family with $h$-independent $\beta^\star$, its right-hand side is $O(1)$ as $h\to0$.
Since $(\dotuh,\dotph)$ is linear in $\dotX$, \eqref{eq:main_estimate} with $\dotX$ replaced by $t\dotX$ bounds the first-order change $t(\dotuh,\dotph)$ of the FE solution under the vertex displacements $t\dot{\xx}_i$.
\end{remark}
\begin{proposition}\label{prop:nonsmooth}
Let $\Th$ be a simplicial mesh with $\min_K\ak>0$, let $\dot{\xx}_i$ be arbitrary nodal velocities with $|\dot{\xx}_i|\leqslant\Lambda$ that vanish at boundary vertices, and let $\dotXh=\sum_i\dot{\xx}_i\lambda_i$.
Then, with $C$ as in Proposition~\ref{prop:main_estimate},
\[
\|\dotuh\|_{{V}}+\|\dotph\|_{{Q}}\leqslant C\,\|\ff\|_{L^2(\Omega)^d}\Big(\frac{2d\,\kappa_d}{\min_K\ak}+1\Big)\Lambda.
\]
\end{proposition}

\begin{proof}
Lemmas~\ref{lem:identities} and~\ref{lem:material_derivative_fe_approximation} and Proposition~\ref{prop:discrete_material_derivative} use only the nodal velocities, so they hold for arbitrary $\dot{\xx}_i$ vanishing at boundary vertices.
The proof of Proposition~\ref{prop:main_estimate} applies with Lemma~\ref{lem:estimates_for_edge_matrices}(b) in place of (c): since $d+1\leqslant2d$, $\vartheta\leqslant2d\Lambda/\min_K\ak$, and $\|\dotXh\|_{L^\infty}\leqslant\Lambda$.
Hence
\[
	\|F\|_{\Vh'}+\|G\|_{\Qh'}
	\leqslant c_e\big(2\kappa_d\vartheta+\Lambda\big)\|\ff\|_{L^2}
	\leqslant2c_e\left(\frac{2d \kappa_d}{\min_K\ak}+1\right)\Lambda\|\ff\|_{L^2}.
\]
\end{proof}
\section{Convergence rate of the material derivative}
\label{sec:Convergence_rate}
Proposition~\ref{prop:main_estimate} bounds $(\dotuh,\dotph)$ uniformly in $h$ on shape-regular families with $h$-independent $\beta^\star$, but does not compare it with the material derivative $(\dotuu,\dotp)$ of the continuous state.
We do so here.
\fergy{In addition to the approximation of $(\dotuu,\dotp)$ in $\Vh\times\Qh$, the error has two sources}: the approximation of the state, and the approximation of $\dotX$ by the piecewise-linear field $\dotXh$ that deforms the mesh.
Throughout, $0<h\leqslant1$, $(\Vh,\Qh)$ is the Taylor--Hood pair ($k=2$, $l=1$), $\dotX$ satisfies (A1), and:
\begin{itemize}
\item[(A2)] $\Th$ belongs to a shape-regular family, $\max_K\hk/\ak\leqslant\barsigma$, and the inf--sup constant $\beta^\star$ in \eqref{eq:discrete_infsup} is independent of $h$.
\end{itemize}
For $m\in\{2,3\}$, we write
\[
	\|(\ww,r)\|_m\coloneqq\|\ww\|_{H^m(\Omega)^d}+\|r\|_{H^{m-1}(\Omega)}.
\]

The $O(h^2)$ state error requires $\uu\in H^3(\Omega)^d$ and $p\in H^2(\Omega)$.
On a polytope, this regularity does not follow from $\ff\in H^1(\Omega)^d$ in general, because of corner and edge singularities (see \cite[Sect.~53.2.3]{ErnGuermond2021b}; for the singular solutions at re-entrant corners of polygons and their effect on Taylor--Hood approximations, see \cite[Sects.~3.1--3.2]{HuberEtAl2015}), so we assume it where needed.
It holds for the manufactured solutions of Section~\ref{sec:Numerical_experiments}, which are smooth by construction.

The analysis below uses standard tools from the finite element error theory of elliptic and mixed problems; see, e.g., \cite[Chaps.~5 and~12]{BrennerScott2008} for the general theory and mixed methods for the Stokes problem, and \cite[Chaps.~32 and~50--54]{ErnGuermond2021b} for saddle-point formulations.
To establish the convergence rate of the material derivative, we first recall approximation properties in Subsection~\ref{subsec:geometric_interpolation}, estimate the consistency residual in Subsection~\ref{subsec:consistency_residual}, derive an a priori error bound in the energy norm in Subsection~\ref{subsec:priori_bound_material_derivative}, and obtain an $L^2$-error estimate by a duality argument in Subsection~\ref{subsec:L2_estimate}.
The main result of the section is Theorem~\ref{thm:L2_convergence_material_derivative}.
\subsection{Approximation properties}
\label{subsec:geometric_interpolation}
Since $\dot{\xx}_i=\dotX(\xx_i(0))$, $\dotXh$ is the nodal Lagrange interpolant $I_h\dotX$.
Under (A1)--(A2), the interpolation estimates \cite[Thm.~4.4.20, p.~108]{BrennerScott2008} (with $p=\infty$, $m=2$, and $s\in\{0,1\}$) and \cite[Thm.~11.13, p.~129]{ErnGuermond2021a} give
\begin{equation}\label{eq:geometric_interpolation_error}
\|\dotX-\dotXh\|_{L^{\infty}(\Omega)}\leqslant C\,h^{2}\,|\dotX|_{W^{2,\infty}(\Omega)},\qquad
\|\nabla\dotX-\nabla\dotXh\|_{L^{\infty}(\Omega)}\leqslant C\,h\,|\dotX|_{W^{2,\infty}(\Omega)},
\end{equation}
with $C=C(d,\barsigma)$.
The gradient error is only of first order, which limits the rate in the energy norm below.

For the Taylor--Hood spaces, under (A2), for $m\in\{2,3\}$, $\ww\in H^m(\Omega)^d\cap V$, and $r\in H^{m-1}(\Omega)\cap Q$, there are $\vv_h\in\Vh$ and $q_h\in\Qh$ such that
\begin{equation}\label{eq:approximation_property}
\|\ww-\vv_h\|_{{V}}\leqslant Ch^{m-1}\|\ww\|_{H^m(\Omega)^d},\qquad
\|r-q_h\|_{{Q}}\leqslant Ch^{m-1}\|r\|_{H^{m-1}(\Omega)}.
\end{equation}
One may take the Scott--Zhang quasi-interpolants of $\ww$ and $r$ \cite[Thm.~4.8.12, p.~123]{BrennerScott2008}, the former constructed so as to preserve the homogeneous boundary values \cite[Sect.~4.8, p.~120]{BrennerScott2008} \fergy{(see also \cite{ScottZhang1990})}, and subtract from the latter its mean; this does not increase the $L^2(\Omega)$ error, since subtracting the mean is the $L^2(\Omega)$-orthogonal projection onto $Q$ and $r\in Q$.

\begin{remark}[Boundary values and nodal evaluation]\label{rem:boundary_nodal_evaluation}
The nodal evaluations and projections used in Sections~\ref{sec:Mesh_deformation_and_transformation_of_integrals}--\ref{sec:Convergence_rate} preserve the homogeneous Dirichlet condition and keep the boundary vertices fixed.
\begin{enumerate}
\item[(i)] \emph{Mesh velocity.}
The nodal velocities $\dot{\xx}_i=\dotX(\xx_i(0))$ in \eqref{eq:mesh_perturbation} are well defined, since $\dotX\in W^{1,\infty}(\Omega)^d\hookrightarrow C^{0,1}(\overline{\Omega})^d$ \cite[Thm.~2.31, p.~24]{ErnGuermond2021a}, and they vanish at the boundary vertices because $\dotX=\vect0$ on $\Gamma$.
On each facet $F\subset\Gamma$ of $\Th$, $\dotXh|_F$ is affine and vanishes at the vertices of $F$.
Hence $\dotXh=I_h\dotX$ vanishes on $\Gamma$, and so does $\dotX-\dotXh\in W^{1,\infty}(\Omega)^d$.
\item[(ii)] \emph{Deformed meshes.}
Since the vertices of $K$ on $\Gamma$ are fixed, the affine map $\FK$ is the identity on each facet of $K$ contained in $\Gamma$, and it maps the Lagrange nodes of $K$ onto those of $\Kt$; in particular, the Lagrange nodes on $\Gamma$ (for $k=2$, the boundary vertices and the midpoints of the boundary edges) stay fixed.
Hence the transport \eqref{eq:relation_of_bases} preserves nodal values: the transport of a function in $\Vh$ has zero nodal values on $\Gamma$, and therefore vanishes on $\Gamma$.
This is why $\Vh(t)$ is the FE velocity space on $\Tht$ in Section~\ref{sec:Mesh_deformation_and_transformation_of_integrals}.
\item[(iii)] \emph{Approximants.}
For $m=2$, point values of $r\in H^1(\Omega)$ are not defined in general, so the nodal interpolant cannot be used in \eqref{eq:approximation_property}.
The Scott--Zhang quasi-interpolant replaces the value at each node by a weighted average over a facet of $\Th$ containing that node; choosing a facet contained in $\Gamma$ for each node on $\Gamma$, the quasi-interpolant of $\ww\in H^m(\Omega)^d\cap V$ has zero nodal values on $\Gamma$, and hence belongs to $\Vh$ \cite[Sect.~4.8, pp.~119--123]{BrennerScott2008}.
\end{enumerate}
Consequently, the approximants in \eqref{eq:approximation_property} belong to $\Vh\times\Qh$, as required in Lemma~\ref{lem:abstract_strang} and for testing \eqref{eq:error_equation} in the proof of Theorem~\ref{thm:L2_convergence_material_derivative}.
Moreover, since $\dotX-\dotXh$ vanishes on $\Gamma$, Lemma~\ref{lem:closed_form} applies with $\theta=\dotX-\dotXh$ whenever $(\uu,p)\in H^2(\Omega)^d\times H^1(\Omega)$; then $(\nabla\uu)(\dotX-\dotXh)\in V$ is an admissible test function in the dual problem \eqref{eq:dual_problem}.
In the proof of Theorem~\ref{thm:L2_convergence_material_derivative}, this is where the fixed boundary vertices are used.
\end{remark}

\begin{proposition}\label{prop:energy_estimate_state}
Let (A2) hold, and let $\uu\in H^3(\Omega)^d\cap V$ and $p\in H^2(\Omega)\cap Q$ solve \eqref{eq:weak_form}.
Then there is $C>0$ independent of $h$ such that
\[
\|\uu-\uuh\|_{{V}}+\|p-\ph\|_{{Q}}\leqslant Ch^{2}\,\|(\uu,p)\|_3.
\]
\end{proposition}

This is the standard estimate for the Taylor--Hood element \cite[Rem.~54.10, p.~429]{ErnGuermond2021b} (for $d=2$, see also \cite[Thm.~12.6.7, p.~350]{BrennerScott2008} with $s=2$); we derive it from Lemma~\ref{lem:abstract_strang}.

\begin{proof}
Since $\Vh\subset V$ and $\Qh\subset Q$, \eqref{eq:abstract_error_relation} holds with $(\ww,r)=(\uu,p)$, $(\ww_h,r_h)=(\uuh,\ph)$, and $R_1=R_2=0$.
Lemma~\ref{lem:abstract_strang} and \eqref{eq:approximation_property} with $m=3$ give the claim.
\end{proof}

With $H^2\times H^1$ regularity only, the same argument with $m=2$ gives the first-order bound of Proposition~\ref{prop:estimate_for_Stokes_solution}.

\subsection{Consistency residual}
\label{subsec:consistency_residual}
For $\vv\in V$ and $q\in Q$, let
\[
E_1(\vv)\coloneqq\mathcal L_{\dotX}(\vv;\uu,p)-\mathcal L_{\dotXh}(\vv;\uuh,\ph),\qquad
E_2(q)\coloneqq\widehat{\mathcal L}_{\dotX}(q;\uu)-\widehat{\mathcal L}_{\dotXh}(q;\uuh),
\]
and let $\theta_h\coloneqq\dotX-\dotXh$.
Since all functionals in \eqref{eq:functionals} are linear in $\theta$, and $\mathcal B_\theta$, $\widehat{\mathcal L}_\theta$ are linear in the state, a direct calculation shows that
\begin{equation}\label{eq:residual_split}
E_1(\vv)=\mathcal B_{\dotXh}(\vv;\uu-\uuh,p-\ph)+\mathcal L_{\theta_h}(\vv;\uu,p),\qquad
E_2(q)=\widehat{\mathcal L}_{\dotXh}(q;\uu-\uuh)+\widehat{\mathcal L}_{\theta_h}(q;\uu).
\end{equation}
The first terms come from the approximation of the state, the second from the approximation of $\dotX$ by $\dotXh$.

\begin{lemma}\label{lem:residual_bound}
Assume (A1)--(A2), $\uu\in H^3(\Omega)^d\cap V$, and $p\in H^2(\Omega)\cap Q$.
Then there is $C>0$ independent of $h$ such that
\begin{equation}\label{eq:residual_bound}
\|E_1\|_{V'}+\|E_2\|_{Q'}\leqslant C\Big(h^{2}\,\|\nabla\dotX\|_{L^\infty(\Omega)}\|(\uu,p)\|_3+h\,|\dotX|_{W^{2,\infty}(\Omega)}\|\ff\|_{L^2(\Omega)^d}\Big).
\end{equation}
\end{lemma}

\begin{proof}
We bound the terms of \eqref{eq:residual_split} using equations \eqref{eq:theta_vartheta_kappa_d}--\eqref{eq:Lhat_bound} of Lemma~\ref{lem:functional_bounds}.
By Lemma~\ref{lem:estimates_for_edge_matrices}(c), \eqref{eq:geom_op_is_gradient_of_interpolant}, and (A2) (specifically, $\max_K\hk/\ak\leqslant\barsigma$), the quantity $\vartheta$ given in \eqref{eq:theta_vartheta_kappa_d} of Lemma~\ref{lem:functional_bounds} satisfies
\[
\vartheta \le d\barsigma\|\nabla\dotX\|_{L^\infty}\quad
\text{for }\theta=\dotXh
\qquad
\text{and}
\qquad
\vartheta \le d\|\nabla\theta_h\|_{L^\infty}\quad
\text{for }\theta=\theta_h.
\]
Together with \eqref{eq:estimate_for_the_solution}, this gives, for $\vv\in V$ and $q\in Q$,
\begin{align*}
|E_1(\vv)|&\leqslant\Big[\kappa_d\,d\,\barsigma\|\nabla\dotX\|_{L^\infty}\big(\nu\|\uu-\uuh\|_{{V}}+\|p-\ph\|_{{Q}}\big)+\big(\kappa_d\,d\,c_e\|\nabla\theta_h\|_{L^\infty}+\|\theta_h\|_{L^\infty}\big)\|\ff\|_{L^2}\Big]\|\vv\|_{{V}},\\
|E_2(q)|&\leqslant\kappa_d\,d\Big[\barsigma\|\nabla\dotX\|_{L^\infty}\|\uu-\uuh\|_{{V}}+c_e\|\nabla\theta_h\|_{L^\infty}\|\ff\|_{L^2}\Big]\|q\|_{{Q}}.
\end{align*}
By Proposition~\ref{prop:energy_estimate_state} and \eqref{eq:geometric_interpolation_error}, both brackets are at most $C\big(h^2\|\nabla\dotX\|_{L^\infty}\|(\uu,p)\|_3+(h+h^2)|\dotX|_{W^{2,\infty}}\|\ff\|_{L^2}\big)$, and $h^2\leqslant h$ (for $h \in [0, 1]$) gives \eqref{eq:residual_bound}.
\end{proof}

Analogously to our comment following \eqref{eq:residual_split}, the first term in \eqref{eq:residual_bound} arises from the state approximation, whereas the second arises from approximating $\nabla\dotX$ by the piecewise-constant $\nabla\dotXh$.

\subsection{An \textit{a priori} bound in the energy norm}
\label{subsec:priori_bound_material_derivative}
Here, we establish an \textit{a priori} error bound in the energy norm for the material derivative approximation, which serves as the final preparatory step before presenting our main result.
\begin{theorem}\label{thm:convergence_material_derivative}
Let (A1)--(A2) hold, and let
\begin{itemize}
 \item $(\uu,p)\in\big(H^3(\Omega)^{d}\cap V\big)\times\big(H^2(\Omega)\cap Q\big)$ solve \eqref{eq:weak_form},
 \item $(\dotuu,\dotp)\in V\times Q$ solve \eqref{eq:continuous_material_derivative}, and
 \item $(\dotuh,\dotph)\in\Vh\times\Qh$ solve \eqref{eq:discrete_material_derivative}.
\end{itemize}
Then $(\dotuu,\dotp)\in H^2(\Omega)^d\times H^1(\Omega)$, and there is $C>0$ independent of $h$ such that
\begin{equation}\label{eq:main_convergence_estimate}
\|\dotuu-\dotuh\|_{{V}}+\|\dotp-\dotph\|_{{Q}}\leqslant C\Big(h\,\|(\dotuu,\dotp)\|_2+h^{2}\,\|\nabla\dotX\|_{L^\infty(\Omega)}\|(\uu,p)\|_3+h\,|\dotX|_{W^{2,\infty}(\Omega)}\|\ff\|_{L^2(\Omega)^d}\Big).
\end{equation}
In particular,
\[
\|\dotuu-\dotuh\|_{{V}}+\|\dotp-\dotph\|_{{Q}}\leqslant Ch\,\|\dotX\|_{W^{2,\infty}(\Omega)}\|(\uu,p)\|_3.
\]
\end{theorem}

\begin{proof}
By Lemma~\ref{lem:closed_form}, $\dotuu=(\nabla\uu)\dotX$ and $\dotp=\dotX\cdot\nabla p-|\Omega|^{-1}\intO{\dotX\cdot\nabla p}$ (see~\eqref{eq:dot_u_dot_p}), so the product rule gives $(\dotuu,\dotp)\in H^2(\Omega)^d\times H^1(\Omega)$ and
\begin{equation}\label{eq:norm3_bound_norm2}
\|(\dotuu,\dotp)\|_2\leqslant C\|\dotX\|_{W^{2,\infty}}\|(\uu,p)\|_3.
\end{equation}

Let $\edotu\coloneqq\dotuu-\dotuh\in V$ and $\edotp\coloneqq\dotp-\dotph\in Q$.
Since $\Vh\subset V$ and $\Qh\subset Q$, we may test \eqref{eq:continuous_material_derivative} with $(\vv,q)\in\Vh\times\Qh$ and subtract \eqref{eq:discrete_material_derivative}, which gives
\begin{equation}\label{eq:error_equation}
a(\edotu,\vv)+b(\vv,\edotp)=E_1(\vv),\qquad-b(\edotu,q)=E_2(q)\qquad\forall(\vv,q)\in\Vh\times\Qh.
\end{equation}
This is \eqref{eq:abstract_error_relation} with $(\ww,r)=(\dotuu,\dotp)$, $(\ww_h,r_h)=(\dotuh,\dotph)$, $R_1=E_1|_{\Vh}$, and $R_2=E_2|_{\Qh}$.
Lemma~\ref{lem:abstract_strang}, applied with the approximants of $(\dotuu,\dotp)$ from \eqref{eq:approximation_property} with $m=2$, gives
\[
\|\edotu\|_{{V}}+\|\edotp\|_{{Q}}\leqslant C\Big(h\,\|(\dotuu,\dotp)\|_2+\|E_1\|_{V'}+\|E_2\|_{Q'}\Big),
\]
and Lemma~\ref{lem:residual_bound} yields \eqref{eq:main_convergence_estimate}.
The last claim follows from the bound on $\|(\dotuu,\dotp)\|_2$ given by \eqref{eq:norm3_bound_norm2} and $\|\ff\|_{L^2}=\|{-\nu\Delta\uu}+\nabla p\|_{L^2}\leqslant C\|(\uu,p)\|_2 \leqslant C\|(\uu,p)\|_3$.
\end{proof}

\begin{remark}
Proposition~\ref{prop:main_estimate} and Theorem~\ref{thm:convergence_material_derivative} answer different questions.
The former is an $h$-uniform stability estimate that does not imply $\dotuh\to\dotuu$.
The latter shows that $(\dotuh,\dotph)$ converges to $(\dotuu,\dotp)$ at first order, one order below the state rate of Proposition~\ref{prop:energy_estimate_state}.
\fergy{In the estimate, the loss comes from} the mesh velocity, not \fergy{from} the regularity of $(\uu,p)$: by Lemma~\ref{lem:closed_form},
\[
\dotuu-\dotuh=(\nabla\uu)(\dotX-\dotXh)+\big((\nabla\uu)\dotXh-\dotuh\big),
\]
and the gradient of the first term contains $(\nabla\uu)\nabla(\dotX-\dotXh)$, which is \fergy{in general} of order $h$ by \eqref{eq:geometric_interpolation_error}\fergy{; a lower bound is not proved here, but the first-order rate is attained in the experiments of Section~\ref{subsec:numerical_verification}}.
\end{remark}

\subsection{An $L^2$-error estimate via an Aubin--Nitsche argument}
\label{subsec:L2_estimate}

We ask whether $\edotu$ converges faster in $L^2(\Omega)^d$ than in $V$.
We assume that the Stokes problem is $H^2\times H^1$-regular:
\begin{itemize}
\item[(A3)] for every $\phiphi\in L^2(\Omega)^d$, the solution $(\zz,\zeta)\in V\times Q$ of
\begin{equation}\label{eq:dual_problem}
a(\vv,\zz)+b(\vv,\zeta)=\Lprod{\phiphi}{\vv}\quad\forall\vv\in V,\qquad
b(\zz,q)=0\quad\forall q\in Q,
\end{equation}
satisfies $(\zz,\zeta)\in\big(H^2(\Omega)^d\cap V\big)\times\big(H^1(\Omega)\cap Q\big)$ and
\begin{equation}\label{eq:elliptic_regularity}
\|\zz\|_{H^2(\Omega)^d}+\|\zeta\|_{H^1(\Omega)}\leqslant C^{\sharp}\|\phiphi\|_{L^2(\Omega)^d}.
\end{equation}
\end{itemize}
Since $a$ is symmetric, \eqref{eq:dual_problem} is \eqref{eq:weak_form} with $\ell$ replaced by $\Lprod{\phiphi}{\cdot}$, so it is well-posed by (i)--(ii).
Assumption (A3) holds if $\Omega$ is a convex polygon \cite[Thm.~2]{KelloggOsborn1976} or a convex polyhedron \cite[p.~75]{Dauge1989}, see \cite[Sect.~53.2.3]{ErnGuermond2021b}, in particular for the unit square of Section~\ref{sec:Numerical_experiments}.

We now state and prove the main result of this section.
\begin{theorem}\label{thm:L2_convergence_material_derivative}
Let (A1)--(A3) hold, and let $(\uu,p)$, $(\dotuu,\dotp)$, $(\dotuh,\dotph)$ be as in Theorem~\ref{thm:convergence_material_derivative}.
Then there is $C>0$ independent of $h$ such that
\begin{equation}\label{eq:L2_convergence_estimate}
\|\dotuu-\dotuh\|_{L^2(\Omega)^d}\leqslant Ch^2\Big(\|(\dotuu,\dotp)\|_2+\|\nabla\dotX\|_{L^\infty(\Omega)}\|(\uu,p)\|_3+|\dotX|_{W^{2,\infty}(\Omega)}\|\ff\|_{L^2(\Omega)^d}\Big).
\end{equation}
In particular,
\[
\|\dotuu-\dotuh\|_{L^2(\Omega)^d}
\leqslant Ch^2\|\dotX\|_{W^{2,\infty}(\Omega)}\|(\uu,p)\|_3.
\]
\end{theorem}

\begin{proof}
We use the Aubin--Nitsche duality argument for mixed problems \cite[Lem.~50.11 and Thm.~53.19]{ErnGuermond2021b}, modified to account for the residuals $E_1$, $E_2$; by Lemma~\ref{lem:closed_form}, the geometric part of the residual then enters through $\|\dotX-\dotXh\|_{L^\infty}=O(h^2)$ instead of $\|\nabla(\dotX-\dotXh)\|_{L^\infty}=O(h)$.

As in previous subsections, we let
\[
	\edotu\coloneqq\dotuu-\dotuh\in V, \qquad\quad
	\edotp\coloneqq\dotp-\dotph\in Q, \qquad\quad
	\theta_h\coloneqq\dotX-\dotXh,
\]
and let $(\zz,\zeta)$ solve \eqref{eq:dual_problem} with $\phiphi=\edotu$.
Then $\nabla\cdot\zz=0$, because $\nabla\cdot\zz\in Q$ and $b(\zz,\nabla\cdot\zz)=0$, and by \eqref{eq:elliptic_regularity}, we have
\[
\|\zz\|_{H^2}+\|\zeta\|_{H^1}\leqslant C^\sharp\|\edotu\|_{L^2}.
\]

It remains to derive a bound for $\|\edotu\|_{L^2}$.
Let $\zz_h\in\Vh$ and $\zeta_h\in\Qh$ satisfy \eqref{eq:approximation_property} with $m=2$.
Testing \eqref{eq:dual_problem} with $\vv=\edotu$, using \eqref{eq:error_equation} with $(\vv,q)=(\zz_h,\zeta_h)$, and using $b(\zz,\edotp)=0$, we obtain
\begin{align*}
\|\edotu\|_{L^2}^2
&=a(\edotu,\zz)+b(\edotu,\zeta)\\
&=a(\edotu,\zz-\zz_h)+b(\edotu,\zeta-\zeta_h)+b(\zz-\zz_h,\edotp)+E_1(\zz_h)-E_2(\zeta_h)\\
&=\underbrace{a(\edotu,\zz-\zz_h)+b(\edotu,\zeta-\zeta_h)+b(\zz-\zz_h,\edotp)-E_1(\zz-\zz_h)+E_2(\zeta-\zeta_h)}_{\eqqcolon \textsf{A}}
+\underbrace{E_1(\zz)-E_2(\zeta)}_{\eqqcolon \textsf{B}}.
\end{align*}
By \eqref{eq:approximation_property}, 
\[
	\textsf{A} \leqslant Ch\big(\|\edotu\|_{{V}}+\|\edotp\|_{{Q}}+\|E_1\|_{V'}+\|E_2\|_{Q'}\big)\big(\|\zz\|_{H^2}+\|\zeta\|_{H^1}\big).
\]
Meanwhile, by \eqref{eq:residual_split},
\[
E_1(\zz)-E_2(\zeta)=
\underbrace{\mathcal B_{\dotXh}(\zz;\uu-\uuh,p-\ph)-\widehat{\mathcal L}_{\dotXh}(\zeta;\uu-\uuh)}_{\eqqcolon \textsf{B}_1}
+\underbrace{\mathcal L_{\theta_h}(\zz;\uu,p)-\widehat{\mathcal L}_{\theta_h}(\zeta;\uu)}_{\eqqcolon \textsf{B}_2}.
\]
As in the proof of Lemma~\ref{lem:residual_bound}, 
\[
	\textsf{B}_1 \leqslant Ch^2\|\nabla\dotX\|_{L^\infty}\|(\uu,p)\|_3\big(\|\zz\|_{{V}}+\|\zeta\|_{{Q}}\big).
\]
Since $\theta_h\in W^{1,\infty}(\Omega)^d$ vanishes on $\Gamma$, Lemma~\ref{lem:closed_form} with $\theta=\theta_h$, $\nabla\cdot\zz=0$, and \eqref{eq:dual_problem} with $\vv=\ww_{\theta_h}$ give
\[
\textsf{B}_2 =a(\ww_{\theta_h},\zz)+b(\ww_{\theta_h},\zeta)=\Lprod{\edotu}{\ww_{\theta_h}}.
\]
Since $|\ww_{\theta_h}|\leqslant|\nabla\uu|_F\,|\theta_h|$ pointwise, \eqref{eq:estimate_for_the_solution} and \eqref{eq:geometric_interpolation_error} give
\[
	\|\ww_{\theta_h}\|_{L^2}\leqslant\|\theta_h\|_{L^\infty}\|\uu\|_{{V}}\leqslant Ch^2|\dotX|_{W^{2,\infty}}\|\ff\|_{L^2}.
\]
Collecting these bounds, using \eqref{eq:elliptic_regularity}, and dividing by $\|\edotu\|_{L^2}$ (the claim is trivial if $\edotu=\vect0$), we obtain
\[
\|\edotu\|_{L^2}\leqslant C\Big(h\big(\|\edotu\|_{{V}}+\|\edotp\|_{{Q}}+\|E_1\|_{V'}+\|E_2\|_{Q'}\big)+h^2\|\nabla\dotX\|_{L^\infty}\|(\uu,p)\|_3+h^2|\dotX|_{W^{2,\infty}}\|\ff\|_{L^2}\Big).
\]
Theorem~\ref{thm:convergence_material_derivative}, Lemma~\ref{lem:residual_bound}, and $h\leqslant1$ give \eqref{eq:L2_convergence_estimate}, and the last claim follows as in Theorem~\ref{thm:convergence_material_derivative}.
\end{proof}

\begin{remark}
In the energy norm, the geometric part of the residual is of order $h$, because it involves $\nabla(\dotX-\dotXh)$ (Lemma~\ref{lem:residual_bound}).
Tested with the dual solution, it equals $\Lprod{\edotu}{(\nabla\uu)(\dotX-\dotXh)}$, which involves only the $O(h^2)$ pointwise error of $\dotXh$.
Hence the piecewise-linear mesh velocity limits the rate in $V$ but not in $L^2(\Omega)^d$.
\end{remark}

\section{Numerical experiments}
\label{sec:Numerical_experiments}

We test the results above on manufactured Stokes solutions on the unit square, using the Taylor--Hood pair $(\Ptwo,\Pone)$ on meshes generated with \textsc{FreeFEM++} \cite{Hecht2012}.
In all experiments, the viscosity in \eqref{eq:Stokes_problem} is $\nu=10^{-2}$.
We restrict the experiments to two dimensions.
The results of Sections~\ref{sec:continuous_material_derivative}--\ref{sec:Convergence_rate} hold in the same form for $d=3$, with constants depending on $d$, and the experiments below extend without essential changes to three dimensions, for instance to $\Omega=(0,1)^3$ with Taylor--Hood elements on tetrahedral meshes and a divergence-free manufactured velocity given by the curl of a vector potential that vanishes to second order on $\partial\Omega$, at a higher computational cost.

\subsection{Manufactured solutions}
\label{subsec:2d_extension}

Let $\varphi\in C^4([0,1])$ satisfy $\varphi(0)=\varphi(1)=\varphi'(0)=\varphi'(1)=0$.
On $\Omega=(0,1)^2$, let $\psi(x,y)\coloneqq\varphi(x)\varphi(y)$ and
\[
\uu^{\star}\coloneqq\nabla^{\perp}\psi=(\partial_y\psi,-\partial_x\psi)=\big(\varphi(x)\varphi'(y),\,-\varphi'(x)\varphi(y)\big).
\]
Then $\nabla\cdot\uu^\star=\partial_x\partial_y\psi-\partial_y\partial_x\psi=0$, and $\uu^\star=\vect0$ on $\partial\Omega$ exactly, since $\varphi$ and $\varphi'$ vanish at $0$ and $1$.
The forcing is $\ff\coloneqq-\nu\Delta\uu^\star+\nabla p^\star$, where
\[
\Delta u_1^\star=\varphi''(x)\varphi'(y)+\varphi(x)\varphi'''(y),\qquad
\Delta u_2^\star=-\varphi'''(x)\varphi(y)-\varphi'(x)\varphi''(y).
\]
We consider two choices of $(\varphi,p^\star)$:
\begin{itemize}
\item[(E1)] $\varphi(s)=s^2(1-s)^2$, with $\varphi'(s)=2s(1-s)(1-2s)$, $\varphi''(s)=12s^2-12s+2$, $\varphi'''(s)=24s-12$, and $p^\star=x^3+y^3-\tfrac12$, so that $\nabla p^\star=(3x^2,3y^2)$;
\item[(E2)] $\varphi(s)=\sin^2(\pi s)$, with $\varphi'(s)=\pi\sin(2\pi s)$, $\varphi''(s)=2\pi^2\cos(2\pi s)$, $\varphi'''(s)=-4\pi^3\sin(2\pi s)$, and $p^\star=e^x+e^y-2(e-1)$, so that $\nabla p^\star=(e^x,e^y)$.
\end{itemize}
In both cases $\intO{p^\star}=0$ (for (E2), $\int_0^1e^s\,ds=e-1$), and $\uu^\star,p^\star\in C^\infty(\overline{\Omega})$.
Example (E2) complements (E1) with non-polynomial data.

The meshes are structured: $\Omega$ is divided into $N\times N$ squares of side $1/N$, and each square is split into two triangles by its diagonal of positive slope, except the two squares at the corners $(0,1)$ and $(1,0)$, which are split by the other diagonal.
Hence no triangle has two edges on $\partial\Omega$, so the $h$-independence of $\beta^\star$ in \eqref{eq:discrete_infsup} recalled in Section~\ref{sec:FE_formulation} applies, and $\max_K\hk/\ak=2$ and $\min_K\ak=1/(\sqrt2N)$ for every $N$.
We report errors against $h=1/N$, which differs from $\max_K\hk=\sqrt2/N$ by a constant factor.
The pressure is normalized to have zero mean.

To study the sensitivity to mesh perturbations, we consider the smooth deformation field
\[
\dotX(x,y)=\big(\sin(\pi x)\sin(2\pi y),\ \sin(2\pi x)\sin(\pi y)\big),
\]
scaled by a pseudo step size $t>0$; that is, we perturb the mesh according to \eqref{eq:mesh_perturbation} with the nodal velocities $t\dotX(\xx_i(0))$.
To assess the effect of reduced regularity, we also consider a nonsmooth field whose nodal velocities are $t\big(\dotX(\xx_i(0))+{\sigma}\bm\xi_i\big)$ at the interior vertices, where the components of the vectors $\bm\xi_i$ are independent standard Gaussian random variables and ${\sigma}\in\{10^{-2},1\}$; boundary vertices remain fixed.

In this section, $(\dotuh,\dotph)$ denotes the solution of \eqref{eq:discrete_material_derivative} for the mesh velocity $t\dotXh$, where $\dotXh$ is the piecewise-linear field defined by the (unscaled) nodal velocities.
Since the functionals in \eqref{eq:functionals} are linear in $\theta$, this is $t$ times the material derivative for $\dotXh$.
Problems \eqref{eq:discrete_weak_form} and \eqref{eq:discrete_material_derivative} are solved on the undeformed mesh, where the mesh velocity enters only as data.

\subsection{Mesh sensitivity of the finite element solution}
\label{subsec:numerical_mesh_sensitivity}

Following \cite[Sect.~5]{HeHuang2021}, we first illustrate the continuous dependence of the FE solution on the mesh, that is, Propositions~\ref{prop:main_estimate} and~\ref{prop:nonsmooth}, on fixed meshes.
We take (E1), $N\in\{10,20,40,80,160\}$, and $t\in\{10^{-6},10^{-5},\dots,10^{-2}\}$, and compute $(\dotuh,\dotph)$ for the smooth field and for the nonsmooth fields with ${\sigma}=10^{-2}$ and ${\sigma}=1$; for the latter, all reported quantities are averages over $20$ realizations, and the same realizations are used for all $t$.
Table~\ref{tab:stability} lists $\|\dotuh\|_{{V}}$.
For every $N$ and every field, $\|\dotuh\|_{{V}}/t$ is the same for all five values of $t$, in accordance with the linearity of $(\dotuh,\dotph)$ in the mesh velocity; thus, to first order, the change of the FE solution is proportional to the size of the mesh deformation, as observed for linear elliptic equations in \cite[Sect.~5]{HeHuang2021}.

\begin{figure}[h!]
\centering
\resizebox{0.48\textwidth}{!}{\includegraphics{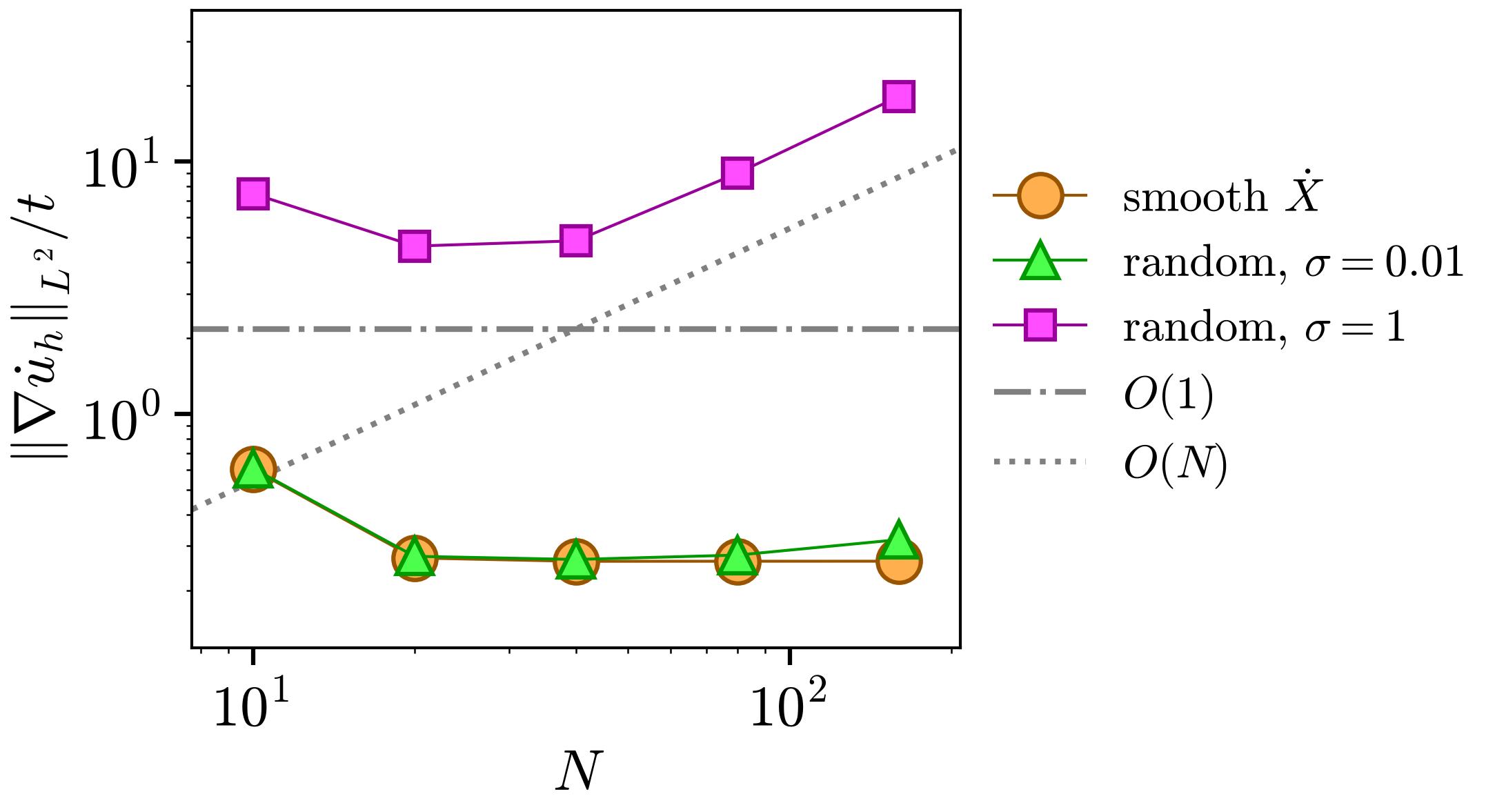}}
\quad
\resizebox{0.48\textwidth}{!}{\includegraphics{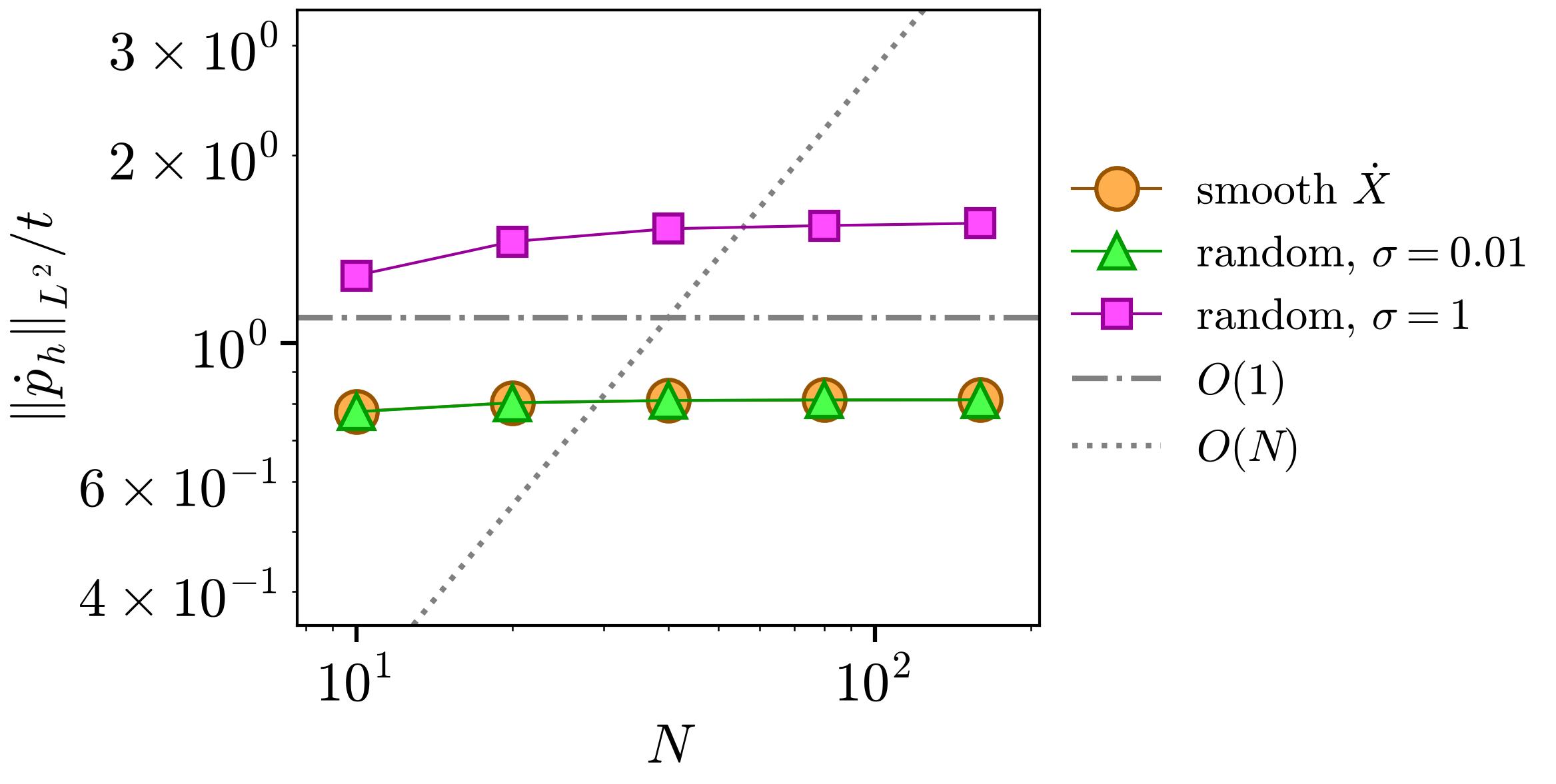}}
\caption{$\|\dotuh\|_{{V}}/t$ (left) and $\|\dotph\|_{{Q}}/t$ (right) versus $N$ for the smooth and nonsmooth mesh velocities, example (E1), $t=10^{-4}$.}
\label{fig:stability_vs_N}
\end{figure}

For the smooth field, $\|\dotuh\|_{{V}}/t\approx0.261$ for $N\geqslant40$ (and $0.604$, $0.269$ for $N=10$, $20$), and $\|\dotph\|_{{Q}}/t$ lies between $0.77$ and $0.82$ for all $N$ (Figure~\ref{fig:stability_vs_N}).
The material derivative is therefore essentially independent of the mesh, in agreement with Proposition~\ref{prop:main_estimate}, whose only mesh-dependent factor $\max_K\hk/\ak=2$ is the same for all meshes.

For the nonsmooth field with ${\sigma}=1$, $\|\nabla\dotXh\|_{L^\infty(\Omega)}$ grows proportionally to $N$, and $\|\dotuh\|_{{V}}/t$ increases from $4.86$ for $N=40$ to $9.00$ for $N=80$ and $18.1$ for $N=160$; that is, it approximately doubles with $N$, like the factor $1/\min_K\ak=\sqrt2N$ in Proposition~\ref{prop:nonsmooth}, as in the corresponding experiment of \cite[Sect.~5]{HeHuang2021}.
The pressure derivative remains bounded in this case, with $\|\dotph\|_{{Q}}/t$ between $1.28$ and $1.56$.
For ${\sigma}=10^{-2}$, $\|\dotuh\|_{{V}}/t$ exceeds the value for the smooth field by less than $6\%$ for $N\leqslant80$ and by $22\%$ for $N=160$; the noise contributes to $\nabla\dotXh$ a part of order ${\sigma}/\min_K\ak$, and $\|\nabla\dotXh\|_{L^\infty(\Omega)}$ increases from $6.1$ for $N=10$ to $16.4$ for $N=160$, compared with $5.9$ to $6.3$ for the smooth field.

\begin{figure}[htp!]
\centering
\resizebox{0.48\textwidth}{!}{\includegraphics{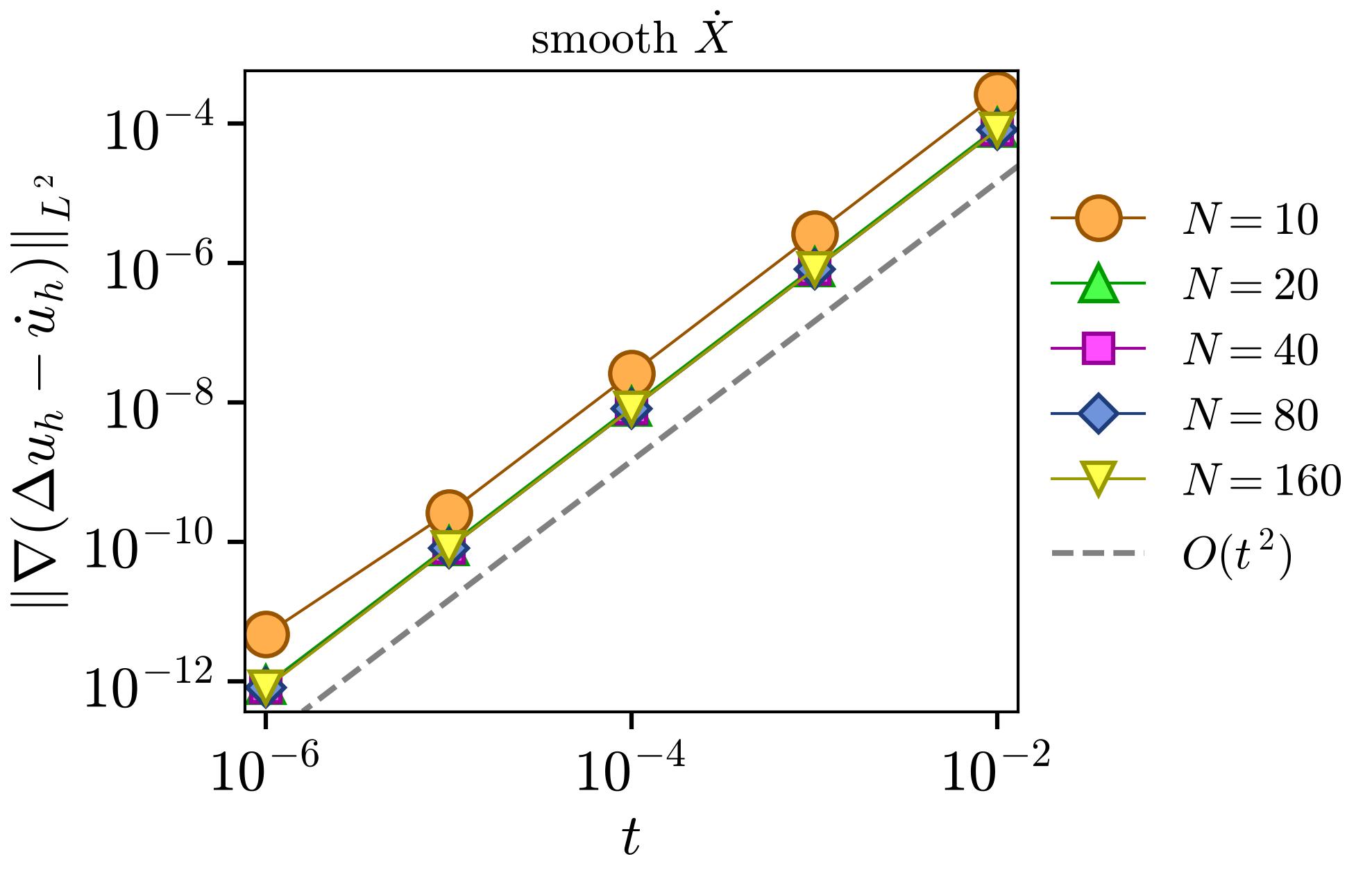}}
\quad
\resizebox{0.48\textwidth}{!}{\includegraphics{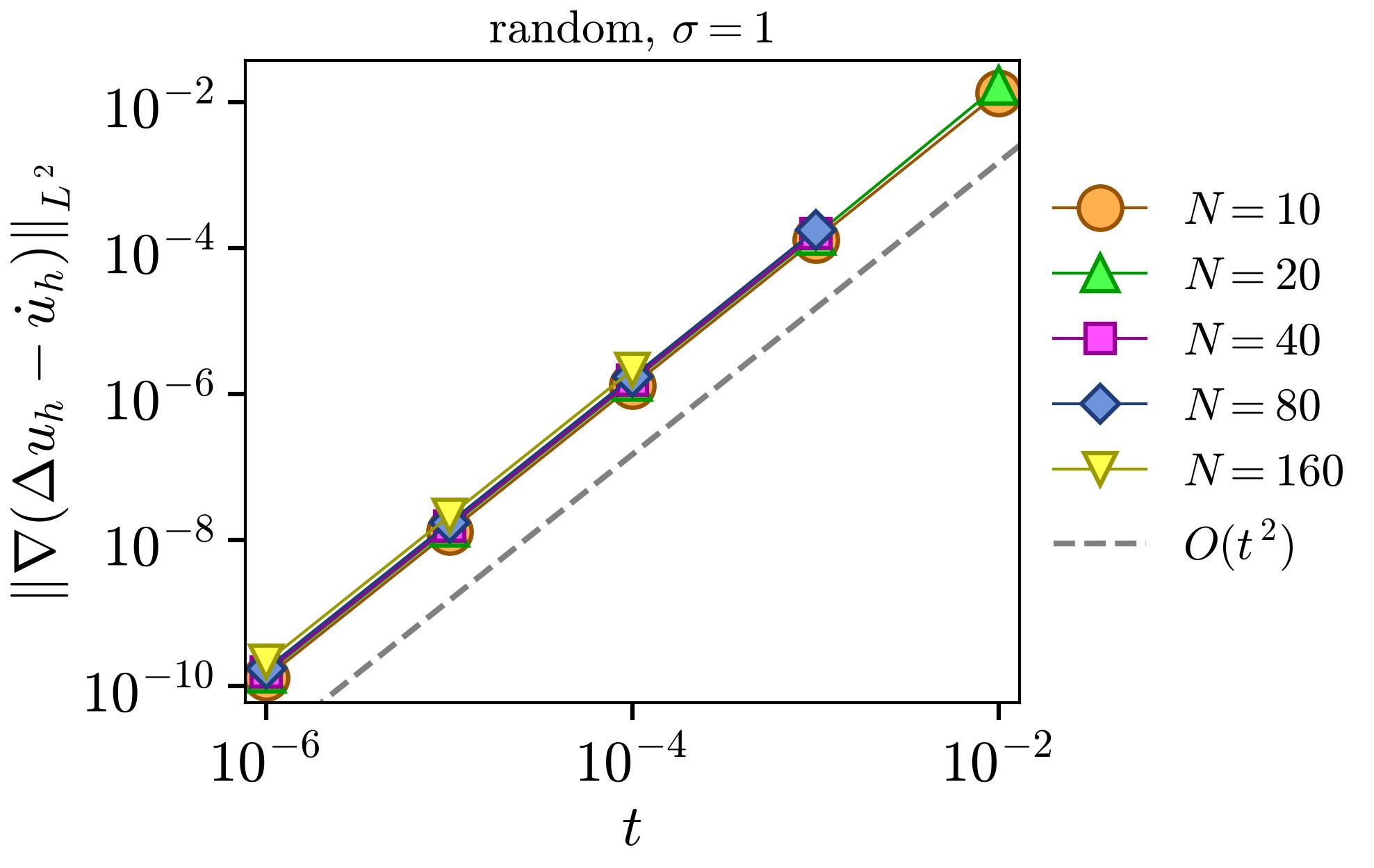}}
\caption{Linearization remainder $\|\Delta\uu_h-\dotuh\|_{{V}}$ versus $t$ for the smooth mesh velocity (left) and the nonsmooth mesh velocity with ${\sigma}=1$ (right), example (E1). Realizations whose deformed mesh contains an inverted element are omitted.}
\label{fig:linearization}
\end{figure}

Finally, we check that $(\dotuh,\dotph)$ describes the actual change of the FE solution under the mesh deformation.
For each $t$, we move the vertices to $\xx_i(t)$ by \eqref{eq:mesh_perturbation}, solve \eqref{eq:discrete_weak_form} on $\Tht$, and form $\Delta\uu_h\coloneqq\sum_i(\vect u_i(t)-\vect u_i(0))\psi_i$ and $\Delta p_h\coloneqq\sum_i(p_i(t)-p_i(0))\phi_i$, where the pressure on $\Tht$ is normalized so that $\sum_ip_i(t)\phi_i\in\Qh$, as in Section~\ref{sec:mesh_sensitivity_analysis}.
The remainders $\|\Delta\uu_h-\dotuh\|_{{V}}$ (Figure~\ref{fig:linearization}) and $\|\Delta p_h-\dotph\|_{{Q}}$ decrease as $O(t^2)$ for all $N$ and all fields; for the smooth field and $t=10^{-2}$, $\|\Delta\uu_h-\dotuh\|_{{V}}$ is about $3\%$ of $\|\Delta\uu_h\|_{{V}}$.
Hence $\Delta\uu_h=\dotuh+O(t^2)$ and $\Delta p_h=\dotph+O(t^2)$, so the bounds of Propositions~\ref{prop:main_estimate} and~\ref{prop:nonsmooth} control the leading part of the actual change of the FE solution.
For ${\sigma}=1$, some deformed meshes contain inverted elements: for $t=10^{-2}$, this happens in $12$ of the $20$ realizations for $N=20$ and in all realizations for $N\geqslant40$, and for $t=10^{-3}$ in all realizations for $N=160$.
These realizations are omitted in Figure~\ref{fig:linearization}, whereas $(\dotuh,\dotph)$ is defined for every $t$, since it is computed on the undeformed mesh.

\begin{table}[h!]
\centering
\caption{$\|\dotuh\|_{{V}}$ for the mesh velocity $t\dotXh$ on the $N\times N$ meshes, example (E1), $\nu=10^{-2}$. For the nonsmooth fields, the values are averages over $20$ realizations.}
\label{tab:stability}
\begin{tabular}{c|ccccc}
\hline
$N$ & $t=10^{-6}$ & $t=10^{-5}$ & $t=10^{-4}$ & $t=10^{-3}$ & $t=10^{-2}$ \\
\hline
\multicolumn{6}{c}{smooth $\dotX$} \\ \hline
10 & 6.035e-07 & 6.035e-06 & 6.035e-05 & 6.035e-04 & 6.035e-03 \\
20 & 2.689e-07 & 2.689e-06 & 2.689e-05 & 2.689e-04 & 2.689e-03 \\
40 & 2.607e-07 & 2.607e-06 & 2.607e-05 & 2.607e-04 & 2.607e-03 \\
80 & 2.609e-07 & 2.609e-06 & 2.609e-05 & 2.609e-04 & 2.609e-03 \\
160 & 2.609e-07 & 2.609e-06 & 2.609e-05 & 2.609e-04 & 2.609e-03 \\
\hline
\multicolumn{6}{c}{nonsmooth, ${\sigma}=10^{-2}$} \\ \hline
10 & 6.085e-07 & 6.085e-06 & 6.085e-05 & 6.085e-04 & 6.085e-03 \\
20 & 2.729e-07 & 2.729e-06 & 2.729e-05 & 2.729e-04 & 2.729e-03 \\
40 & 2.651e-07 & 2.651e-06 & 2.651e-05 & 2.651e-04 & 2.651e-03 \\
80 & 2.760e-07 & 2.760e-06 & 2.760e-05 & 2.760e-04 & 2.760e-03 \\
160 & 3.178e-07 & 3.178e-06 & 3.178e-05 & 3.178e-04 & 3.178e-03 \\
\hline
\multicolumn{6}{c}{nonsmooth, ${\sigma}=1$} \\ \hline
10 & 7.469e-06 & 7.469e-05 & 7.469e-04 & 7.469e-03 & 7.469e-02 \\
20 & 4.627e-06 & 4.627e-05 & 4.627e-04 & 4.627e-03 & 4.627e-02 \\
40 & 4.857e-06 & 4.857e-05 & 4.857e-04 & 4.857e-03 & 4.857e-02 \\
80 & 9.005e-06 & 9.005e-05 & 9.005e-04 & 9.005e-03 & 9.005e-02 \\
160 & 1.814e-05 & 1.814e-04 & 1.814e-03 & 1.814e-02 & 1.814e-01 \\
\hline
\end{tabular}
\end{table}

\subsection{Numerical verification of the convergence rates}
\label{subsec:numerical_verification}

We test Theorems~\ref{thm:convergence_material_derivative} and~\ref{thm:L2_convergence_material_derivative} on (E1) and (E2) with the smooth mesh velocity $t\dotX$.
This field vanishes on $\partial\Omega$ and belongs to $C^\infty(\overline{\Omega})$, so (A1) holds; (A3) holds since $\Omega$ is convex.
By Lemma~\ref{lem:closed_form}, the continuous material derivative is known in closed form,
\[
\dotuu=t(\nabla\uu^\star)\dotX,\qquad\dotp=t\,\dotX\cdot\nabla p^\star-t\intO{\dotX\cdot\nabla p^\star},
\]
so no reference solution of \eqref{eq:continuous_material_derivative} needs to be computed.
We solve \eqref{eq:discrete_weak_form} and \eqref{eq:discrete_material_derivative} on the meshes with $N\in\{8,16,32,64,128,256\}$, $h=1/N$, and record
\[
e_{V\times Q}(N)\coloneqq\|\dotuu-\dotuh\|_{{V}}+\|\dotp-\dotph\|_{{Q}},\qquad
e_{L^2}(N)\coloneqq\|\dotuu-\dotuh\|_{L^2(\Omega)^d},
\]
together with the experimental order of convergence
\[
\mathrm{EOC}\coloneqq\frac{\log\big(e(N_{k-1})/e(N_k)\big)}{\log\big(h_{k-1}/h_k\big)};
\]
the two terms of $e_{V\times Q}(N)$ are reported separately, and all errors are evaluated by quadrature against the closed-form $(\dotuu,\nabla\dotuu,\dotp)$.
Theorems~\ref{thm:convergence_material_derivative} and~\ref{thm:L2_convergence_material_derivative} predict $e_{V\times Q}(N)=O(h)$ and $e_{L^2}(N)=O(h^2)$.

\begin{figure}[htp!]
\centering
\resizebox{0.48\textwidth}{!}{\includegraphics{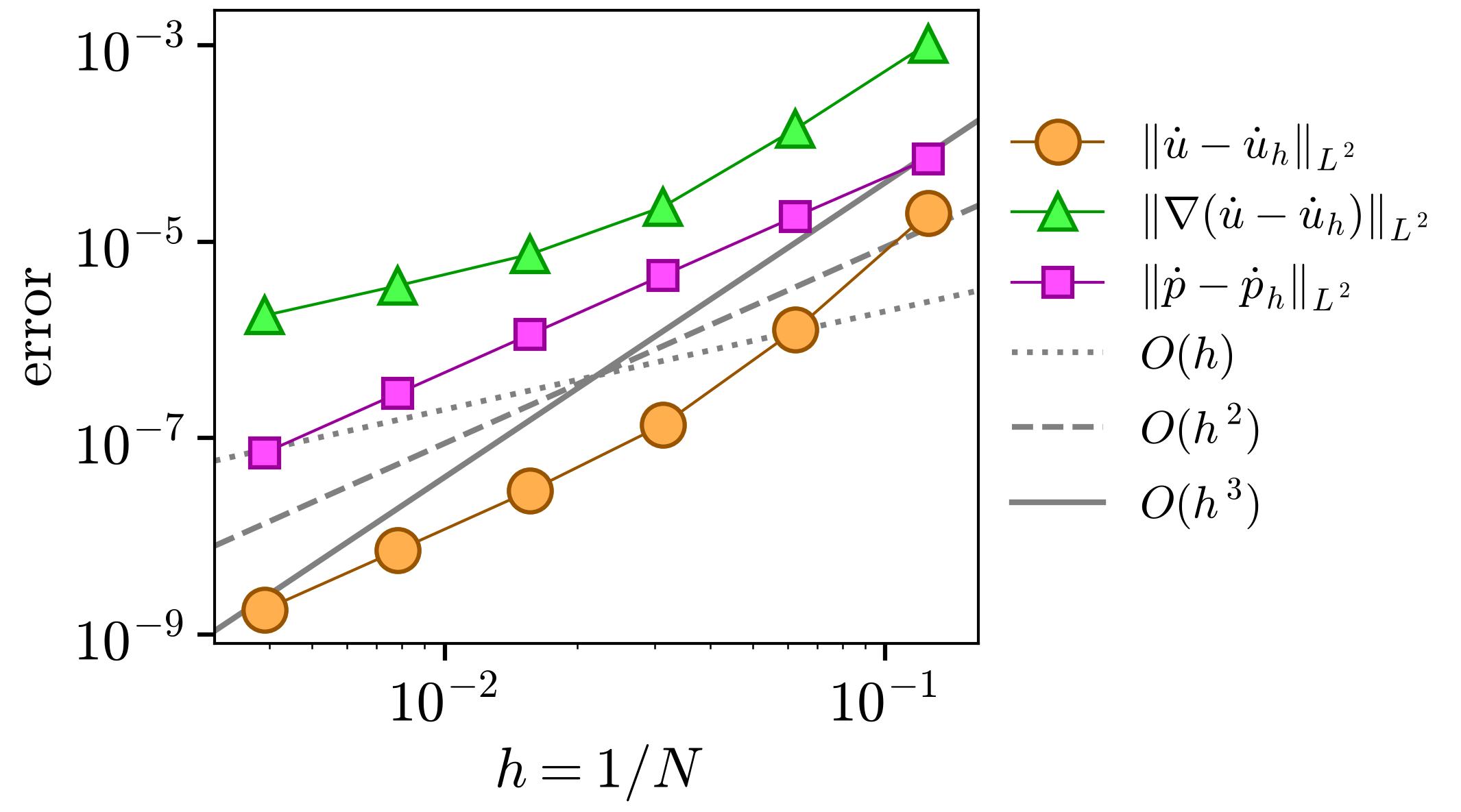}}
\quad
\resizebox{0.48\textwidth}{!}{\includegraphics{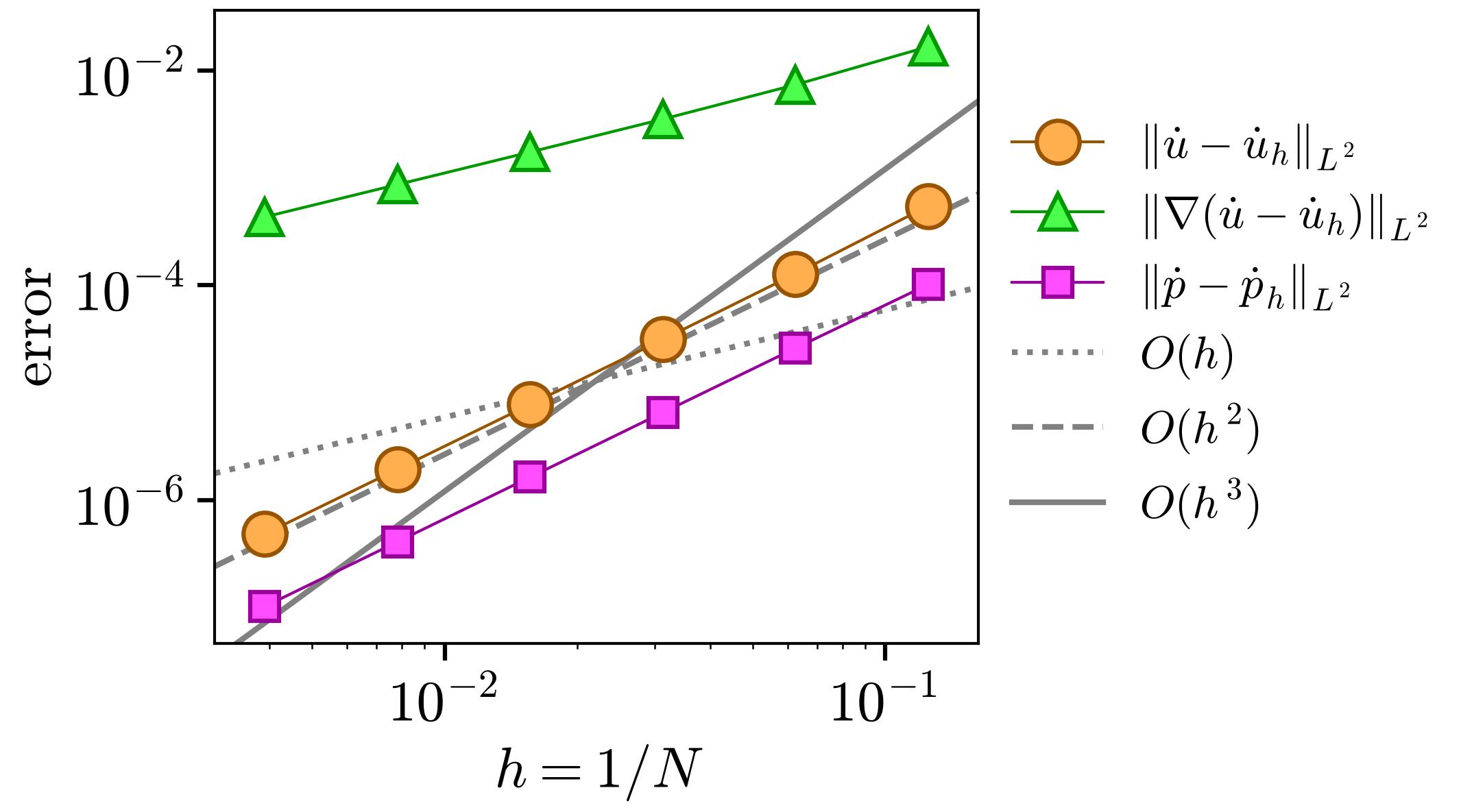}}
\caption{Errors of the discrete material derivative versus $h=1/N$ for (E1) (left) and (E2) (right), with the smooth mesh velocity $t\dotX$, $t=10^{-3}$.}
\label{fig:eoc_material_derivative}
\end{figure}

We computed the errors for $t\in\{10^{-6},10^{-5},10^{-4},10^{-3}\}$.
Since both $(\dotuu,\dotp)$ and $(\dotuh,\dotph)$ are linear in $t$, the errors divided by $t$ coincide for all four values (up to relative differences below $10^{-9}$), and we report $t=10^{-3}$; see Table~\ref{tab:eoc_material_derivative} and Figure~\ref{fig:eoc_material_derivative}.
For (E2), the velocity error in $V$ converges at first order and the velocity error in $L^2(\Omega)^2$ at second order from the coarsest meshes on, as predicted; in particular, the first-order rate in Theorem~\ref{thm:convergence_material_derivative} is attained.
For (E1), the rates are higher on coarse meshes and reach the predicted values $1$ and $2$ for $N\geqslant128$.
In both examples, the pressure error converges at second order, faster than predicted by Theorem~\ref{thm:convergence_material_derivative}.

\begin{remark}\label{rem:scaling_in_t}
For the mesh velocity $t\dotXh$, the functionals $\mathcal L_{t\dotXh}=t\,\mathcal L_{\dotXh}$ and $\widehat{\mathcal L}_{t\dotXh}=t\,\widehat{\mathcal L}_{\dotXh}$ are linear in $t$ by \eqref{eq:functionals}, whereas the left-hand side of \eqref{eq:discrete_material_derivative} does not depend on the mesh velocity.
Hence $(\dotuh,\dotph)$ is exactly $t$ times the solution for $\dotXh$, and by \eqref{eq:dot_u_dot_p} the same holds for $(\dotuu,\dotp)$.
Consequently, all errors in this subsection, as well as the right-hand sides of \eqref{eq:main_convergence_estimate} and \eqref{eq:L2_convergence_estimate}, are proportional to $t$, and the errors divided by $t$ do not depend on $t$.
This normalization therefore removes a trivial scale factor and serves as a consistency check of the implementation; it is equivalent to reporting relative errors.
Likewise, in Section~\ref{subsec:numerical_mesh_sensitivity} we compared $\|\dotuh\|_{{V}}/t$ and $\|\dotph\|_{{Q}}/t$ across meshes, so that only the dependence on the mesh remains.
The pseudo step size $t$ has a genuinely nonlinear effect only when the mesh is actually deformed, through the remainders $\Delta\uu_h-\dotuh$ and $\Delta p_h-\dotph$, which are of order $t^2$, and through the possible inversion of elements.
\end{remark}

To separate the contribution of the state error in \eqref{eq:residual_split}, we also solved \eqref{eq:discrete_material_derivative} with $(\uuh,\ph)$ replaced by the exact $(\uu^\star,p^\star)$ in $\mathcal L_{\dotXh}$ and $\widehat{\mathcal L}_{\dotXh}$.
The resulting errors differ from those in Table~\ref{tab:eoc_material_derivative} by at most $8\%$ for $N=8$ and by less than $0.01\%$ for $N=256$, and the relative difference decreases by a factor of about four per refinement for (E2), in agreement with the factor $h^2$ of the state term in \eqref{eq:main_convergence_estimate}; the errors are thus dominated by the approximation of $\dotX$ by $\dotXh$ and by the Galerkin error.
The Stokes solution itself converges at the rates of Proposition~\ref{prop:energy_estimate_state}: for (E2), $\|\uu^\star-\uuh\|_{{V}}$ and $\|p^\star-\ph\|_{{Q}}$ are $O(h^2)$ and $\|\uu^\star-\uuh\|_{L^2(\Omega)^2}$ is $O(h^3)$, while for (E1) the velocity errors converge faster on the meshes considered.

\begin{table}[htp!]
\centering
\caption{Errors and EOCs of the discrete material derivative for the smooth mesh velocity $t\dotX$, $t=10^{-3}$, $\nu=10^{-2}$.}
\label{tab:eoc_material_derivative}
\begin{tabular}{rcccccc}
\hline
$N$ & $\|\dotuu-\dotuh\|_{L^2(\Omega)^2}$ & EOC & $\|\dotuu-\dotuh\|_{{V}}$ & EOC & $\|\dotp-\dotph\|_{{Q}}$ & EOC \\
\hline
\multicolumn{7}{c}{(E1)} \\ \hline
8 & 1.952e-05 & -- & 1.045e-03 & -- & 6.997e-05 & -- \\
16 & 1.268e-06 & 3.94 & 1.409e-04 & 2.89 & 1.807e-05 & 1.95 \\
32 & 1.366e-07 & 3.21 & 2.268e-05 & 2.64 & 4.547e-06 & 1.99 \\
64 & 2.911e-08 & 2.23 & 7.461e-06 & 1.60 & 1.138e-06 & 2.00 \\
128 & 7.188e-09 & 2.02 & 3.568e-06 & 1.06 & 2.847e-07 & 2.00 \\
256 & 1.795e-09 & 2.00 & 1.779e-06 & 1.00 & 7.118e-08 & 2.00 \\
\hline
\multicolumn{7}{c}{(E2)} \\ \hline
8 & 5.454e-04 & -- & 1.662e-02 & -- & 1.014e-04 & -- \\
16 & 1.277e-04 & 2.09 & 7.354e-03 & 1.18 & 2.593e-05 & 1.97 \\
32 & 3.120e-05 & 2.03 & 3.516e-03 & 1.06 & 6.517e-06 & 1.99 \\
64 & 7.751e-06 & 2.01 & 1.736e-03 & 1.02 & 1.631e-06 & 2.00 \\
128 & 1.935e-06 & 2.00 & 8.654e-04 & 1.00 & 4.080e-07 & 2.00 \\
256 & 4.835e-07 & 2.00 & 4.323e-04 & 1.00 & 1.020e-07 & 2.00 \\
\hline
\end{tabular}
\end{table}

\section{Conclusion}
\label{sec:conclusion}

We have analyzed the sensitivity of the finite element solution of the stationary Stokes problem with homogeneous Dirichlet boundary conditions to mesh deformations. 
Our main result is a stability estimate for the material derivative of the discrete solution in terms of the magnitude and gradient of the mesh velocity. 
The estimate holds in arbitrary dimensions and on general unstructured simplicial meshes. 
We also established a corresponding estimate for nonsmooth mesh velocities. 
At the continuous level, we derived the material derivative of the Stokes state and identified it as the transport $ \big((\nabla \uu)\dotX,\dotX\cdot\nabla p\big) $. 
Under suitable regularity assumptions and shape regularity of the meshes, the discrete material derivative converges to the continuous one at first order in the energy norm. 
On convex domains, its velocity component converges at second order in $L^2$. 
Numerical experiments confirm these convergence rates.

The stability estimate depends on the mesh aspect ratio and the discrete inf--sup constant. 
The convergence analysis requires shape-regular meshes and additional regularity of the Stokes solution. 
The first-order convergence rate in the energy norm is determined by the gradient approximation error of the piecewise-linear mesh velocity. 
Improving this rate is therefore expected to require a more accurate approximation of the mesh velocity than $\dotXh$.

Moving-mesh Lagrange--Galerkin schemes for convection--diffusion equations, including first- and second-order time discretizations and corresponding stability and error analyses, have also been studied \cite{Putri2024}. 
We are currently extending the present analysis to time-dependent Stokes and Navier--Stokes equations, \corr{as well as to their applications in shape optimization.}
These developments will be reported separately.
\section*{Acknowledgments}
JFTR is supported by the JSPS Postdoctoral Fellowships for Research in Japan (Grant No. JP24KF0221) and partially supported by a JSPS Grant-in-Aid for Early-Career Scientists (Grant No. JP23K13012).
HN is partially supported by JSPS Grants-in-Aid for Scientific Research (Grant Nos. JP26H02185, JP25K00920, and JP24H00188).
Both authors are also partially supported by JST CREST (Grant No. JPMJCR2014) and acknowledge the International Laboratory Project of Kanazawa University (J-PEAKS).

\section*{Declaration of Competing Interests}
The authors declare that they have no competing interests.

\section*{Declaration of AI-Assisted Tools} 
\fergy{During the preparation of this manuscript, AI tools were used for language editing to improve its clarity and readability, as well as to assist with the typesetting of tables.
The authors reviewed and revised the content as necessary and take full responsibility for the published article.}

\appendix
\section*{Appendix}\label{app:appendix}
\section{Statements and proofs of some auxiliary results}\label{app:proofs}
\begin{proof}[Proof of Lemma~\ref{lem:Tt_properties_appx}]
By (A1) and the embedding $W^{1,\infty}(\Omega)\hookrightarrow C^{0,1}(\overline{\Omega})$ \cite[Thm.~2.31]{ErnGuermond2021a}, $\nabla\dotX\in C(\overline{\Omega})$.
Since $\nabla T_t=\II+t\nabla\dotX$, the Neumann series shows that $\nabla T_t$ is invertible for small $|t|$ and that $I_t$, $M_t$, $A_t$, $C_t$ are smooth in $t$ with values in $C(\overline{\Omega})$.
Jacobi's formula $\frac{d}{dt}\det B(t)=\det B(t)\operatorname{tr}\big(B(t)^{-1}\dot B(t)\big)$ and the formula $\frac{d}{dt}B(t)^{-1}=-B(t)^{-1}\dot B(t)B(t)^{-1}$ for invertible matrices \cite[Sect.~1.2]{Ciarlet1988} give $\dot I(0)=\operatorname{tr}\nabla\dotX=\nabla\cdot\dotX$ and $\dot M(0)=-(\nabla\dotX)^\top$; (P3) follows from the product rule.
(P1) is the change of variables formula \cite[Sect.~1.5]{Ciarlet1988} for the injective $C^1$ map $T_t$, whose inverse is continuous and whose Jacobian $I_t$ is positive, and (P4) follows from $A_0=\II$ and the continuity of $t\mapsto A_t$ after shrinking $\tstar$.
For (P5), let first $\varphi\in C^1(\overline{\Omega})$.
Since $T_{st}(\xx)\in\Omega$ for $\xx\in\Omega$ and $s\in[0,1]$,
\[
\varphi(T_t\xx)-\varphi(\xx)=t\int_0^1\nabla\varphi(T_{st}\xx)\cdot\dotX(\xx)\,ds,
\]
which gives the claim for such $\varphi$ and, together with (P1), the bound $\|(\varphi\circ T_t-\varphi)/t\|_{L^2}\leqslant C\|\dotX\|_{L^\infty}\|\nabla\varphi\|_{L^2}$ with $C$ independent of $t$.
The claim for $\varphi\in H^1(\Omega)$ follows from this bound and the density of $C^1(\overline{\Omega})$ in $H^1(\Omega)$, which holds since $\Omega$ has a Lipschitz boundary (extend $\varphi$ to $\Rd$ by \cite[Thm.~1.4.5]{BrennerScott2008} and mollify \cite[Rem.~1.3.6]{BrennerScott2008}).

Finally, let $\dotX$ be continuous, vanish on $\Gamma$, and be affine on each element of a simplicial triangulation of $\Omega$.
A segment in $\Omega$ crosses finitely many elements, on each of which $\dotX$ is affine, so the argument in the proof of Lemma~\ref{lem:bi-Lipschitz} shows that the extension of $\dotX$ by zero is Lipschitz, and $T_t$ is again a bijection of $\Omega$ for small $|t|$.
On each element $K$, $T_t$ is affine with $\det\nabla T_t|_K>0$ for small $|t|$, so (P1) follows from the affine change of variables on each element, and the proof of (P5) applies verbatim.
\end{proof}

The following results are derived from the discussion in \cite[Chap.~4, Sec.~4]{DelfourZolesio2011} and are proved here for completeness.
\begin{lemma}\label{lem:bi-Lipschitz}
Let $\dotX\in W^{2,\infty}(\Omega)^d$ satisfy
\[
\dotX=\vect 0\qquad\text{on }\Gamma=\partial\Omega.
\tag{A1}
\]
For $t\in\mathbb R$, define
\[
T_t\coloneqq\mathrm{id}+t\dotX,
\]
where $\dotX$ is extended by zero to $\RRd\setminus\Omega$.
Let
\[
L\coloneqq\|\nabla\dotX\|_{L^\infty(\Omega)}.
\]
Then, for every $t\in\mathbb R$ such that $|t|L<1$, $T_t$ is a bi-Lipschitz bijection of $\RRd$. Moreover,
\[
T_t(\Omega)=\Omega
\qquad\text{and}\qquad
T_t(\xx)=\xx\quad\text{for all }\xx\in\RRd\setminus\Omega.
\]
In particular, $T_t$ fixes $\Gamma$ pointwise. Furthermore,
\[
(1-|t|L)|\xx-\yy|
\leqslant |T_t(\xx)-T_t(\yy)|
\leqslant (1+|t|L)|\xx-\yy|
\qquad\forall \xx,\yy\in\RRd.
\]
\end{lemma}

\begin{proof}
We first show that the extension of $\dotX$ by zero to $\RRd\setminus\Omega$ is globally Lipschitz with Lipschitz constant $L$. Indeed, let $\xx,\yy\in\RRd$. 
If the segment $[\xx,\yy]$ is contained in $\Omega$, the mean value inequality (see, e.g., \cite[Rem.~2.12, pp.~19--20]{ErnGuermond2021a}), applied to $\vect e\cdot\dotX$ for arbitrary unit vectors $\vect e\in\RRd$, yields
\[
|\dotX(\xx)-\dotX(\yy)|\leqslant L|\xx-\yy|.
\]
Otherwise, we apply the mean value inequality between each endpoint of $[\xx,\yy]$ lying in $\Omega$ and the boundary point at which the corresponding component of $[\xx,\yy]\cap\Omega$ ends, where $\dotX$ vanishes. 
Using the continuity of $\dotX$ on $\overline\Omega$ and the fact that these boundary points lie on the segment $[\xx,\yy]$, we again obtain
\[
|\dotX(\xx)-\dotX(\yy)|\leqslant L|\xx-\yy|.
\]
Thus, the extension of $\dotX$ is globally Lipschitz with constant $L$.

Consequently, for all $\xx,\yy\in\RRd$,
\[ 
|T_t(\xx)-T_t(\yy)|
\leqslant |\xx-\yy|+|t|\,|\dotX(\xx)-\dotX(\yy)|
\leqslant (1+|t|L)|\xx-\yy|,
\]
and, conversely,
\[ 
|T_t(\xx)-T_t(\yy)|
\geqslant |\xx-\yy|-|t|\,|\dotX(\xx)-\dotX(\yy)|
\geqslant (1-|t|L)|\xx-\yy|.
\]
In particular, $T_t$ is injective and its inverse, on its image, is Lipschitz.

To establish surjectivity, let $\yy\in\RRd$ be arbitrary and consider the mapping
\[
F_{\yy}:\RRd\to\RRd,
\qquad
F_{\yy}(\xx)\coloneqq \yy-t\dotX(\xx).
\]
Since $\dotX$ is globally Lipschitz with constant $L$, $F_{\yy}$ is a contraction whenever $|t|L<1$. 
The Banach fixed-point theorem therefore guarantees the existence of a unique $\xx\in\RRd$ such that
\[
\xx=F_{\yy}(\xx)=\yy-t\dotX(\xx),
\]
or, equivalently, $T_t(\xx)=\yy$. 
Hence, $T_t$ is surjective and therefore a bi-Lipschitz bijection of $\RRd$.

Finally, since $\dotX=\vect0$ on $\RRd\setminus\Omega$, we have $T_t(\xx)=\xx$ for all $\xx\in\RRd\setminus\Omega$. 
The injectivity of $T_t$ then implies that no point of $\Omega$ can be mapped into $\RRd\setminus\Omega$. Thus,
\[
T_t(\Omega)\subset\Omega.
\]
Conversely, surjectivity and the fact that $T_t$ is the identity on $\RRd\setminus\Omega$ imply that every point of $\Omega$ has a preimage in $\Omega$. 
Therefore,
\[
T_t(\Omega)=\Omega.
\]
Since $T_t$ is the identity on $\partial\Omega$, it fixes the boundary pointwise. This concludes the proof.
\end{proof}

\bibliographystyle{alpha}
\bibliography{references}

@article{ScottZhang1990,
  author    = {Scott, L. R. and Zhang, S.},
  title     = {Finite element interpolation of nonsmooth functions satisfying boundary conditions},
  journal   = {Math. Comp.},
  volume    = {54},
  number    = {190},
  pages     = {483--493},
  year      = {1990},
  month     = apr,
  publisher = {American Mathematical Society},
  issn      = {0025-5718},
  doi       = {10.1090/S0025-5718-1990-1011446-7},
  url       = {https://doi.org}
}

@article{Putri2024,
	author = {K. S. Putri and T. Mizuochi and N. Kolbe and H. Notsu},
	title = {Error Estimates for First- and Second-Order Lagrange--Galerkin Moving Mesh Schemes for the One-Dimensional Convection--Diffusion Equation},
	journal = {J. Sci. Comput.},
	volume = {101},
	pages = {37},
	year = {2024},
	doi = {10.1007/s10915-024-02673-4}}

@article{BergouniouxPrivat2013,
	author = {M. Bergounioux and Y. Privat},
	title = {Shape optimization with {S}tokes constraints over the set of axisymmetric domains},
	journal = {SIAM J. Control Optim.},
	volume = {51},
	number = {1},
	pages = {599--628},
	year = {2013},
	doi = {10.1137/100818133}}

@book{BoffiBrezziFortin2013,
  title={Mixed Finite Element Methods and Applications},
  author={D. Boffi and F. Brezzi and M. Fortin},
  volume={44},
  year={2013},
  publisher={Springer Berlin Heidelberg},
  series={Springer Series in Computational Mathematics},
  doi={10.1007/978-3-642-36519-4}
}

@book{Brezis2011,
  author    = {H. Br{\'e}zis},
  title     = {Functional Analysis, Sobolev Spaces and Partial Differential Equations},
  series    = {Universitext},
  year      = {2011},
  publisher = {Springer},
  address   = {New York, NY},
  doi       = {10.1007/978-0-387-70914-7},
  isbn      = {978-0-387-70913-0}
}

@article{RabagoNotsu2024,
	author = {J. F. T. Rabago and H. Notsu},
	title = {Numerical solution to a free boundary problem for the {S}tokes equation using the coupled complex boundary method in shape optimization setting},
	journal = {Appl. Math. Optim.},
	volume = {89},
	number = {1},
	pages = {2},
	year = {2024},
	doi = {10.1007/s00245-023-10065-7}}

@article{RabagoAfraitesNotsu2025,
	author = {J. F. T. Rabago and L. Afraites and H. Notsu},
	title = {Detecting an immersed obstacle in {S}tokes fluid flow using the coupled complex boundary method},
	journal = {SIAM J. Control Optim.},
	volume = {63},
	number = {2},
	pages = {822--851},
	year = {2025},
	doi = {10.1137/24M1647369}}

@article{KelloggOsborn1976,
  author  = {R. B. Kellogg and J. E. Osborn},
  title   = {A regularity result for the {S}tokes problem in a convex polygon},
  journal = {J. Funct. Anal.},
  volume  = {21},
  number  = {4},
  pages   = {397--431},
  year    = {1976},
  doi     = {10.1016/0022-1236(76)90035-5}
}

@article{Dauge1989,
  author  = {M. Dauge},
  title   = {Stationary {S}tokes and {N}avier--{S}tokes systems on two- or three-dimensional domains with corners. {P}art {I}. {L}inearized equations},
  journal = {SIAM J. Math. Anal.},
  volume  = {20},
  number  = {1},
  pages   = {74--97},
  year    = {1989},
  doi     = {10.1137/0520006}
}

@article{AmroucheGirault1991,
  author  = {C. Amrouche and V. Girault},
  title   = {On the existence and regularity of the solution of {S}tokes problem in arbitrary dimension},
  journal = {Proc. Japan Acad. Ser. A Math. Sci.},
  volume  = {67},
  number  = {5},
  pages   = {171--175},
  year    = {1991},
  doi     = {10.3792/pjaa.67.171}
}

@unpublished{HeHuang2021,
  author  = {Y. He and W. Huang},
  title   = {Mesh sensitivity analysis for finite element solution of linear elliptic partial differential equations},
  note    = {Preprint, arXiv:2111.10935},
  month   = nov,
  year    = {2021}
}

@article{HeHuang2016,
  author  = {Y. He and W. Huang},
  title   = {A posteriori error analysis for finite element solution of one-dimensional elliptic differential equations using equidistributing meshes},
  journal = {J. Comput. Appl. Math.},
  volume  = {299},
  pages   = {101--126},
  year    = {2016},
  doi     = {10.1016/j.cam.2015.10.033}
}

@article{HuangKamenski2018,
  author  = {W. Huang and L. Kamenski},
  title   = {On the mesh nonsingularity of the moving mesh {PDE} method},
  journal = {Math. Comp.},
  volume  = {87},
  number  = {312},
  pages   = {1887--1911},
  year    = {2018},
  doi     = {10.1090/mcom/3271}
}

@book{Ciarlet2002,
  author    = {P. G. Ciarlet},
  title     = {The Finite Element Method for Elliptic Problems},
  series    = {Classics in Applied Mathematics},
  volume    = {40},
  publisher = {SIAM},
  address   = {Philadelphia, PA},
  year      = {2002},
  note      = {Reprint of the 1978 original (North-Holland, Amsterdam)},
  doi       = {10.1137/1.9780898719208}
}

@article{LiHuang2017,
  author  = {X. Li and W. Huang},
  title   = {A study on nonnegativity preservation in finite element approximation of {N}agumo-type nonlinear differential equations},
  journal = {Appl. Math. Comput.},
  volume  = {309},
  pages   = {49--67},
  year    = {2017},
  doi     = {10.1016/j.amc.2017.03.038}
}

@book{GiraultRaviart1986,
  author    = {V. Girault and P.-A. Raviart},
  title     = {Finite Element Methods for {N}avier--{S}tokes Equations: Theory and Algorithms},
  series    = {Springer Series in Computational Mathematics},
  volume    = {5},
  publisher = {Springer-Verlag},
  address   = {Berlin},
  year      = {1986},
  doi       = {10.1007/978-3-642-61623-5}
}

@article{BouchonPeichlSayehTouzani2017,
  author  = {F. Bouchon and G. H. Peichl and M. Sayeh and R. Touzani},
  title   = {A free boundary problem for the {S}tokes equations},
  journal = {ESAIM Control Optim. Calc. Var.},
  volume  = {23},
  number  = {1},
  pages   = {195--215},
  year    = {2017},
  doi     = {10.1051/cocv/2015045}
}

@article{BacaniRabago2015,
  author  = {J. B. Bacani and J. F. T. Rabago},
  title   = {On the second-order shape derivative of the {K}ohn--{V}ogelius objective functional using the velocity method},
  journal = {Int. J. Differ. Equ.},
  volume  = {2015},
  pages   = {Art. ID 954836, 10 pp.},
  year    = {2015},
  doi     = {10.1155/2015/954836}
}

@book{SokolowskiZolesio1992,
  author    = {J. Soko{\l}owski and J.-P. Zol{\'e}sio},
  title     = {Introduction to Shape Optimization: Shape Sensitivity Analysis},
  series    = {Springer Series in Computational Mathematics},
  volume    = {16},
  publisher = {Springer-Verlag},
  address   = {Berlin},
  year      = {1992},
  doi       = {10.1007/978-3-642-58106-9}
}

@article{Hecht2012,
  author  = {F. Hecht},
  title   = {New development in {F}ree{F}em++},
  journal = {J. Numer. Math.},
  volume  = {20},
  number  = {3--4},
  pages   = {251--265},
  year    = {2012},
  doi     = {10.1515/jnum-2012-0013}
}

@book{HaslingerMakinen2003,
  author    = {J. Haslinger and R. A. E. M{\"a}kinen},
  title     = {Introduction to Shape Optimization: Theory, Approximation, and Computation},
  series    = {Advances in Design and Control},
  volume    = {7},
  publisher = {SIAM},
  address   = {Philadelphia, PA},
  year      = {2003},
  doi       = {10.1137/1.9780898718690}
}

@book{DelfourZolesio2011,
  author    = {M. C. Delfour and J.-P. Zol{\'e}sio},
  title     = {Shapes and Geometries: Metrics, Analysis, Differential Calculus, and Optimization},
  series    = {Advances in Design and Control},
  volume    = {22},
  edition   = {2nd},
  publisher = {SIAM},
  address   = {Philadelphia, PA},
  year      = {2011},
  doi       = {10.1137/1.9780898719826}
}

@book{Ciarlet1988,
  author    = {P. G. Ciarlet},
  title     = {Mathematical Elasticity. {V}ol. {I}: Three-Dimensional Elasticity},
  series    = {Studies in Mathematics and its Applications},
  volume    = {20},
  publisher = {North-Holland},
  address   = {Amsterdam},
  year      = {1988}
}

@book{BrennerScott2008,
  author    = {S. C. Brenner and L. R. Scott},
  title     = {The Mathematical Theory of Finite Element Methods},
  edition   = {3rd},
  series    = {Texts in Applied Mathematics},
  volume    = {15},
  publisher = {Springer},
  address   = {New York},
  year      = {2008},
  doi       = {10.1007/978-0-387-75934-0}
}

@book{ErnGuermond2021a,
  author    = {A. Ern and J.-L. Guermond},
  title     = {Finite Elements {I}: Approximation and Interpolation},
  series    = {Texts in Applied Mathematics},
  volume    = {72},
  publisher = {Springer},
  address   = {Cham},
  year      = {2021},
  doi       = {10.1007/978-3-030-56341-7}
}

@book{ErnGuermond2021b,
  author    = {A. Ern and J.-L. Guermond},
  title     = {Finite Elements {II}: Galerkin Approximation, Elliptic and Mixed {PDE}s},
  series    = {Texts in Applied Mathematics},
  volume    = {73},
  publisher = {Springer},
  address   = {Cham},
  year      = {2021},
  doi       = {10.1007/978-3-030-56923-5}
}

@article{Stenberg1984,
  author  = {R. Stenberg},
  title   = {Analysis of mixed finite element methods for the {S}tokes problem: a unified approach},
  journal = {Math. Comp.},
  volume  = {42},
  number  = {165},
  pages   = {9--23},
  year    = {1984},
  doi     = {10.1090/S0025-5718-1984-0725982-9}
}

@book{HuangRussell2011,
  author    = {W. Huang and R. D. Russell},
  title     = {Adaptive Moving Mesh Methods},
  series    = {Applied Mathematical Sciences},
  volume    = {174},
  publisher = {Springer},
  address   = {New York},
  year      = {2011},
  doi       = {10.1007/978-1-4419-7916-2}
}

@unpublished{HuberEtAl2015,
  author  = {M. Huber and L. John and P. Pustejovska and U. R{\"u}de and C. Waluga and B. Wohlmuth},
  title   = {Solution techniques for the {S}tokes system: a priori and a posteriori modifications, resilient algorithms},
  note    = {Preprint, arXiv:1511.05759},
  month   = nov,
  year    = {2015}
}

@article{HuangRenRussell1994,
  author  = {W. Huang and Y. Ren and R. D. Russell},
  title   = {Moving mesh partial differential equations ({MMPDES}) based on the equidistribution principle},
  journal = {SIAM J. Numer. Anal.},
  volume  = {31},
  number  = {3},
  pages   = {709--730},
  year    = {1994},
  doi     = {10.1137/0731038}
}

@article{HuangRussell1997,
  author  = {W. Huang and R. D. Russell},
  title   = {Analysis of moving mesh partial differential equations with spatial smoothing},
  journal = {SIAM J. Numer. Anal.},
  volume  = {34},
  number  = {3},
  pages   = {1106--1126},
  year    = {1997},
  doi     = {10.1137/S0036142993256441}
}

@article{HuangRussell1999,
  author  = {W. Huang and R. D. Russell},
  title   = {Moving mesh strategy based on a gradient flow equation for two-dimensional problems},
  journal = {SIAM J. Sci. Comput.},
  volume  = {20},
  number  = {3},
  pages   = {998--1015},
  year    = {1999},
  doi     = {10.1137/S1064827596315242}
}

@article{CaoHuangRussell1999,
  author  = {W. Cao and W. Huang and R. D. Russell},
  title   = {An $r$-adaptive finite element method based upon moving mesh {PDE}s},
  journal = {J. Comput. Phys.},
  volume  = {149},
  pages   = {221--244},
  year    = {1999},
  doi     = {10.1006/jcph.1998.6151}
}

@article{CaoHuangRussell2003,
  author  = {W. Cao and W. Huang and R. D. Russell},
  title   = {Approaches for generating moving adaptive meshes: location versus velocity},
  journal = {Appl. Numer. Math.},
  volume  = {47},
  pages   = {121--138},
  year    = {2003},
  doi     = {10.1016/S0168-9274(03)00061-8}
}

@article{BuddHuangRussell2009,
  author  = {C. J. Budd and W. Huang and R. D. Russell},
  title   = {Adaptivity with moving grids},
  journal = {Acta Numer.},
  volume  = {18},
  pages   = {111--241},
  year    = {2009},
  doi     = {10.1017/S0962492906400015}
}

@article{HuangKamenski2015,
  author  = {W. Huang and L. Kamenski},
  title   = {A geometric discretization and a simple implementation for variational mesh generation and adaptation},
  journal = {J. Comput. Phys.},
  volume  = {301},
  pages   = {322--337},
  year    = {2015},
  doi     = {10.1016/j.jcp.2015.08.032}
}

@article{MillerMiller1981,
  author  = {K. Miller and R. N. Miller},
  title   = {Moving finite elements. {I}},
  journal = {SIAM J. Numer. Anal.},
  volume  = {18},
  number  = {6},
  pages   = {1019--1032},
  year    = {1981},
  doi     = {10.1137/0718070}
}

@article{Lynch1982,
  author  = {D. R. Lynch},
  title   = {Unified approach to simulation on deforming elements with application to phase change problems},
  journal = {J. Comput. Phys.},
  volume  = {47},
  number  = {3},
  pages   = {387--411},
  year    = {1982},
  doi     = {10.1016/0021-9991(82)90090-0}
}

@article{JimackWathen1991,
  author  = {P. K. Jimack and A. J. Wathen},
  title   = {Temporal derivatives in the finite-element method on continuously deforming grids},
  journal = {SIAM J. Numer. Anal.},
  volume  = {28},
  number  = {4},
  pages   = {990--1003},
  year    = {1991},
  doi     = {10.1137/0728052}
}

@article{Dupont1982,
  author  = {T. Dupont},
  title   = {Mesh modification for evolution equations},
  journal = {Math. Comp.},
  volume  = {39},
  number  = {159},
  pages   = {85--107},
  year    = {1982},
  doi     = {10.1090/S0025-5718-1982-0658215-0}
}

@article{FormaggiaNobile1999,
  author  = {L. Formaggia and F. Nobile},
  title   = {A stability analysis for the arbitrary {L}agrangian {E}ulerian formulation with finite elements},
  journal = {East-West J. Numer. Math.},
  volume  = {7},
  number  = {2},
  pages   = {105--131},
  year    = {1999}
}

@article{Gastaldi2001,
  author  = {L. Gastaldi},
  title   = {A priori error estimates for the arbitrary {L}agrangian {E}ulerian formulation with finite elements},
  journal = {East-West J. Numer. Math.},
  volume  = {9},
  number  = {2},
  pages   = {123--156},
  year    = {2001},
  doi     = {10.1515/JNMA.2001.123}
}

@article{DziukElliott2013,
  author  = {G. Dziuk and C. M. Elliott},
  title   = {Finite element methods for surface {PDE}s},
  journal = {Acta Numer.},
  volume  = {22},
  pages   = {289--396},
  year    = {2013},
  doi     = {10.1017/S0962492913000056}
}

\end{document}